\documentclass{amsart}
\usepackage{amsmath,amssymb,amsthm,mathtools}
\usepackage{enumitem}

\theoremstyle{plain}
\newtheorem{theorem}{Theorem}[section]
\newtheorem{lemma}[theorem]{Lemma}
\newtheorem{proposition}[theorem]{Proposition}
\newtheorem{corollary}[theorem]{Corollary}
\theoremstyle{definition}
\newtheorem{definition}[theorem]{Definition}
\theoremstyle{remark}
\newtheorem{remark}[theorem]{Remark}
\numberwithin{equation}{section}

\providecommand{\R}{\mathbb{R}}
\providecommand{\C}{\mathbb{C}}
\providecommand{\N}{\mathbb{N}}
\providecommand{\Z}{\mathbb{Z}}
\providecommand{\D}{\mathbb{D}}
\providecommand{\T}{}\renewcommand{\T}{\mathbb{T}}
\providecommand{\BN}{\mathbb{B}_N}
\providecommand{\HN}{\mathbb{H}_N}
\providecommand{\Hpl}{\mathbb{H}}
\providecommand{\Cay}{\omega}

\providecommand{\B}{\mathfrak{B}}
\providecommand{\bzero}{\mathbf{0}}
\providecommand{\one}{\mathbf{1}}
\providecommand{\eone}{\mathbf{e}_1}
\providecommand{\meas}{\mathfrak{m}}
\providecommand{\calA}{\mathcal{A}}
\providecommand{\calZ}{\mathcal{Z}}

\DeclareMathOperator{\Aut}{Aut}
\providecommand{\Rea}{\operatorname{Re}}
\providecommand{\Ima}{\operatorname{Im}}
\providecommand{\Log}{\operatorname{Log}}
\providecommand{\id}{\mathrm{id}}

\providecommand{\lowdens}{\underline{\mathrm{dens}}}
\providecommand{\updens}{\overline{\mathrm{dens}}}
\providecommand{\fwd}{\prod}
\providecommand{\norm}[1]{\left\lVert #1 \right\rVert}
\providecommand{\abs}[1]{\left\lvert #1 \right\rvert}
\providecommand{\eps}{\varepsilon}

\makeatletter
\@ifclassloaded{subfiles}{%
  \newcommand{\standalonebib}{\bibliographystyle{plain}\bibliography{references_part1}}%
}{%
  \newcommand{\standalonebib}{}%
}
\makeatother

\usepackage{subfiles}
\usepackage{hyperref}
\hypersetup{colorlinks=true,linkcolor=blue,citecolor=blue}
\title[Frequently universal inner functions on the ball]{Frequently universal inner functions\\ on the ball}
\author{David Walmsley}
\address{Department of Mathematics, Statistics, and Computer Science, St.~Olaf College,
1520 St.~Olaf Avenue, Northfield, MN 55057, USA}
\email{walmsl1@stolaf.edu}
\subjclass[2020]{Primary 47A16, 32A35; Secondary 30J05, 30J10, 30K20, 47B33}
\keywords{Composition operators, inner functions, Blaschke products, universal functions,
frequent universality, frequent hypercyclicity, chaos, automorphisms of the unit ball}

\begin{document}
\begin{abstract}
Let $\BN$ be the open unit ball of $\C^N$, $N\ge1$, and let $\B(\BN)$ be the closed unit ball of
$H^\infty(\BN)$ with the topology of locally uniform convergence. For a holomorphic map
$\varphi\colon\BN\to\BN$ we study the dynamics of the composition operator
$C_\varphi f=f\circ\varphi$ on $\B(\BN)$. We prove that the following are equivalent: $\varphi$ is a
hyperbolic or a parabolic automorphism of $\BN$; $C_\varphi$ is universal, that is, it has a dense
orbit; $C_\varphi$ is topologically mixing; $C_\varphi$ is chaotic; $C_\varphi$ is frequently
universal. In this case the universal inner functions of $C_\varphi$ form a dense $G_\delta$ subset
of $\B(\BN)$, and $C_\varphi$ has a frequently universal function which is inner, and one which is
a Blaschke product when $N=1$. The space $\B(\BN)$ is not
linear, and we show that the frequently universal functions of $C_\varphi$ form a set of first
category, so that, unlike the universal functions, they are not given by the Baire category
theorem. We construct them as infinite products of inner functions, which on the ball are
obtained from explicit peak functions and the interpolation theorem of Aleksandrov. For the
hyperbolic automorphisms and for the parabolic automorphisms of Heisenberg type the construction
is an analogue, for commutative monoids, of the Frequent Hypercyclicity Criterion. For the
parabolic automorphisms of vertical type, among them every parabolic automorphism of the disk, we
show that this criterion cannot be applied, and we give another construction.
\end{abstract}
\maketitle
\tableofcontents

\section{Introduction}\label{sec:intro}

In 1954 Heins \cite{Heins1954} proved the existence of a Blaschke product $B$ and of a sequence
$(\varphi_n)_n$ of automorphisms of the unit disk $\D$ for which the sequence of functions
$(B\circ\varphi_n)_n$ is locally uniformly dense in the closed unit ball of $H^\infty(\D)$. In
today's language this is an example of \emph{universality} \cite{GrosseErdmann1999}: a sequence
of continuous maps $T_n\colon X\to X$, $n\ge0$, of a topological space $X$ is \emph{universal}
if there is an element $x\in X$, called a \emph{universal element}, such that $\{T_nx:n\ge0\}$
is dense in $X$. When $T_n=T^n$ are the iterates of a single continuous map $T$, we say that $T$
itself is universal; its universal elements are then the points $x\in X$ whose orbit
$\{T^nx:n\ge0\}$ is dense in $X$. If moreover $X$ is a Fr\'echet space and $T$ is linear, then
$T$ is called \emph{hypercyclic}. The spaces we
consider are not linear, and we say ``universal'' throughout, for a single map as well as for a
sequence.

Universal objects in spaces of holomorphic functions go back to several classical results.
In 1929 Birkhoff \cite{Birkhoff} showed that the translation operator $f(z)\mapsto f(z+1)$ is
hypercyclic on the space $H(\C)$ of entire functions, and in 1952 MacLane \cite{MacLane1952}
showed the same for the differentiation operator $f\mapsto f'$. Seidel and Walsh
\cite{SeidelWalsh} proved an analogue of Birkhoff's theorem for the disk, in which the
translations of the plane are replaced by automorphisms of $\D$, the non-Euclidean
translations. These results were unified by Gethner and Shapiro \cite{GethnerShapiro1987},
who deduced each of them from a single sufficient condition, now known as the Hypercyclicity
Criterion; a version of the criterion had been found slightly
earlier by Kitai in her thesis \cite{Kitai}. Thanks in part to the work of Godefroy and
Shapiro \cite{GodefroyShapiro}, the theorems of Birkhoff and MacLane are now among the basic
examples of linear dynamics; see \cite[Section~4.2]{GEP2011} and
\cite[Section~1.4.2]{BayartMatheron2009} for a modern treatment, and those two monographs for
an overview of the subject.

Two features separate the theorem of Heins from those of Birkhoff, MacLane, and Seidel and
Walsh. First, Heins cared about the \emph{form} of the universal element: it is a Blaschke
product. Second, the closed unit ball of $H^\infty(\D)$ is not a linear space, so that the
Hypercyclicity Criterion, which is stated for Fr\'echet spaces, does not apply to it.

To describe what has been done since, we fix our setting. Let $N\ge1$. A point of $\C^N$ is
written $z=(z_1,z')$ with $z_1\in\C$ and $z'\in\C^{N-1}$; we write $\langle
z,w\rangle=\sum_jz_j\overline{w_j}$ for the inner product of $\C^N$, $\abs z=\langle
z,z\rangle^{1/2}$ for its norm, $\bzero$ for the origin and $\eone=(1,\bzero)$ for the first
vector of the standard basis. Let $\BN=\{z\in\C^N:\abs z<1\}$ be the open unit ball of $\C^N$,
so that $\mathbb B_1=\D$, and let
\[
\B=\B(\BN):=\{f\in H^\infty(\BN):\ \norm f_\infty\le1\}
\]
be the closed unit ball of $H^\infty(\BN)$, always with the topology of locally uniform
convergence on $\BN$, for which it is compact and metrizable
(Proposition~\ref{prop:ic-polish}). All topological notions on $\B$ (open, closed
and dense sets, continuous maps, convergence) refer to this topology; the norm topology of
$H^\infty(\BN)$, for which $\B$ is not separable, plays no role.

A holomorphic map $\varphi\colon\BN\to\BN$ induces the composition operator $C_\varphi
f:=f\circ\varphi$, a continuous map of $\B$ into itself, whose $n$-th iterate is the composition
operator of the $n$-th iterate $\varphi^{[n]}$ of $\varphi$. An \emph{automorphism} of $\BN$ is
a holomorphic bijection of $\BN$ onto itself, and $\Aut(\BN)$ is the group of the automorphisms
of $\BN$; for $\varphi\in\Aut(\BN)$ we also write $\varphi^{[-n]}:=(\varphi^{-1})^{[n]}$, so
that $C_\varphi^{\,n}f=f\circ\varphi^{[n]}$ for every $n\in\Z$. A function $f\in\B$ is
\emph{inner} if its radial limits have modulus $1$ almost everywhere on the sphere
$\partial\BN$; when $N=1$ the Blaschke products, whose definition is recalled in
Section~\ref{sec:ic-space}, are inner functions.

In one variable, Gorkin and Mortini \cite{GorkinMortini2004} showed that every sequence
$(\varphi_n)_n$ of automorphisms of $\D$ with $\abs{\varphi_n(0)}\to1$ has a universal Blaschke
product, and Bayart, Gorkin, Grivaux and Mortini \cite{BGGM2009} extended the theory to
holomorphic self-maps $\varphi_n$ of $\D$ with $\abs{\varphi_n(0)}\to1$: the sequence
$(C_{\varphi_n})_n$ is universal on $\B(\D)$ exactly when
$\limsup_n\abs{\varphi_n'(0)}/(1-\abs{\varphi_n(0)}^{2})=1$, and it then has a universal
Blaschke product. In several variables, Chee \cite{Chee} was the first to prove that some
sequence of automorphisms of $\BN$ has a universal function in $\B(\BN)$. At that time it was
not known whether nonconstant inner functions exist on $\BN$ when $N\ge2$. Their existence was
proved by Aleksandrov \cite{Aleksandrov1982} and, independently, by L\o w \cite{Low1982};
moreover, by Aleksandrov's theorem the inner functions are dense in $\B(\BN)$. Gauthier and Xiao
\cite{GX2005} used this density to prove the direct analogue of the theorem of Heins on the
ball: there is a universal \emph{inner} function for a suitable sequence of automorphisms of
$\BN$. Soon afterward Bayart and Gorkin \cite{BG2007} and Bayart \cite{BayartInner2008} showed,
among other things, that a sequence $(\varphi_n)_n$ of automorphisms of $\BN$ which admits a
universal function admits a universal inner function, and that this happens exactly when
$\limsup_n\abs{\varphi_n(\bzero)}=1$. The characterization is the remark which closes
\cite{BayartInner2008}, and it is stated in this form in \cite[Theorem~19]{ChanWalmsley}.

In each of these works the universal function is built as an infinite product, by induction.
Although $\B$ is not a linear space, under pointwise multiplication it is a commutative
\emph{monoid}, whose identity, the constant function $1$, we write $\one$; every composition
operator is a continuous endomorphism of this monoid, and $\B$ has further analytic properties
which make such constructions possible. These results were unified in \cite{ChanWalmsley}, where
all of these universal inner functions and Blaschke products are obtained from one criterion:
the Universality Criterion which Chan \cite{Chan2} and Moothathu \cite{Moothathu} gave for
topological semigroups (Proposition~\ref{prop:mix-univ-crit}), in a form which
produces the universal element as an infinite product \cite[Theorem~2]{ChanWalmsley}.

Meanwhile Chalmoukis \cite{Chalmoukis}, answering a question of Martin, Papathanasiou and
\c{S}ahin \cite[Section~6]{MartinPapathanasiouSahin2026}, has shown in an unpublished note that
the Blaschke products form a dense $G_\delta$ subset of $\B(\D)$
(Theorem~\ref{thm:ic-chalmoukis}). His argument uses the factorization of inner
functions in the disk, which has no counterpart on the ball, but a weaker statement survives in
every dimension: we show in Section~\ref{sec:ic-space} that the inner functions form a dense
$G_\delta$ subset of $\B(\BN)$ for every $N\ge1$
(Theorem~\ref{thm:ic-inner-residual}). Consequently a Baire category argument can
replace the previously mentioned constructions. For a sequence $(\varphi_n)_n$ of automorphisms of $\BN$ with
$\limsup_n\abs{\varphi_n(\bzero)}=1$, the universal functions of $(C_{\varphi_n})_n$ form a
dense $G_\delta$ subset of $\B$, by the Universality Criterion for a sequence of homomorphisms
\cite[Theorem~3.1]{Chan2}, \cite[Theorem~2]{ChanWalmsley}; hence so do its universal inner
functions and, when $N=1$, its universal Blaschke products. In one variable the observation is
made in \cite{MartinPapathanasiouSahin2026}, for the more general problem of the disjoint
universality of two sequences of composition operators; see also \cite{Maronikolakis2025}.

Category arguments do not make the constructions obsolete, because there is a stronger property
which they do not reach, \emph{frequent universality}, which is our main focus. It asks how often an orbit visits an open
set, and the frequency is measured by a density. The \emph{lower density} and the \emph{upper
density} of a set $A\subseteq\N_0=\{0,1,2,\dots\}$ are
\[
\lowdens(A):=\liminf_{n\to\infty}\frac1n\,\#\bigl(A\cap[0,n)\bigr)
\qquad\text{and}\qquad
\updens(A):=\limsup_{n\to\infty}\frac1n\,\#\bigl(A\cap[0,n)\bigr).
\]
A continuous map $T\colon X\to X$ of a topological space is \emph{frequently universal} if there
is an element $x\in X$, a \emph{frequently universal element}, such that for every nonempty open
set $U\subseteq X$ the set of times $\{n\ge0:\ T^nx\in U\}$ has positive lower density; the
orbit of $x$ visits $U$ not only infinitely often but for a positive proportion of all times.
For linear operators on Fr\'echet spaces this is \emph{frequent hypercyclicity}, which was
introduced by Bayart and Grivaux \cite{BG2004,BG2006} and has become one of the most active
parts of linear dynamics \cite[Chapter~9]{GEP2011}. The frequently hypercyclic vectors of a
linear operator always form a set of first category
\cite{Moothathu2013,BayartRuzsa2015,GrivauxMatheron2014}, so that Baire category arguments do
not produce them, and the known proofs of frequent hypercyclicity are constructions or rest on
ergodic theory. The first-category property is not shared by all continuous maps: for an
irrational rotation of the circle every point is frequently universal
\cite[Remark~4.11]{GrivauxMatheron2014}.

We have defined frequent universality for the iterates of a single map. One may also study the
frequent universality of a sequence of maps \cite{BoGE2007}, but we do not do so here: from now
on we consider the iterates of a single composition operator $C_\varphi$. The first question is
which of these operators are universal, and the answer depends on the fixed points of $\varphi$.
If a holomorphic map $\varphi\colon\BN\to\BN$ has a fixed point $a\in\BN$, then every function
in the orbit of a function $f\in\B$ under $C_\varphi$ takes the value $f(a)$ at $a$, so that
$C_\varphi$ is not universal. The automorphisms of $\BN$ are divided into three kinds by their
fixed points. Every automorphism of $\BN$ extends to a homeomorphism of the closed ball, so that we may speak of its fixed points on
the sphere $\partial\BN$. An automorphism of $\BN$ is \emph{elliptic} if it has a fixed point in
$\BN$. An automorphism which is not elliptic has exactly one or exactly two fixed points on the
sphere (Lemma~\ref{lem:class-dw}). It is called \emph{parabolic} if it has exactly
one fixed point on the sphere, and \emph{hyperbolic} if it has exactly two. The
\emph{non-elliptic} automorphisms, that is, the automorphisms without a fixed point in $\BN$,
are therefore the parabolic and the hyperbolic ones, and we use the word whenever a statement
holds for both. In every dimension $\Aut(\BN)$ is the group of the holomorphic
isometries of complex hyperbolic space, and the three kinds of isometries were studied by Chen
and Greenberg \cite{ChenGreenberg1974}.

Let $\varphi$ be a non-elliptic automorphism of $\BN$. The iterates $\varphi^{[n]}(z)$ of every
point $z\in\BN$ converge, as $n\to\infty$, to a fixed point of $\varphi$ on the sphere which
does not depend on $z$, the \emph{Denjoy--Wolff point} of $\varphi$
(Lemma~\ref{lem:class-dw}). This is a case of the theorem of Denjoy and Wolff
\cite{Denjoy1926,Wolff1926} on the iterates of a holomorphic self-map of the disk, which Herv\'e
\cite{Herve1963} and MacCluer \cite{MacCluer1983} extended to the ball. The fixed point of a
parabolic automorphism is its Denjoy--Wolff point and that of its inverse. A hyperbolic
automorphism has a second fixed point, its \emph{repelling} fixed point, which is the
Denjoy--Wolff point of its inverse. In particular $\abs{\varphi^{[n]}(\bzero)}\to1$, so that, by
the characterization of Bayart recalled above, $C_\varphi$ is universal and has a universal
inner function, and by the theorem of Gorkin and Mortini a universal Blaschke product when
$N=1$. By the category argument described above, its universal inner functions form a dense
$G_\delta$ subset of $\B$, and so do its universal Blaschke products when $N=1$; this is
statement (a) of Theorem~\ref{thm:main} below. The automorphisms of $\BN$ whose
composition operator is universal are thus the non-elliptic ones. In one variable Bayart,
Gorkin, Grivaux and Mortini showed that no other holomorphic self-map of the disk has a
universal composition operator: $C_\varphi$ is universal on $\B(\D)$ if and only if $\varphi$ is
a hyperbolic or a parabolic automorphism of $\D$ \cite[Corollary~4.1]{BGGM2009}. We extend their
result to the ball $\BN$ in every dimension: this is the equivalence of statements (i)
and (ii) of Theorem~\ref{thm:main}.

As for linear operators, the frequently universal functions of the composition operator of a
non-elliptic automorphism form a set of first category in $\B$
(Proposition~\ref{prop:fuH-meagre}), so a category argument does not produce
them. We adapt the Frequent Hypercyclicity Criterion of Bayart and Grivaux \cite{BG2006} to
the monoid $\B$ and return to the infinite products of Heins and his successors. Whether the adapted
criterion can be used depends on the automorphism. The classification of the parabolic
automorphisms of $\BN$ up to conjugacy, recalled in Section~\ref{sec:class-parabolic}, divides
them into two types, the \emph{vertical type} and the \emph{Heisenberg type}; see
Definition~\ref{def:class-types} and the discussion which follows it. Every parabolic
automorphism of the disk is of vertical type, and the Heisenberg type exists only when $N\ge2$.
The adapted criterion applies to the hyperbolic automorphisms and to the parabolic automorphisms
of Heisenberg type. For the automorphisms of vertical type we prove that it cannot be applied,
and we give a second construction. In every case the conclusion is the same: a composition
operator on $\B(\BN)$ which is universal is frequently universal, with a frequently universal
function which is inner.

Frequent hypercyclicity is one of several properties stronger than hypercyclicity which are
studied in linear dynamics, and two others enter our main result. Let $T$ be a continuous map of
a metric space $X$ into itself. The map $T$ is \emph{topologically transitive} if for all
nonempty open sets $U,V\subseteq X$ there is an integer $n\ge0$ with $T^n(U)\cap
V\neq\emptyset$, and \emph{topologically mixing} if this holds for every sufficiently large $n$.
A topological space is \emph{perfect} if it has no isolated point. If $X$ is separable, complete
and perfect, then $T$ is universal if and only if it is topologically transitive, and its
universal elements then form a dense $G_\delta$ subset of $X$; this is Birkhoff's transitivity
theorem \cite[Theorem~1.16]{GEP2011}, and it applies to $\B$
(Proposition~\ref{prop:ic-polish}). A point $x\in X$ is \emph{periodic} if
$T^px=x$ for some integer $p\ge1$. The map $T$ is \emph{chaotic} if it is topologically
transitive and has a dense set of periodic points.

For linear operators these properties are distinct: Bayart and Grivaux constructed a frequently
hypercyclic operator which is neither chaotic nor topologically mixing \cite[Corollaries~5.2
and~5.3]{BayartGrivaux2007}. Composition operators are an exception already in the linear
theory. On the space $H(\D)$ of all holomorphic functions on the disk, with the topology of
locally uniform convergence, the operator $C_\varphi$ is hypercyclic if and only if $\varphi$ is
univalent and has no fixed point in $\D$, and it is then topologically mixing and chaotic; this
goes back to Shapiro \cite{ShapiroNotes2001}, see also \cite[Section~4.3]{GEP2011}. B\`es
\cite[Theorem~1]{Bes2013} showed that $C_\varphi$ is moreover frequently hypercyclic, which was
known for automorphisms \cite{BG2006}. The space $\B(\D)$ is a compact subset of $H(\D)$ which
every composition operator maps into itself, and Theorem~\ref{thm:main} below shows that the
same properties hold together there, for a smaller class of maps: $\varphi(z)=\tfrac12(z+1)$ is
univalent and has no fixed point in $\D$, but it is not an automorphism. In several variables
the hypercyclic composition operators on $H(\BN)$ were characterized by Zajac \cite{Zajac2016};
we do not know whether all of them are frequently hypercyclic.

\subsection{The main theorem}\label{sec:intro-main}

Our main result identifies the holomorphic maps $\varphi\colon\BN\to\BN$ for which $C_\varphi$
is universal on $\B(\BN)$, and it shows that for them the dynamical properties recalled above
all hold together.

\begin{theorem}\label{thm:main}
Let $N\ge1$ and let $\varphi\colon\BN\to\BN$ be holomorphic. The following are equivalent.
\begin{enumerate}[label=\textup{(\roman*)},leftmargin=2.8em]
\item The map $\varphi$ is a hyperbolic or a parabolic automorphism of $\BN$.
\item The operator $C_\varphi$ is universal on $\B(\BN)$.
\item The operator $C_\varphi$ is topologically mixing.
\item The operator $C_\varphi$ is chaotic.
\item The operator $C_\varphi$ is frequently universal.
\end{enumerate}
Moreover, if these conditions hold, then:
\begin{enumerate}[label=\textup{(\alph*)},leftmargin=2.8em]
\item the universal functions of $C_\varphi$ which are inner form a dense $G_\delta$ subset of
$\B(\BN)$;
\item $C_\varphi$ has a frequently universal function which is inner.
\end{enumerate}
When $N=1$, statements \textup{(a)} and \textup{(b)} hold with Blaschke products in place of
inner functions.
\end{theorem}

Thus a composition operator on $\B(\BN)$ is topologically mixing, chaotic and frequently
universal as soon as it is universal. Several of the statements of Theorem~\ref{thm:main} need
no construction, and their proofs are short. A frequently universal function is universal, and
on $\B$ a continuous map which is topologically transitive is universal, so that each of
(iii), (iv) and (v) implies (ii). The implication from
(ii) to (i), the only one which concerns maps that are not automorphisms, is
the extension to the ball of the theorem of Bayart, Gorkin, Grivaux and Mortini
(Theorem~\ref{thm:mix-univ-iff-nonelliptic}). For a non-elliptic automorphism
$\varphi$, the Universality Criterion of Chan and Moothathu shows that
$C_\varphi$ is topologically mixing (Theorem~\ref{thm:mix-mixing}), and statement
(a) is the category argument described above: the universal functions of $C_\varphi$
form a dense $G_\delta$ subset of $\B$, and so do the inner functions
(Theorem~\ref{thm:ic-inner-residual}) and, when $N=1$, the Blaschke products
(Theorem~\ref{thm:ic-chalmoukis}).

Frequent universality is of another nature. As we said, the frequently universal functions of
$C_\varphi$ form a set of first category (Proposition~\ref{prop:fuH-meagre}), so
that the category argument which gives (a) cannot give (b), and we construct a
frequently universal inner function. The implication from (i) to (v), with
statement (b), is the deepest part of the theorem (Theorems~\ref{thm:fuH-hyp},
\ref{thm:fuH-heis} and~\ref{thm:fuV-main}), and the dense set of periodic points which
(iv) asks for comes from the same constructions
(Corollaries~\ref{cor:fuH-devaney} and~\ref{cor:fuV-devaney}). There are two
constructions, and the rest of this section describes them and the line which separates them.

For a linear operator the usual way to construct a frequently hypercyclic vector is the Frequent
Hypercyclicity Criterion of Bayart and Grivaux \cite{BG2006}, which Bonilla and Grosse-Erdmann
strengthened \cite{BoGE2007}. An operator which satisfies it is
moreover chaotic \cite{BoGE2007} and topologically mixing \cite[Proposition~9.11]{GEP2011}. The
space $\B$ is not linear, but it is a commutative monoid whose metric $d$ is complete and
satisfies $d(fh,gh)\le d(f,g)$. The criterion and its proof carry over to every perfect
commutative monoid with such a metric, with products in place of sums. This is our
\emph{frequent universality criterion} (Theorem~\ref{thm:fuH-criterion}), and a
map which satisfies it is again chaotic and topologically mixing
(Proposition~\ref{prop:fuH-chaos}). The frequently universal element which the
criterion provides is an infinite product formed from the members of a dense set chosen in
advance, so that for $C_\varphi$ it is an inner function as soon as that set consists of inner
functions. For the composition operator of an automorphism $\varphi$ of $\BN$ the hypotheses of
the criterion become one condition on the values of a function along the two-sided orbit
$(\varphi^{[k]}(\bzero))_{k\in\Z}$ of the origin: the criterion can be applied to $C_\varphi$ if
and only if there is a dense set of functions $g\in\B$ such that
\begin{equation}\label{eq:intro-summable}
\sum_{k\in\Z}\ \bigl\lvert1-g\bigl(\varphi^{[k]}(\bzero)\bigr)\bigr\rvert\ <\ \infty
\end{equation}
(Proposition~\ref{prop:fuH-composition}).

We therefore need inner functions which are dense in $\B$ and whose values at the points
$\varphi^{[k]}(\bzero)$ tend to $1$, as $k\to\pm\infty$, at a rate which we control. These
points converge to a fixed point of $\varphi$ as $k\to+\infty$ and as $k\to-\infty$, and the
position of the fixed points is at our disposal: the properties of $C_\varphi$ which we study
are unchanged when $\varphi$ is replaced by a conjugate $\sigma\circ\varphi\circ\sigma^{-1}$,
$\sigma\in\Aut(\BN)$ (Lemma~\ref{lem:ic-comp-homeo}), and $\sigma$ can be chosen
so that the Denjoy--Wolff point of the conjugate is $\eone$ and, if $\varphi$ is hyperbolic, its
repelling fixed point is $-\eone$ (Lemma~\ref{lem:class-wlog-e1}). We make this
normalization whenever it is convenient. On the disk the finite Blaschke products which are
equal to $1$ at the points $\pm1$ are such functions. On the ball no nonconstant inner function
is explicit: when $N\ge2$ the inner functions are known only through the existence theorems of
Aleksandrov and of L\o w, and the dense $G_\delta$ subset of Theorem~\ref{thm:ic-inner-residual}
gives no information on the values of any one of its members. We obtain the functions from the
interpolation theorem of Aleksandrov \cite{Aleksandrov1994}. The \emph{ball algebra}
$A(\overline\BN)$ consists of the functions which are continuous on $\overline\BN$ and
holomorphic on $\BN$, and the functions which we interpolate at the points $\varphi^{[k]}(\bzero)$ are explicit \emph{peak functions}. They are holomorphic on a
neighborhood of $\overline\BN$, they take the value $1$ exactly at the points $\pm\eone$, they
are dense in $\B$, their distance from $1$ is at most a constant multiple of $\abs{1-z_1^{2}}$,
and the distance of their modulus from $1$ is at most a constant multiple of $\Rea(1-z_1^{2})$.
The result is, for every function $G_0$ of the ball algebra which is not identically zero, a
class $X_0(G_0)$, dense in $\B$, of inner functions $I$ which satisfy, for constants $C_I$ and $C_I'$,
\[
\abs{1-I(z)}\ \le\ C_I\,\bigl\lvert1-z_1^{2}\bigr\rvert
\qquad\text{and}\qquad
1-\abs{I(z)}\ \le\ C_I'\,\Rea\bigl(1-z_1^{2}\bigr)
\]
at every point $z\in\BN$ with $G_0(z)=0$ (Corollary~\ref{cor:ic-class-X0}), and
$G_0$ is chosen so that it vanishes at every point $\varphi^{[k]}(\bzero)$, $k\in\Z$. When
$N\ge2$ the first of these bounds cannot hold on all of $\BN$, because a nonconstant inner
function has no continuous extension to any point of the sphere \cite[19.1.3]{Rudin1980};
on the zero set of $G_0$, however, the members of $X_0(G_0)$ coincide with functions which are
holomorphic on a neighborhood of $\overline\BN$.

Whether the series \eqref{eq:intro-summable} converges for these functions now depends only
on the orbit of the origin, and here the non-elliptic automorphisms differ from one another.
Their classification up to conjugacy, from which the two types of parabolic automorphisms
come, is due to Chen and Greenberg, to Bayart, and to Bayart and Charpentier
\cite{ChenGreenberg1974,Bayart2010ParabolicBall,BayartCharpentier2013}.
Theorem~\ref{thm:main} does not distinguish the hyperbolic automorphisms, those of Heisenberg
type and those of vertical type, since its conclusions are the same for all non-elliptic
automorphisms, but its proof does. Let the Denjoy--Wolff point of $\varphi$ be $\eone$, and
let its repelling fixed point be $-\eone$ if $\varphi$ is hyperbolic. Then
$\bigl\lvert1-\langle\varphi^{[n]}(\bzero),\eone\rangle\bigr\rvert$ decays geometrically if
$\varphi$ is hyperbolic, like $n^{-2}$ if $\varphi$ is of Heisenberg type, and like $n^{-1}$
if $\varphi$ is of vertical type, so that
\begin{equation}\label{eq:intro-dichotomy}
\sum_{n\ge1}\ \bigl\lvert1-\langle\varphi^{[n]}(\bzero),\eone\rangle\bigr\rvert\ <\ \infty
\qquad\text{if and only if}\qquad
\text{$\varphi$ is not of vertical type}
\end{equation}
(Lemmas~\ref{lem:class-hyperbolic-orbit} and~\ref{lem:class-parabolic-orbit}).

The same line separates
the automorphisms for which the frequent universality criterion can be used from those for
which it cannot, for a different reason on each side. If $\varphi$ is hyperbolic or of
Heisenberg type, the reason is the rate itself: the series
\eqref{eq:intro-summable} converges for the functions $I$ described above, its terms for
$k<0$ being treated in the same way as those for $k>0$, with $-\eone$ in place of $\eone$ when
$\varphi$ is hyperbolic, and the criterion gives (v),
(b) and (iv). If $\varphi$ is of vertical type, more is true than the
divergence of the series for these functions: the criterion cannot be
applied to $C_\varphi$, whatever functions are chosen. For every $g\in\B$ other than the
constant $\one$, even the terms with $k\ge0$ of the series \eqref{eq:intro-summable} have an
infinite sum (Corollary~\ref{cor:fuV-nogo}\,(c)).

For an automorphism of vertical type the operator $C_\varphi$ is frequently universal
nevertheless. Compare the two linear spaces on which the composition operator of a parabolic
automorphism $\varphi$ of $\D$ is usually studied. On $H(\D)$ it satisfies the Frequent
Hypercyclicity Criterion, as every hypercyclic composition operator does, by the theorem of
B\`es \cite[Theorem~1]{Bes2013}. On the Hardy space $H^2(\D)$ its frequent hypercyclicity was
first proved through its eigenvectors with unimodular eigenvalues \cite[Example~3.6 and
Corollary~3.7]{BG2006}. The criterion in its original form \cite[Theorem~2.1]{BG2006}, which
asks for absolutely convergent series, cannot be applied there: the norm of $C_\varphi^nf$ is
at least a constant multiple of $n^{-1}$ for every $f\neq0$, so that
$\sum_n\norm{C_\varphi^nf}=\infty$ \cite[Remark~3.7]{BayartGrivaux2005}. But
$\sum_nC_\varphi^nf$ converges unconditionally for a dense set of functions $f$
\cite[Lemma~4.10]{Bayart2023}, and unconditional convergence is what the criterion asks for
since Bonilla and Grosse-Erdmann \cite{BoGE2007}. On $\B$ the same rate $n^{-1}$ leaves no
room: the unconditional convergence of a product in $\B$ is decided by the values of its
factors at the origin (Proposition~\ref{prop:fuH-absolute-test}), and for
numbers unconditional and absolute convergence are the same.

What remains of \eqref{eq:intro-summable} for our functions $I$ is the convergence of the series
$\sum_{k\in\Z}\bigl(1-\bigl\lvert I\bigl(\varphi^{[k]}(\bzero)\bigr)\bigr\rvert\bigr)$. At the
points $z=\varphi^{[k]}(\bzero)$ the quantity $\abs{1-z_1^{2}}$ decays only like $\abs k^{-1}$,
but $\Rea(1-z_1^{2})$ decays like $k^{-2}$, so the bound on $1-\abs I$ displayed above makes the
moduli of the values $I(\varphi^{[k]}(\bzero))$ harmless. The series of the arguments of these
values diverges, as it does for every function $g\in\B$ other than $\one$ for which
$\sum_{k\ge0}\bigl(1-\bigl\lvert g\bigl(\varphi^{[k]}(\bzero)\bigr)\bigr\rvert\bigr)<\infty$
(Corollary~\ref{cor:fuV-nogo}\,(b)). So the products
$\prod_kI\circ\varphi^{[k]}$ converge only once their factors are multiplied by unimodular
constants (Proposition~\ref{prop:fuH-modarg}), and the orbit under $C_\varphi$ of
the infinite product of the preceding construction, formed with such factors, approximates the
functions $I$, at the chosen times, only up to unimodular constants. For frequent universality
this is enough. The operator $C_\varphi$ commutes with the multiplication by the unimodular
constants, and it has a universal function; under these two conditions a function whose orbit
under $C_\varphi$ visits every nonempty open set which is invariant under unimodular constants, along
a set of times of positive lower density, is frequently universal
(Proposition~\ref{prop:fuV-symmetry}). The argument is the one which shows that
the rotations $\lambda T$, $\abs\lambda=1$, of a linear operator $T$ have the same frequently
hypercyclic vectors as $T$ \cite[Theorem~6.28]{BayartMatheron2009}.

The outcome is a second criterion (Theorem~\ref{thm:fuV-criterion}), which asks
only for a dense set of inner functions $I$ such that the series
$\sum_{k\in\Z}\bigl(1-\bigl\lvert I\bigl(\varphi^{[k]}(\bzero)\bigr)\bigr\rvert\bigr)$
converges. It holds for every non-elliptic automorphism of $\BN$, and it gives (v) and
(b) for the automorphisms of vertical type (Theorem~\ref{thm:fuV-main}).

\subsection{Organization of the paper}\label{sec:intro-org}

In Section~\ref{sec:ic-chapter} we study the inner functions as a subset of $\B(\BN)$.
Section~\ref{sec:ic-space} collects the properties of $\B$ and of the inner functions
which are used throughout: $\B$ is a compact metrizable monoid
(Proposition~\ref{prop:ic-polish}), the inner functions are closed under
composition with automorphisms and under convergent products whose limit is not identically
zero (Lemma~\ref{lem:ic-inner-closure}), and a conjugation of $\varphi$ by an
automorphism changes none of the properties of $C_\varphi$ which we study
(Lemma~\ref{lem:ic-comp-homeo}). In the same section we extend the argument of
Chalmoukis to the ball (Theorem~\ref{thm:ic-inner-residual}). The other two sections
construct the functions from which the frequently universal functions are built. In
Section~\ref{sec:ic-peak} we introduce the peak functions and prove that they are dense
in $\B$, with explicit bounds for $\abs{1-g}$ and for $1-\abs g$ near the points $\pm\eone$
(Theorem~\ref{thm:ic-peak-density} and Corollary~\ref{cor:ic-peak-rates}). In
Section~\ref{sec:ic-aleksandrov} we combine them with the interpolation theorem of Aleksandrov
(Theorem~\ref{thm:ic-aleksandrov}) and obtain the classes
$X_0(G_0)$ of inner functions which satisfy the same bounds on the zero set of $G_0$
(Theorem~\ref{thm:ic-class} and Corollary~\ref{cor:ic-class-X0}).

In Section~\ref{sec:class-chapter} we recall the classification of the non-elliptic
automorphisms of $\BN$ up to conjugacy. In the coordinates of the Siegel half-space a
hyperbolic automorphism is conjugate to a dilation and a parabolic one to a Heisenberg
translation, each composed with a unitary map of the transverse variables which commutes with
it: this is the \emph{normal form} of Definition~\ref{def:class-normal-form}
(Theorems~\ref{thm:class-normal-form}, \ref{thm:class-hyperbolic}
and~\ref{thm:class-parabolic}),
and a parabolic automorphism is of vertical type exactly when this translation lies in the
center of the Heisenberg group (Definition~\ref{def:class-types}). These
results are known, and we derive them in one set of coordinates. Since the factors of a
normal form commute, its iterates are computed factor by factor, and for each of the two
families we compute the orbit of the origin and
the rates at which it approaches the fixed points
(Lemmas~\ref{lem:class-hyperbolic-orbit} and~\ref{lem:class-parabolic-orbit}),
from which the dichotomy \eqref{eq:intro-dichotomy} is read off.

In Section~\ref{sec:mix-chapter} we prove that statements (i), (ii) and
(iii) of Theorem~\ref{thm:main} are equivalent, and we prove (a).
Section~\ref{sec:mix-mixing} recalls the Universality Criterion of Chan and Moothathu (Proposition~\ref{prop:mix-univ-crit}) and a Schwarz--Pick estimate (Lemma~\ref{lem:mix-schwarz-pick}); the later sections use
this estimate constantly. The section then shows that the composition
operator of a non-elliptic automorphism is topologically mixing and that its universal inner
functions form a dense $G_\delta$ subset of $\B$ (Theorem~\ref{thm:mix-mixing}).
Section~\ref{sec:mix-converse} proves the converse, the implication from (ii)
to (i) (Theorem~\ref{thm:mix-univ-iff-nonelliptic}).

In Section~\ref{sec:fuH-chapter} we prove the frequent universality criterion and apply it.
Section~\ref{sec:fuH-engine} gives a version of the first-category theorem of Moothathu for a
continuous map which commutes with a continuous map of dense range
(Proposition~\ref{prop:fuH-commuting}), and applies it to $C_\varphi$
(Proposition~\ref{prop:fuH-meagre}).
Section~\ref{sec:fuH-criterion} reduces frequent universality to an approximation along sets
of times of positive lower density
(Lemma~\ref{lem:fuH-engine}) and proves the
criterion in a commutative monoid (Theorem~\ref{thm:fuH-criterion}).
Section~\ref{sec:fuH-products} studies the convergence of infinite products in $\B$, which
can be tested on the values of the factors at the origin
(Propositions~\ref{prop:fuH-absolute-test} and~\ref{prop:fuH-modarg}), and
turns the hypotheses of the criterion for $C_\varphi$ into the condition
\eqref{eq:intro-summable} (Proposition~\ref{prop:fuH-composition}). In
Section~\ref{sec:fuH-hyp-heis} we verify this condition for the hyperbolic automorphisms and for
the parabolic automorphisms of Heisenberg type
(Theorems~\ref{thm:fuH-hyp} and~\ref{thm:fuH-heis}),
which gives (v) and (b) of Theorem~\ref{thm:main} for these automorphisms.
Section~\ref{sec:fuH-chaos} contains the analogue of \cite[Proposition~9.11]{GEP2011}
(Proposition~\ref{prop:fuH-chaos}), which gives (iv) for the same
automorphisms (Corollary~\ref{cor:fuH-devaney}).

Section~\ref{sec:fuV-chapter} treats the parabolic automorphisms of vertical type. In
Section~\ref{sec:fuV-setting} we fix
their normal form and the functions $I$. Section~\ref{sec:fuV-nogo} proves that the frequent universality criterion cannot apply (Corollary~\ref{cor:fuV-nogo}).
In Section~\ref{sec:fuV-criterion} we prove that, for a continuous map which commutes with the
action of a compact group and has a universal element, the visits of an orbit to the invariant
open sets decide frequent universality (Proposition~\ref{prop:fuV-symmetry}). From
this we deduce the second criterion (Theorem~\ref{thm:fuV-criterion}), which gives
(v) and (b) of Theorem~\ref{thm:main} for the automorphisms of vertical type
(Theorem~\ref{thm:fuV-main}). Finally, in Section~\ref{sec:fuV-chaos} we show
that the periodic points of $C_\varphi$ are dense
(Corollary~\ref{cor:fuV-devaney}), which completes the proof of (iv)
and of Theorem~\ref{thm:main}.

The sections depend on one another as follows. Sections~\ref{sec:ic-chapter}
and~\ref{sec:class-chapter} are independent of each other.
Section~\ref{sec:mix-chapter} uses the first two subsections of Section~\ref{sec:ic-chapter}
and, of Section~\ref{sec:class-chapter}, only Section~\ref{sec:class-fixed-points}, that is, the
involutions of $\BN$, the Denjoy--Wolff point of a non-elliptic automorphism and the
normalization of its fixed points (Lemma~\ref{lem:class-wlog-e1}); it uses no
normal form. Sections~\ref{sec:fuH-chapter}
and~\ref{sec:fuV-chapter} use the classes of Section~\ref{sec:ic-aleksandrov} and the normal
forms and rates of Section~\ref{sec:class-chapter}, and they take from
Section~\ref{sec:mix-chapter} the Schwarz--Pick estimate and Theorem~\ref{thm:mix-mixing};
Section~\ref{sec:fuH-chapter} also uses the Universality Criterion.
Section~\ref{sec:fuV-chapter} uses, in addition, the general results of
Sections~\ref{sec:fuH-criterion} and~\ref{sec:fuH-products} and Lemma~\ref{lem:fuH-periodic}.

\standalonebib

\section{Peak functions and dense classes of inner functions}\label{sec:ic-chapter}

This section provides the inner functions from which the frequently universal functions of
Sections~\ref{sec:fuH-chapter} and~\ref{sec:fuV-chapter} are built.
Sections~\ref{sec:ic-peak} and~\ref{sec:ic-aleksandrov} construct, from explicit peak functions
and the interpolation theorem of Aleksandrov, dense classes of inner functions $I$ for which
$\abs{1-I}$ and $1-\abs I$ are bounded explicitly on the zero set of a given function of the
ball algebra. Section~\ref{sec:ic-space} collects the properties of $\B=\B(\BN)$, of the inner
functions and of conjugation by automorphisms which are used throughout, and it shows that the
inner functions form a dense $G_\delta$ subset of $\B$, on which statement (a) of
Theorem~\ref{thm:main} rests.

\subsection{The space \texorpdfstring{$\B(\BN)$}{B(B\_N)}, and the inner functions as a dense \texorpdfstring{$G_\delta$}{G-delta} subset}\label{sec:ic-space}

Let $N\ge1$. Recall from Section~\ref{sec:intro} that $\B=\B(\BN)$ is the closed
unit ball of $H^\infty(\BN)$ with the topology of locally uniform convergence on $\BN$. For a
compact set $K\subseteq\BN$ we write $\norm f_K:=\sup_K\abs f$.

\begin{proposition}\label{prop:ic-polish}
The space $\B(\BN)$ has the following properties.
\begin{enumerate}[label=\textup{(\alph*)},leftmargin=2.4em]
\item It is compact, metrizable and perfect. A compatible metric is
\begin{equation}\label{eq:ic-metric}
d(f,g)=\sum_{k\ge1}2^{-k}\min\bigl(1,\norm{f-g}_{K_k}\bigr),
\qquad K_k=\Bigl\{z\in\BN:\ \abs z\le\tfrac{k}{k+1}\Bigr\}.
\end{equation}
\item Under pointwise multiplication it is a commutative monoid whose identity is the
constant function $\one$. The multiplication is continuous, and the metric $d$ satisfies
$d(fh,gh)\le d(f,g)$ for all $f,g,h\in\B(\BN)$.
\end{enumerate}
\end{proposition}

\begin{proof}
(a) By Montel's theorem \cite[Chapter~1]{Rudin1980} the family $\B$ is normal, and it
is closed under locally uniform limits, so it is compact. The metric $d$ induces the topology
of locally uniform convergence, because the sets $K_k$ exhaust $\BN$. The space $\B$ is
perfect: it is convex and has more than one point, so every $f\in\B$ is the limit of the
functions $(1-t)f+tg$ as $t\to0^{+}$, for any $g\ne f$ in $\B$.

(b) The product of two members of $\B$ lies in $\B$, and multiplication is continuous
because $\norm{f'g'-fg}_{K}\le\norm{f'-f}_{K}+\norm{g'-g}_{K}$ for $f,f',g,g'\in\B$. Since
$\abs h\le1$ on $\BN$, we have $\norm{(f-g)h}_{K_k}\le\norm{f-g}_{K_k}$ for every $k$, whence
$d(fh,gh)\le d(f,g)$.
\end{proof}

Let $\meas$ be the rotation-invariant Borel probability measure on the sphere $\partial\BN$.
Every $f\in\B$ has radial limits $f^{*}(\zeta)=\lim_{r\to1^{-}}f(r\zeta)$ for $\meas$-a.e.\
$\zeta\in\partial\BN$ \cite[5.6.4]{Rudin1980}, so that $f$ is inner exactly when
$\abs{f^{*}}=1$ $\meas$-a.e.

In one variable the inner functions are described by the canonical factorization. For $a\in\D$
put
\[
b_a(z):=\frac{\abs a}{a}\,\frac{a-z}{1-\bar az}\quad(a\ne0),\qquad b_0(z):=z .
\]
A \emph{Blaschke product} is a function $c\prod_nb_{a_n}$, where $\abs c=1$ and $(a_n)$ is a
nonempty finite or infinite sequence in $\D$ with $\sum_n(1-\abs{a_n})<\infty$. The product
$\prod_nb_{a_n}$ converges locally uniformly on $\D$ to an inner function whose zeros are the
points $a_n$, each with multiplicity equal to the number of times it occurs in the sequence
\cite[Chapter~II, Theorem~2.2]{Garnett}. A Blaschke product is \emph{finite} if the sequence is
finite. Every inner function on $\D$ which has a zero is the product of a Blaschke product and a
zero-free inner function (a \emph{singular} inner function), and the two factors are unique up
to unimodular constants \cite[Chapter~II, Theorem~5.5]{Garnett}. When $N\ge2$
there is no factorization of this kind, and for many years it was not known whether $\BN$
carries a nonconstant inner function. Such functions were constructed by Aleksandrov and by
L\o w \cite{Aleksandrov1982,Low1982}.

The inner functions are dense in $\B$ in every dimension. On the disk this is a classical
theorem of Carath\'eodory \cite[Chapter~I, Theorem~2.1]{Garnett}, and Chalmoukis, answering a
question of Martin, Papathanasiou and \c{S}ahin \cite[Section~6]{MartinPapathanasiouSahin2026},
proved that the Blaschke products even form a dense $G_\delta$ subset.

\begin{theorem}[Chalmoukis \cite{Chalmoukis}]\label{thm:ic-chalmoukis}
The Blaschke products form a dense $G_\delta$ subset of $\B(\D)$.
\end{theorem}

For $N\ge2$ the
density of the inner functions is a theorem of Aleksandrov
\cite[Chapter~5, Theorem~4.2.5]{Aleksandrov1994}. That they form a dense $G_\delta$ set is also true.
To pass from the disk to the ball we replace the logarithmic means of Chalmoukis's proof,
which single out the Blaschke products through the canonical factorization, by the means of
the modulus, which single out the inner functions in every dimension.

\begin{theorem}\label{thm:ic-inner-residual}
For every $N\ge1$ the inner functions on $\BN$ form a dense $G_\delta$ subset of $\B(\BN)$.
\end{theorem}

\begin{proof}
For $f\in\B$ and $0<r<1$ put $J_r(f):=\int_{\partial\BN}\abs{f(r\zeta)}\,d\meas (\zeta)$. Each $J_r$
is continuous on $\B$, because $\abs{J_r(g)-J_r(f)}\le\sup_{\abs z=r}\abs{g-f}$ for
$f,g\in\B$ and the sphere $\{\abs z=r\}$ is a compact subset of $\BN$; so for every $n\ge1$ the set
$\{f\in\B:\ J_r(f)>1-\tfrac1n\}$ is open. Let $f\in\B$, and let $(r_k)$ be a sequence in $(0,1)$
with $r_k\to1$. Since $\abs{f(r_k\zeta)}\le1$ and $\abs{f(r_k\zeta)}\to\abs{f^{*}(\zeta)}$
for $\meas$-a.e.\ $\zeta$, dominated convergence gives
\begin{equation}\label{eq:ic-modulus-means}
\lim_{k\to\infty}J_{r_k}(f)=\int_{\partial\BN}\abs{f^{*}}\,d\meas,
\end{equation}
and as $0\le\abs{f^{*}}\le1$ a.e.\ and $\meas (\partial\BN)=1$, this integral equals $1$ exactly
when $f$ is inner. We claim that the set of the inner functions is
\[
\bigcap_{n\ge1}\ \bigcup_{1-1/n<r<1}\Bigl\{f\in\B:\ J_r(f)>1-\tfrac1n\Bigr\},
\]
which is a $G_\delta$. If $f$ is inner, then $J_r(f)\to1$ as $r\to1^{-}$ by
\eqref{eq:ic-modulus-means}, so for each $n$ some $r\in(1-\frac1n,1)$ has $J_r(f)>1-\frac1n$.
Conversely, if $f$ lies in the intersection, we choose for each $n$ a radius $r_n\in(1-\frac1n,1)$
with $J_{r_n}(f)>1-\frac1n$. Since $J_{r_n}(f)\le1$, the means $J_{r_n}(f)$ tend to $1$ along
$r_n\to1^{-}$, and $f$ is inner by \eqref{eq:ic-modulus-means}. Finally the inner functions are
dense in $\B$: when $N=1$ by the theorem of Carath\'eodory, and when $N\ge2$ by the theorem of
Aleksandrov, both recalled above.
\end{proof}

Besides forming a dense $G_\delta$ subset of $\B$, the inner functions are closed under
composition with automorphisms and under convergent products whose limit is not identically
zero. Both facts rest on the work of Kor\'anyi and V\'agi \cite{KoranyiVagi1979} and of
Gauthier and Xiao \cite{GX2005}, and they are recorded by Bayart and Gorkin
\cite[Definition~2 and Propositions~1 and~4]{BG2007}.

\begin{lemma}\label{lem:ic-inner-closure}
The inner functions on $\BN$ have the following properties.
\begin{enumerate}
\item[\textup{(i)}] If $I$ is an inner function on $\BN$ and $\sigma\in\Aut(\BN)$, then
$I\circ\sigma$ is inner.
\item[\textup{(ii)}] If the functions $I_k$, $k\ge1$, are inner on $\BN$ and the partial
products $\prod_{k\le n}I_k$ converge locally uniformly on $\BN$ to a function
which is not identically zero, then this function is inner. In particular, every finite
product of inner functions is inner.
\end{enumerate}
When $N=1$, both statements hold with Blaschke products in place of inner functions
\cite[Section~3.1]{BG2007}.
\end{lemma}

We shall repeatedly conjugate an automorphism to a normal form, in the sense of
Definition~\ref{def:class-normal-form}, and the following lemma shows that nothing is lost in
doing so.

\begin{lemma}\label{lem:ic-comp-homeo}
Let $\sigma$ be an automorphism of $\BN$.
\begin{enumerate}
\item[\textup{(i)}] The map $C_\sigma$ is a homeomorphism of $\B(\BN)$ onto itself and an
automorphism of the monoid $\B(\BN)$, with inverse $C_{\sigma^{-1}}$. It maps the inner
functions onto the inner functions and, when $N=1$, the Blaschke products onto the Blaschke
products.
\item[\textup{(ii)}] Let $\varphi:\BN\to\BN$ be holomorphic and put
$\varphi':=\sigma\circ\varphi\circ\sigma^{-1}$. Then
\begin{equation}\label{eq:ic-comp-homeo-conj}
C_{\varphi'}^{\,n}=C_{\sigma^{-1}}\circ C_\varphi^{\,n}\circ C_\sigma\qquad(n\ge0).
\end{equation}
Consequently a function $g\in\B(\BN)$ is universal, frequently universal, or periodic for
$C_{\varphi'}$ if and only if $g\circ\sigma$ is so for $C_\varphi$; and $C_{\varphi'}$ is
topologically transitive, is topologically mixing, has a dense set of periodic points, or is
chaotic, if and only if $C_\varphi$ is so. In particular
$C_{\varphi'}$ has a frequently universal function which is inner if and only if $C_\varphi$
has one, and when $N=1$ the same holds for a frequently universal Blaschke product.
\end{enumerate}
\end{lemma}

\begin{proof}
(i) Since $\sigma(\BN)=\BN$, we have $\norm{f\circ\sigma}_\infty=\norm f_\infty$, so
$C_\sigma$ maps $\B$ into itself, and it is multiplicative with $C_\sigma\one=\one$. It is
continuous: for $K\subseteq\BN$ compact, $\sigma(K)$ is compact and
$\norm{(f_n-f)\circ\sigma}_K=\norm{f_n-f}_{\sigma(K)}$. Composition is contravariant,
$C_\alpha C_\beta=C_{\beta\circ\alpha}$, so $C_\sigma C_{\sigma^{-1}}$ and
$C_{\sigma^{-1}}C_\sigma$ are the identity. As the same applies to $\sigma^{-1}$, the map
$C_\sigma$ is a homeomorphism and an automorphism of the monoid, with inverse
$C_{\sigma^{-1}}$. By Lemma~\ref{lem:ic-inner-closure}, applied to $\sigma$ and to $\sigma^{-1}$,
it maps the inner functions onto the inner functions, and the Blaschke products onto the
Blaschke products when $N=1$.

(ii) The last
assertion follows from the one about $g$ and from (i), since $g$ is inner, or a
Blaschke product, exactly when $g\circ\sigma$ is. The rest of the assertions follow from the fact that a topological conjugacy preserves all the listed dynamical properties; the proofs are the same as those found in \cite[Chapters~1 and~9]{GEP2011}.
\end{proof}

\subsection{Peak functions}\label{sec:ic-peak}

Let $\Hpl:=\{w\in\C:\Rea w>0\}$ be the right half-plane and
$\overline{\Hpl}:=\{w\in\C:\Rea w\ge0\}$ its closure. The
map $w\mapsto\frac{w-1}{w+1}$, the inverse of the Cayley transform of the disk, carries $\Hpl$
onto $\D$. Since $\abs{w+1}\ge1$ on $\overline{\Hpl}$, it extends to a continuous map of
$\overline{\Hpl}\cup\{\infty\}$ onto $\overline\D$ which takes the value $1$ at $\infty$ only,
and for $w\in\overline{\Hpl}$
\begin{equation}\label{eq:ic-cayley-id}
1-\frac{w-1}{w+1}=\frac{2}{w+1},\qquad
1-\Bigl\lvert\frac{w-1}{w+1}\Bigr\rvert^{2}=\frac{4\Rea w}{\abs{w+1}^{2}}.
\end{equation}
So a holomorphic function $w$ on $\BN$ with $\Rea w>0$ gives a holomorphic function
$\frac{w-1}{w+1}$ of modulus less than $1$, which is close to $1$ where $w$ is large.

Throughout this section $\Phi$ is a holomorphic function on $\BN$ with $\Rea\Phi>0$. It will
be the function $1/(1-z_1^{2})$, which tends to infinity at the two boundary points $\pm\eone$;
the proofs are no harder for a general $\Phi$, and we give them in that generality.
The construction is adapted from an answer to the Mathematics Stack Exchange question
\cite{WalmsleyMSE2025}, where it is carried out for $\Phi=1/(1-z_1)$; see the
acknowledgments at the end of the paper.

\begin{definition}\label{def:ic-peak}
Let $P$ be holomorphic on a neighborhood of $\overline\BN$ with
$\rho:=\max_{\overline\BN}\abs P<1$, and let $c>0$. Put
\[
W_P:=\frac{1+P}{1-P},\qquad w:=W_P+c\,\Phi .
\]
The \emph{peak function} of $(P,c)$ is
\begin{equation}\label{eq:ic-peak}
g^{\Phi}_{P,c}\;:=\;\frac{w-1}{w+1}
\;=\;\frac{2P+c\,(1-P)\,\Phi}{2+c\,(1-P)\,\Phi},
\end{equation}
the last form being obtained by multiplying numerator and denominator by $1-P$.
\end{definition}

Since $\frac{W_P-1}{W_P+1}=P$, the peak function is close to $P$ where $c\,\Phi$ is small, and
it is close to $1$ where $\Phi$ is large. The next lemma makes both statements quantitative, at
every point of $\BN$ and with explicit constants.

\begin{lemma}\label{lem:ic-peak-estimates}
Let $P$, $c$, $\rho$, $W_P$ and $w$ be as in Definition~\ref{def:ic-peak}, and write
$g:=g^{\Phi}_{P,c}$. Then $g$ is holomorphic on $\BN$ with $\abs g<1$, and at every point of
$\BN$:
\begin{enumerate}
\item[\textup{(i)}] we have the identities
\begin{equation}\label{eq:ic-modulus-id}
1-g=\frac{2}{w+1},\qquad
1-\abs g^{2}=\frac{4\,\Rea w}{\abs{w+1}^{2}},\qquad
g-P=\frac{c\,(1-P)\,\Phi}{w+1};
\end{equation}
\item[\textup{(ii)}] the distance of $g$ from $1$ satisfies
\begin{equation}\label{eq:ic-contact}
\abs{1-g}\ \le\ \frac{4}{c\,(1-\rho)}\cdot\frac{1}{\abs\Phi};
\end{equation}
\item[\textup{(iii)}] the modulus of $g$ satisfies
\begin{equation}\label{eq:ic-tworate}
1-\abs g\ \le\ \frac{4}{c^{2}(1-\rho)^{2}}\,\Bigl(\frac{1}{\abs\Phi^{2}}+4c\,\Rea\frac{1}{\Phi}\Bigr);
\end{equation}
\item[\textup{(iv)}] in the other direction,
\begin{equation}\label{eq:ic-lower}
1-\abs g\ \ge\ \frac{1-\rho^{2}}{4\max(1,c)^{2}}\cdot\frac{1}{\abs{\Phi+1}^{2}};
\end{equation}
\item[\textup{(v)}] $\abs{g-P}\le2c\,\abs\Phi$.
\end{enumerate}
Suppose moreover that, for a set $\Gamma\subseteq\partial\BN$, the function $\Phi$ extends to a
continuous map $\BN\cup\Gamma\to\overline{\Hpl}\cup\{\infty\}$. Then:
\begin{enumerate}
\item[\textup{(vi)}] $g$ extends to a continuous function on $\BN\cup\Gamma$, and there $g=1$
exactly on the set $\Phi^{-1}(\infty)$.
\end{enumerate}
\end{lemma}

\begin{proof}
Since $\abs P\le\rho<1$ on $\overline\BN$, the function $W_P$ is holomorphic on a neighborhood
of $\overline\BN$, and
\[
\Rea W_P=\frac{1-\abs P^{2}}{\abs{1-P}^{2}}>0,\qquad W_P+1=\frac{2}{1-P}.
\]
Hence $\Rea w>0$ on $\BN$, so $g$ is holomorphic there with $\abs g<1$, and the first two
identities of (i) are \eqref{eq:ic-cayley-id}. The third follows from a straightforward calculation:
$g-P=\frac{2c\,\Phi}{(w+1)(W_P+1)}=\frac{c\,(1-P)\,\Phi}{w+1}$.

Put $A:=c\,(1-P)$. Then
\[
(1-P)(w+1)=2+A\,\Phi,\qquad \Rea A\ge c\,(1-\rho),\qquad \abs A\le2c,\qquad \abs{1-P}\le2 ,
\]
and the estimates (ii) and (iii) rest on the lower bound
\begin{equation}\label{eq:ic-key}
\abs{2+A\,\Phi}\ \ge\ c\,(1-\rho)\,\abs\Phi ,
\end{equation}
which holds because
$\abs\Phi\,\abs{2+A\,\Phi}\ge\Rea\bigl(\overline\Phi\,(2+A\,\Phi)\bigr)
=2\,\Rea\Phi+\abs\Phi^{2}\,\Rea A\ge c\,(1-\rho)\,\abs\Phi^{2}$.

For (ii), by (i) and \eqref{eq:ic-key},
$\abs{1-g}=\frac{2}{\abs{w+1}}=\frac{2\,\abs{1-P}}{\abs{2+A\,\Phi}}\le\frac{4}{c\,(1-\rho)\,\abs\Phi}$.

For (iii) and (iv), the second identity of (i) reads
\[
1-\abs g^{2}=\frac{4\,\abs{1-P}^{2}\,\Rea w}{\abs{2+A\,\Phi}^{2}},
\qquad\text{where}\qquad
\abs{1-P}^{2}\,\Rea w=1-\abs P^{2}+c\,\abs{1-P}^{2}\,\Rea\Phi
\]
lies between $1-\rho^{2}$ and $1+4c\,\Rea\Phi$. With \eqref{eq:ic-key} the upper value gives
\[
1-\abs g\ \le\ 1-\abs g^{2}\ \le\ \frac{4\,(1+4c\,\Rea\Phi)}{c^{2}(1-\rho)^{2}\,\abs\Phi^{2}},
\]
which is (iii), since $\Rea\Phi/\lvert\Phi\rvert^{2}=\Rea(1/\Phi)$. For (iv) we use
$1-\abs g\ge\tfrac12\,(1-\abs g^{2})$ and
$\abs{2+A\,\Phi}\le2+2c\,\abs\Phi\le2\max(1,c)\,(1+\abs\Phi)$, together with
$(1+\abs\Phi)^{2}\le2\,(1+\abs\Phi^{2})\le2\,\abs{\Phi+1}^{2}$, the last step because
$\Rea\Phi>0$; these give
$1-\abs g\ge\frac{2\,(1-\rho^{2})}{8\max(1,c)^{2}\,\abs{\Phi+1}^{2}}$.

For (v), the third identity of (i) gives
$\abs{g-P}=c\,\abs{1-P}\,\lvert\Phi\rvert/\lvert w+1\rvert\le2c\,\abs\Phi$, since
$\abs{w+1}\ge1+\Rea w\ge1$.

For (vi), the function $W_P$ is continuous and bounded on $\overline\BN$, with
$\Rea W_P>0$ there. So $w=W_P+c\,\Phi$ extends to a continuous map
$\BN\cup\Gamma\to\overline{\Hpl}\cup\{\infty\}$ which takes the value $\infty$ exactly on
$\Phi^{-1}(\infty)$. The map $w\mapsto\frac{w-1}{w+1}$ is continuous on
$\overline{\Hpl}\cup\{\infty\}$ and takes the value $1$ at $\infty$ only. So $g$ extends
continuously to $\BN\cup\Gamma$, with $g=1$ exactly on $\Phi^{-1}(\infty)$.
\end{proof}

With clause (v) of the lemma, every function of $\B$ can be approximated by peak
functions.

\begin{theorem}\label{thm:ic-peak-density}
The peak functions $g^{\Phi}_{P,c}$, with $P$ and $c$ as in Definition~\ref{def:ic-peak},
form a dense subset of $\B(\BN)$.
\end{theorem}

\begin{proof}
Let $f\in\B$, let $K\subseteq\BN$ be compact and let $\eps>0$. For $0<r<1$ the function
$P_r(z):=r\,f(rz)$ is holomorphic on the ball of radius $1/r$ and satisfies $\abs{P_r}\le r<1$
on $\overline\BN$. Since $\abs{P_r(z)-f(z)}\le(1-r)+\abs{f(rz)-f(z)}$ and $f$ is uniformly
continuous on the compact set $\{tz:\ z\in K,\ \tfrac12\le t\le1\}$, we have $P_r\to f$
uniformly on $K$ as $r\to1$, and we fix $r$ with $\sup_K\abs{P_r-f}<\eps/2$. By
Lemma~\ref{lem:ic-peak-estimates}(v),
$\sup_K\lvert g^{\Phi}_{P_r,c}-P_r\rvert\le2c\,\sup_K\abs\Phi<\eps/2$ for all small $c>0$.
\end{proof}

For the rest of this section, unless otherwise stated, $\Phi$ is the function
\begin{equation}\label{eq:ic-Phi}
\Phi:=\frac{1}{1-z_1^{2}},
\end{equation}
and we write $g_{P,c}$ for its peak functions $g^{\Phi}_{P,c}$. On $\overline\BN$ we have
$\abs{z_1}\le1$, with $z_1^{2}=1$ only at the two points $\pm\eone$, and expanding the square
gives
\begin{equation}\label{eq:ic-half}
2\,\Rea\bigl(1-z_1^{2}\bigr)-\bigl|1-z_1^{2}\bigr|^{2}=1-\abs{z_1}^{4}\ \ge\ 0 .
\end{equation}
In particular $\Rea(1-z_1^{2})>0$ on $\BN$. So $\Phi$ is holomorphic on $\BN$ with
$\Rea\Phi>0$, it extends to a continuous map $\overline\BN\to\overline{\Hpl}\cup\{\infty\}$,
and $\Phi^{-1}(\infty)=\{\pm\eone\}$. The quantities in the bounds of
Lemma~\ref{lem:ic-peak-estimates} satisfy
\begin{equation}\label{eq:ic-Phi-quantities}
\frac{1}{\Phi}=1-z_1^{2},
\qquad
\bigl|1-z_1^{2}\bigr|^{2}\le2\,\Rea\bigl(1-z_1^{2}\bigr),
\qquad
\frac{1}{\abs{\Phi+1}}=\frac{\lvert1-z_1^{2}\rvert}{\lvert2-z_1^{2}\rvert}
\ \ge\ \tfrac13\,\bigl|1-z_1^{2}\bigr|,
\end{equation}
the first inequality by \eqref{eq:ic-half} and the second because
$\lvert2-z_1^{2}\rvert\le3$. For this function the lemma reads as follows.

\begin{corollary}\label{cor:ic-peak-rates}
Let $P$, $c$ and $\rho$ be as in Definition~\ref{def:ic-peak}. The peak function
\begin{equation}\label{eq:ic-peak-z1}
g_{P,c}\;=\;\frac{2P\,(1-z_1^{2})+c\,(1-P)}{2\,(1-z_1^{2})+c\,(1-P)}
\end{equation}
is holomorphic on a neighborhood of $\overline\BN$. On $\overline\BN$ it has modulus at most
$1$, it takes the value $1$ exactly at $\pm\eone$, and
\begin{equation}\label{eq:ic-rates}
\begin{aligned}
\abs{1-g_{P,c}}\ &\le\ \frac{4}{c\,(1-\rho)}\,\bigl|1-z_1^{2}\bigr|,\\
\frac{1-\rho^{2}}{36\max(1,c)^{2}}\,\bigl|1-z_1^{2}\bigr|^{2}
\ \le\ 1-\abs{g_{P,c}}\ &\le\
\frac{8+16c}{c^{2}(1-\rho)^{2}}\,\Rea\bigl(1-z_1^{2}\bigr).
\end{aligned}
\end{equation}
\end{corollary}

\begin{proof}
The formula \eqref{eq:ic-peak-z1} is \eqref{eq:ic-peak} with numerator and denominator
multiplied by $1-z_1^{2}$. On $\overline\BN$ its denominator has real part at least
$c\,(1-\rho)$, because $\Rea(1-z_1^{2})\ge0$ and $\Rea(1-P)\ge1-\rho$ there; so the denominator
has no zero on a neighborhood of $\overline\BN$, and $g_{P,c}$ is holomorphic there. By
Lemma~\ref{lem:ic-peak-estimates}(vi), $\abs{g_{P,c}}\le1$ on $\overline\BN$, with
$g_{P,c}=1$ exactly at $\pm\eone$. The three bounds of \eqref{eq:ic-rates} are (ii),
(iv) and (iii) of that lemma with \eqref{eq:ic-Phi-quantities}; they hold on
$\BN$, and on $\overline\BN$ by continuity.
\end{proof}

\subsection{Aleksandrov interpolation and the classes \texorpdfstring{$X_0(G_0)$}{X0(G0)}}\label{sec:ic-aleksandrov}

We now pass from the peak functions to inner functions, by a theorem of Aleksandrov. It
concerns the class $\tilde A(\BN)$ of the functions $f\in H^\infty(\BN)$ which have a
continuous extension to $\BN \cup\Gamma_f$ for some set $\Gamma_f\subseteq\partial\BN$ of full
measure. This class contains the ball algebra.

\begin{theorem}[Aleksandrov {\cite[Chapter~5, Theorem~4.2.6]{Aleksandrov1994}}]\label{thm:ic-aleksandrov}
Let $g\in\tilde A(\BN)$, and suppose that there is $U\in\tilde A(\BN)$, $U\not\equiv0$, with
$\abs g+\abs U\le1$ on $\BN$. Then for every $G\in\tilde A(\BN)$ with $G\not\equiv0$ there is
an inner function $I$ on $\BN$ with
\[
I-g=G\,H\qquad\text{for some $H$ holomorphic on $\BN$};
\]
in particular $I=g$ on the zero set of $G$.
\end{theorem}

Universal inner functions on the ball were first obtained by Gauthier and Xiao \cite{GX2005},
from Aleksandrov's density theorem. Bayart \cite{BayartInner2008} obtained them for every sequence
of automorphisms $(\varphi_k)$ with $\abs{\varphi_k(\bzero)}\to1$, by means of the interpolation
theorem above, and Bayart and Gorkin \cite[proof of Theorem~2]{BG2007} carried the same
construction over to bounded symmetric domains. In both papers the universal function is an
infinite product of inner functions, and we prove the next theorem by the method which produces
one factor of that product. There a given function of $\B$ is approximated on a compact set by a
function $g$
of the ball algebra which takes the value $1$ at a boundary point and satisfies
$\abs g+\abs U\le1$ for some $U\not\equiv0$; Theorem~\ref{thm:ic-aleksandrov} is then applied
with a divisor
$G$ which vanishes to a high order at the origin and vanishes at the points, tending to that
boundary point, at which the values of the inner function are needed. The inner function $I$
which results
is close to $g$ on the compact set, because $I-g$ vanishes to a high order at the origin, and it
has the values of $g$ at those points, so that it tends to $1$ along them.

We change two things from \cite{BayartInner2008,BG2007}, because the construction of a frequently universal function needs the
values of $I$ at every point of the orbit of the origin, together with a rate at which they tend
to $1$. In
\cite{BayartInner2008,BG2007} the divisor is a Blaschke product of one variable composed with a
function of the ball algebra, and its zero set contains only a subsequence of the points in
question, sparse enough for the Blaschke condition; in Sections~\ref{sec:fuH-chapter}
and~\ref{sec:fuV-chapter} the divisor $G_0$ belongs to the ball algebra and vanishes on an
analytic set which contains the whole orbit. This is possible
because we iterate a single automorphism, whose orbit in normal form lies on a complex curve,
whereas the points $\varphi_k(\bzero)$ of an arbitrary sequence need not lie on such a curve. And where
the continuity
of $g$ at the boundary point suffices for universality, we take for $g$ the peak functions of
Section~\ref{sec:ic-peak}, for which $\abs{1-g}$ and $1-\abs g$ are bounded explicitly near
the two points $\pm\eone$.

\begin{definition}\label{def:ic-interpolant}
Let $\Phi$ be holomorphic on $\BN$ with $\Rea\Phi>0$, and suppose that, for a set
$\Gamma\subseteq\partial\BN$ of full measure, $\Phi$ extends to a continuous map
$\BN\cup\Gamma\to\overline{\Hpl}\cup\{\infty\}$. Let $G_0\in\tilde A(\BN)$ be not identically
zero, and put
\[
\calZ:=\{z\in\BN:\ G_0(z)=0\}.
\]
For $P$ and $c$ as in Definition~\ref{def:ic-peak} and an integer $M\ge1$, an \emph{inner
interpolant} of $(P,c,M)$ is an inner function $I$ on $\BN$ with
\begin{equation}\label{eq:ic-interpolant}
I-g^{\Phi}_{P,c}=G_0\,z_1^{M}\,H\qquad\text{for some $H$ holomorphic on $\BN$};
\end{equation}
in particular $I=g^{\Phi}_{P,c}$ on $\calZ$. We write $X^{\Phi}(G_0)$ for the set of the inner
interpolants of all such triples $(P,c,M)$, and $X_0(G_0)$ for this set when $\Phi$ is the
function \eqref{eq:ic-Phi}.
\end{definition}

The factor $z_1^{M}$ is there for the density of the class: it makes $I-g^{\Phi}_{P,c}$ vanish
to order $M$ at the origin.

\begin{theorem}\label{thm:ic-class}
Let $\Phi$, $G_0$, $\calZ$ and $X^{\Phi}(G_0)$ be as in Definition~\ref{def:ic-interpolant}.
\begin{enumerate}
\item[\textup{(a)}] Every $(P,c,M)$ has an inner interpolant, and every inner interpolant $I$ of
$(P,c,M)$ satisfies $\abs{I(z)-g^{\Phi}_{P,c}(z)}\le2\abs z^{M}$ for $z\in\BN$. The set
$X^{\Phi}(G_0)$ is dense in $\B(\BN)$.
\item[\textup{(b)}] Let $I$ be an inner interpolant of $(P,c,M)$, and put
$\rho:=\max_{\overline\BN}\abs P$. Then for every $z\in\calZ$
\[
\abs{1-I(z)}\ \le\ \frac{C_I}{\abs{\Phi(z)}},
\qquad
1-\abs{I(z)}\ \le\ \frac{4}{c^{2}(1-\rho)^{2}}\Bigl(\frac{1}{\abs{\Phi(z)}^{2}}+4c\,\Rea\frac{1}{\Phi(z)}\Bigr),
\]
where $C_I:=\frac{4}{c\,(1-\rho)}$.
\end{enumerate}
\end{theorem}

\begin{proof}
(a) Fix $(P,c,M)$, write $g:=g^{\Phi}_{P,c}$ and $\rho:=\max_{\overline\BN}\abs P$, and
let $\Gamma$ be as in Definition~\ref{def:ic-interpolant}. By Lemma~\ref{lem:ic-peak-estimates} the
function $g$ is holomorphic on $\BN$ with $\abs g<1$, and by its clause (vi) it extends
continuously to $\BN\cup\Gamma$; so $g\in\tilde A(\BN)$. Put
\[
U:=\frac{1-\rho^{2}}{4\max(1,c)^{2}}\cdot\frac{1}{(\Phi+1)^{2}} .
\]
We have $\abs{\Phi+1}\ge1$ wherever $\Phi$ is finite on $\BN\cup\Gamma$, and $(\Phi+1)^{-2}$
tends to $0$ where $\Phi$ tends to $\infty$. So $U$ is holomorphic and bounded on $\BN$, it has no
zero there, and it extends continuously to $\BN\cup\Gamma$; thus $U\in\tilde A(\BN)$. By
Lemma~\ref{lem:ic-peak-estimates}(iv), $\abs g+\abs U\le1$ on $\BN$. The function
$G:=G_0\,z_1^{M}$ lies in $\tilde A(\BN)$ and is not identically zero.
Theorem~\ref{thm:ic-aleksandrov} gives an inner function $I$ with $I-g=G\,H$ for some $H$
holomorphic on $\BN$, that is, an inner interpolant of $(P,c,M)$.

Now let $I$ be any inner interpolant of $(P,c,M)$ and put $F:=I-g$. Then $\abs F\le2$ on $\BN$.
For a unit vector $\xi$, \eqref{eq:ic-interpolant} gives
$F(\lambda\xi)=\lambda^{M}\xi_1^{M}\,G_0(\lambda\xi)\,H(\lambda\xi)$ for $\lambda\in\D$, and the
factor $\xi_1^{M}\,G_0(\lambda\xi)\,H(\lambda\xi)$ is holomorphic on $\D$. Its modulus is at most
$2/s^{M}$ on the circle $\abs\lambda=s<1$, hence on the disk $\abs\lambda\le s$ by the maximum
principle, and letting $s\to1$ gives $\abs{F(\lambda\xi)}\le2\abs\lambda^{M}$ on $\D$, which is
the bound of (a).

For the density let $f\in\B$, let $K\subseteq\BN$ be compact with $r:=\max_K\abs z<1$, and let
$\eps>0$. By Theorem~\ref{thm:ic-peak-density} there are $P$ and $c$ with
$\sup_K\abs{g^{\Phi}_{P,c}-f}<\eps/2$, and when $2r^{M}<\eps/2$ every inner interpolant $I$ of
$(P,c,M)$ satisfies $\sup_K\abs{I-f}<\eps$.

(b) By \eqref{eq:ic-interpolant}, $I=g^{\Phi}_{P,c}$ on $\calZ$, and the two bounds are
(ii) and (iii) of Lemma~\ref{lem:ic-peak-estimates}.
\end{proof}

\begin{remark}\label{rem:ic-chan-walmsley}
We take this opportunity to correct an error in \cite{ChanWalmsley}.
Theorem~\ref{thm:ic-aleksandrov} is quoted there with $H$ bounded
\cite[Lemma~16]{ChanWalmsley}, which is false in general, since no inner function is $1-z_1$
times a bounded function. The proof of the density lemma \cite[Lemma~17]{ChanWalmsley} uses
that bound, but the lemma is true nevertheless, and so are the results of \cite{ChanWalmsley}
which depend on it \cite[Theorems~18 and~19]{ChanWalmsley}. Indeed, the divisor in the proof
of that lemma vanishes to a high order at the origin, as Bayart's does
\cite{BayartInner2008}, so the argument for the bound in Theorem~\ref{thm:ic-class}(a)
applies there and needs no bound on $H$.
\end{remark}

For the function \eqref{eq:ic-Phi}, Theorem~\ref{thm:ic-class} and
Corollary~\ref{cor:ic-peak-rates} give the following.

\begin{corollary}\label{cor:ic-class-X0}
Let $\Phi$ be the function \eqref{eq:ic-Phi}, let $G_0\in\tilde A(\BN)$ be not
identically zero, and let $\calZ$ and $X_0(G_0)$ be as in Definition~\ref{def:ic-interpolant}.
\begin{enumerate}
\item[\textup{(a)}] Every $(P,c,M)$ has an inner interpolant, and $X_0(G_0)$ is dense in
$\B(\BN)$.
\item[\textup{(b)}] For every $I\in X_0(G_0)$ there are constants $C_I$ and $C_I'$ such that
for every $z\in\calZ$
\begin{equation}\label{eq:ic-class-rates}
\abs{1-I(z)}\ \le\ C_I\,\bigl|1-z_1^{2}\bigr|,
\qquad
1-\abs{I(z)}\ \le\ C_I'\,\Rea\bigl(1-z_1^{2}\bigr).
\end{equation}
\item[\textup{(c)}] For every $I\in X_0(G_0)$ there are constants $\widetilde C_I>0$ and
$C_I''$ such that for every $z\in\calZ$
\begin{equation}\label{eq:ic-axis}
\bigl|\,1-I(z)-\widetilde C_I\,(1-z_1)\,\bigr|\ \le\ C_I''\,\abs{1-z_1}^{2}.
\end{equation}
\end{enumerate}
\end{corollary}

\begin{proof}
(a) The function \eqref{eq:ic-Phi} extends to a continuous map
$\overline\BN\to\overline{\Hpl}\cup\{\infty\}$, so it satisfies the hypothesis of
Definition~\ref{def:ic-interpolant} with $\Gamma=\partial\BN$, and (a) is
Theorem~\ref{thm:ic-class}(a).

(b) Let $I$ be an inner interpolant of $(P,c,M)$, and put
$\rho:=\max_{\overline\BN}\abs P$. Since $I=g_{P,c}$ on $\calZ$, the first and the last
bound of \eqref{eq:ic-rates} give \eqref{eq:ic-class-rates} with $C_I=\frac{4}{c\,(1-\rho)}$,
the constant of Theorem~\ref{thm:ic-class}(b), and
$C_I'=\frac{8+16c}{c^{2}(1-\rho)^{2}}$.

(c) Let $I$, $(P,c,M)$ and $\rho$ be as in the proof of (b), and put
$\widetilde C_I:=4/c$. Since $I=g_{P,c}$ on $\calZ$, it suffices to prove the bound of
(c) with $g_{P,c}$ in place of $I$, and we prove it at every point of $\overline\BN$. By
\eqref{eq:ic-peak-z1},
\[
1-g_{P,c}-\frac{2}{c}\,(1-z_1^{2})
\ =\ -\,\frac{4\,(1-z_1^{2})^{2}}{c\,\bigl(2\,(1-z_1^{2})+c\,(1-P)\bigr)}\,,
\]
where $2\,(1-z_1^{2})+c\,(1-P)$ has real part at least $c\,(1-\rho)$ on $\overline\BN$, as in the
proof of Corollary~\ref{cor:ic-peak-rates}. Moreover
$\tfrac{2}{c}\,(1-z_1^{2})-\widetilde C_I\,(1-z_1)=-\tfrac{2}{c}\,(1-z_1)^{2}$ and
$\bigl|1-z_1^{2}\bigr|=\abs{1-z_1}\,\abs{1+z_1}\le2\,\abs{1-z_1}$. Hence
\[
\bigl|\,1-g_{P,c}-\widetilde C_I\,(1-z_1)\,\bigr|
\ \le\ \Bigl(\frac{2}{c}+\frac{16}{c^{2}(1-\rho)}\Bigr)\abs{1-z_1}^{2},
\]
which is \eqref{eq:ic-axis} with
$C_I''=\frac{2}{c}+\frac{16}{c^{2}(1-\rho)}$.
\end{proof}

\standalonebib

\section{The non-elliptic automorphisms of the ball}\label{sec:class-chapter}

In this section we recall the classification of the non-elliptic automorphisms of $\BN$ up to
conjugacy, which divides the parabolic ones into the vertical and the Heisenberg type, and we
compute the orbit of the origin under an automorphism in normal form, with the rates at which
it converges to the fixed points. The normal forms and these rates are what
Sections~\ref{sec:fuH-chapter} and~\ref{sec:fuV-chapter} use. The classification goes back to
Chen and Greenberg \cite[Propositions~3.2.3 and~4.1.1, Lemma~3.4.2]{ChenGreenberg1974} in
complex hyperbolic geometry; for linear fractional maps of the ball, the normal forms were
obtained by Bayart \cite{Bayart2010ParabolicBall} in the parabolic case and by Bayart and
Charpentier \cite{BayartCharpentier2013} in the hyperbolic case. We derive these results in our
coordinates, which are not those of these sources (Section~\ref{sec:class-stabilizer}
compares the conventions).

\subsection{Preliminaries}\label{sec:class-prelim}

This section collects what is used for both families: the fixed points of a non-elliptic automorphism on
the sphere, the Siegel half-space, the automorphisms which fix $\eone$, and the normal form.

\subsubsection{Fixed points on the sphere}\label{sec:class-fixed-points}

We use two facts about $\Aut(\BN)$ from \cite[Section~2.2]{Rudin1980}. For every $a\in\BN$ there is
an involution in $\Aut(\BN)$ which exchanges $\bzero$ and $a$; we fix the one given there and call it
$\sigma_a$. An automorphism which fixes $\bzero$ is unitary, so every automorphism is a unitary
composed with some $\sigma_a$. By the next lemma, every automorphism is of exactly
one of the three kinds defined in Section~\ref{sec:intro}: elliptic, parabolic or hyperbolic.

\begin{lemma}[{\cite[2.4.5--2.4.6]{Rudin1980}, \cite{Herve1963,MacCluer1983}}]\label{lem:class-dw}
Let $\varphi$ be a non-elliptic automorphism of $\BN$. Then $\varphi$ has exactly one or exactly two fixed
points on $\partial\BN$, so it is parabolic or hyperbolic, and for every $z\in\BN$ the iterates
$\varphi^{[n]}(z)$ converge, as $n\to\infty$, to one of them, which does not depend on $z$: the
Denjoy--Wolff point of $\varphi$.
\end{lemma}

Indeed, a non-elliptic automorphism $\varphi$ has at most two fixed points on the sphere, by a theorem of
Hayden and Suffridge \cite{HaydenSuffridge1971}, \cite[2.4.5--2.4.6]{Rudin1980}. The iterates of every point
of $\BN$ converge to one and the same point $p\in\partial\BN$: this is the Denjoy--Wolff theorem for the
ball, due to Herv\'e \cite{Herve1963} and to MacCluer \cite{MacCluer1983}, which holds for every holomorphic
self-map of $\BN$ without a fixed point in $\BN$. And $p$ is fixed, since
$\varphi(p)=\lim_{n\to\infty}\varphi^{[n+1]}(\bzero)=p$ by the continuity of $\varphi$ on $\overline{\BN}$.

So the fixed point of a parabolic automorphism is its Denjoy--Wolff point, and so is one of the two fixed
points of a hyperbolic automorphism; the other one is its repelling fixed point. The inverse
$\varphi^{-1}$ has the same fixed points as $\varphi$, so it is non-elliptic as well, and its Denjoy--Wolff
point is one of them.

The fixed points of a non-elliptic automorphism can be moved to $\eone$ and $-\eone$, since
$\Aut(\BN)$ acts doubly transitively on $\partial\BN$ \cite[Proposition~2.2.1]{ChenGreenberg1974};
when there is only one, a unitary map suffices, since the unitary group of $\mathbb C^N$ acts
transitively on $\partial\BN$.

\begin{lemma}\label{lem:class-wlog-e1}
Let $\varphi$ be a non-elliptic automorphism of $\BN$ with Denjoy--Wolff point
$p\in\partial\BN$ \textup(and, when $\varphi$ is hyperbolic, repelling fixed point
$q\in\partial\BN$\textup). There is an automorphism $\sigma\in\Aut(\BN)$ with
$\sigma(p)=\eone$ \textup(and, in the hyperbolic case, $\sigma(q)=-\eone$\textup); in the
parabolic case $\sigma$ may be taken to be a unitary.
\end{lemma}

\subsubsection{The Siegel half-space and the Cayley transform}\label{sec:class-siegel}

The role played in one variable by the right half-plane and the Cayley map is played, in several variables,
by the \emph{Siegel half-space}
\begin{equation}\label{eq:class-siegel}
\HN:=\bigl\{w=(w_1,w')\in\mathbb C\times\mathbb C^{N-1}:\Rea w_1>\abs{w'}^2\bigr\},
\qquad
\partial\HN=\bigl\{\Rea w_1=\abs{w'}^2\bigr\},
\end{equation}
to whose closure we add the point at infinity $\infty$ of the one-point compactification
$\overline{\HN}\cup\{\infty\}$, and by the \emph{Cayley transform} $\Cay:\BN \to\HN$,
\begin{equation}\label{eq:class-cayley}
\Cay(z_1,z'):=\Bigl(\frac{1+z_1}{1-z_1},\ \frac{z'}{1-z_1}\Bigr),
\qquad
\Cay^{-1}(w_1,w')=\Bigl(\frac{w_1-1}{w_1+1},\ \frac{2w'}{w_1+1}\Bigr).
\end{equation}
The Cayley transform is a biholomorphism of $\BN$ onto $\HN$ which maps $\bzero$ to $(1,\bzero)$, and it
extends to a homeomorphism of $\overline{\BN}$ onto $\overline{\HN}\cup\{\infty\}$ which maps $\eone$ to
$\infty$ \cite[2.3.1]{Rudin1980}. As with points, we write $F=(F_1,F')$ for a map $F$ with values in
$\mathbb C\times\mathbb C^{N-1}$.

Two identities, obtained by substitution in \eqref{eq:class-cayley}, relate the two domains: for
$w\in\mathbb C^N$ with $w_1\neq-1$,
\begin{equation}\label{eq:class-cayley-id-1}
1-\Cay^{-1}_1(w)=\frac{2}{w_1+1}
\end{equation}
and
\begin{equation}\label{eq:class-cayley-id-2}
1-\abs{\Cay^{-1}(w)}^2=\frac{4\bigl(\Rea w_1-\abs{w'}^2\bigr)}{\abs{w_1+1}^2}.
\end{equation}
We call $\Rea w_1-\abs{w'}^2$ the \emph{height} of $w$; by \eqref{eq:class-cayley-id-2}
it measures the distance from $\Cay^{-1}(w)$ to the sphere. At $w=\Cay(z)$, $z_1\neq1$, where
$\abs{w_1+1}=2/\abs{1-z_1}$ by \eqref{eq:class-cayley-id-1}, the second identity reads
$\Rea \Cay_1(z)-\abs{\Cay'(z)}^2=(1-\abs z^2)/\abs{1-z_1}^2$; so $z\in\BN$ if and only if
$\Rea \Cay_1(z)>\abs{\Cay'(z)}^2$.

\subsubsection{The automorphisms fixing \texorpdfstring{$\eone$}{e\_1}}\label{sec:class-stabilizer}

Every automorphism of $\HN$ is $\Cay\circ\varphi\circ\Cay^{-1}$ for an automorphism $\varphi$ of $\BN$. So
it extends to a homeomorphism of $\overline{\HN}\cup\{\infty\}$, and since $\Cay(\eone)=\infty$ it fixes
$\infty$ if and only if $\varphi$ fixes $\eone$:
\begin{equation}\label{eq:class-stabilizer}
\bigl\{\varphi\in\Aut(\BN):\ \varphi(\eone)=\eone \bigr\}
=\bigl\{\Cay^{-1}\circ\psi\circ\Cay:\ \psi\in\Aut(\HN),\ \psi(\infty)=\infty\bigr\}.
\end{equation}
We describe the automorphisms of $\HN$ which fix $\infty$ through three families of affine maps: the
Heisenberg translations, the dilations, and the rotations of the transverse variables.

The \emph{Heisenberg group} is $H^{N-1}:=\R \times\mathbb C^{N-1}$ with the multiplication
\begin{equation}\label{eq:class-heisenberg-mult}
(t_1,\zeta_1)\cdot(t_2,\zeta_2):=\bigl(t_1+t_2+2\,\mathrm{Im}\,\langle\zeta_2,\zeta_1\rangle,\ \zeta_1+\zeta_2\bigr).
\end{equation}
Its identity is $(0,\bzero)$, the inverse of $(t,\zeta)$ is $(-t,-\zeta)$, and its center is
$\R \times\{\bzero \}$; it is abelian only when $N=1$, where $H^0=\R $. For $(t,\zeta)\in H^{N-1}$ the
\emph{Heisenberg translation} $T_{(t,\zeta)}:\mathbb C^N\to\mathbb C^N$ is
\begin{equation}\label{eq:class-heisenberg-translation}
T_{(t,\zeta)}(w_1,w'):=\bigl(w_1+it+2\langle w',\zeta\rangle+\abs\zeta^2,\ w'+\zeta\bigr).
\end{equation}
For $\alpha>0$ and a unitary map $U$ of $\mathbb C^{N-1}$, the \emph{dilation} $D_\alpha$ and the
\emph{transverse rotation} $R_U$ are the linear maps
\begin{equation}\label{eq:class-dilation-rotation}
D_\alpha(w_1,w'):=(\alpha w_1,\ \sqrt\alpha\,w'),\qquad R_U(w_1,w'):=(w_1,\ Uw').
\end{equation}

We use the \emph{right} half-space $\Rea w_1>\abs{w'}^2$ and the Cayley transform of
\cite[Section~1]{BracciContrerasDiazMadrigal2007}. Our three main sources, Rudin \cite{Rudin1980}, Bayart
\cite{Bayart2010ParabolicBall} and Bayart and Charpentier \cite{BayartCharpentier2013}, use the upper half-space
$\Ima w_1>\abs{w'}^2$, and their Cayley transform is $i\,\Cay$ \cite[2.3.1]{Rudin1980}. A formula quoted from them is
therefore to be compared with ours after the change of variable $w\mapsto-iw$, which maps the upper half-space onto
$\HN$. This change of variable commutes with the dilations and the rotations, so that the non-isotropic dilation
$\delta_s(w)=(s^2w_1,sw')$ of \cite[2.3.2]{Rudin1980} is our $D_\alpha$ with $\alpha=s^2$, and it carries the
translation $h_a$ of \cite[2.3.3]{Rudin1980} to our $T_{(t,\zeta)}$ with $t=-\Rea a_1$ and $\zeta=-ia'$. For an
automorphism, Bayart's normal form of a parabolic linear fractional map \cite[Section~2.3]{Bayart2010ParabolicBall}
is, in the upper half-space, the map $(z,u,v)\mapsto(z+2i\langle u,a\rangle+b,\ u+a,\ Dv)$ with $\Ima b=\abs a^2$ and
$D$ a diagonal unitary matrix without the eigenvalue $1$, which is our $T_{(t,\zeta)}R_U$ with $t=-\Rea b$,
$\zeta=(-ia,\bzero)$ and $U=I\oplus D$; and the normal form of a hyperbolic linear fractional map of Bayart and
Charpentier \cite[Proposition~2.3]{BayartCharpentier2013} is, for an automorphism, the map
$(z,w)\mapsto(\lambda z,Dw)$ with $D$ diagonal and its entries of modulus $\sqrt\lambda$, which is our
$D_\alpha R_U$ with $\alpha=\lambda$ and $U=D/\sqrt\lambda$.
These two papers define a parabolic map and a hyperbolic map by the boundary dilation coefficient
$\alpha(\varphi)\in(0,1]$ at the Denjoy--Wolff point \cite[Theorem~1.2]{BayartCharpentier2013}, which is $1$ for
the first and less than $1$ for the second, and we define them by their fixed points. For automorphisms the two
definitions agree, and the number $\alpha$ of our $D_\alpha$ is $1/\alpha(\varphi)$
\cite[Theorem~2.2]{BayartCharpentier2013}, \cite[Section~2.2]{Bayart2010ParabolicBall}.

The next lemma records how the dilations and the rotations act on $\HN$.

\begin{lemma}[{\cite[2.3.2]{Rudin1980}, \cite[Section~2.2]{BayartCharpentier2013}}]\label{lem:class-dilation-rotation}
For every $\alpha>0$ and every unitary map $U$ of $\mathbb C^{N-1}$:
\begin{enumerate}
\item[\textup{(i)}] The maps $D_\alpha$ and $R_U$ are automorphisms of $\HN$ which fix $\infty$, and they
commute: $D_\alpha R_U=R_U D_\alpha$.
\item[\textup{(ii)}] The dilation $D_\alpha$ fixes $\bzero$, and it multiplies the height
$\Rea w_1-\abs{w'}^2$ by $\alpha$.
\item[\textup{(iii)}] The rotation $R_U$ fixes every point of the axis $\{w'=\bzero \}$, in particular
$(1,\bzero)$, and it preserves the height.
\end{enumerate}
\end{lemma}

\begin{proof}
(ii) The map $D_\alpha$ is linear, so it fixes $\bzero$, and
$\Rea(\alpha w_1)-\abs{\sqrt\alpha\,w'}^2=\alpha(\Rea w_1-\abs{w'}^2)$.

(iii) We have $R_U(w_1,\bzero)=(w_1,\bzero)$ and $\abs{Uw'}=\abs{w'}$.

(i) The maps $D_\alpha$ and $R_U$ are invertible linear maps of $\mathbb C^N$, with inverses
$D_{1/\alpha}$ and $R_{U^*}$ of the same kind, so they fix $\infty$ and, by (ii) and (iii),
they map $\HN$ onto $\HN$; and $D_\alpha R_U(w)=(\alpha w_1,\sqrt\alpha\,Uw')=R_UD_\alpha(w)$.
\end{proof}

The next lemma collects the properties of the translations; (i)--(iii) are in
\cite[2.3.3]{Rudin1980}, and the description (v) of the automorphisms which fix $\infty$ is displayed, in
the upper half-space, at \cite[p.~1670]{Bayart2010ParabolicBall}. We derive (v) from Cartan's theorem.

\begin{lemma}[{\cite[2.3.3]{Rudin1980}}]\label{lem:class-heisenberg}
Let $(t,\zeta),(s,\eta)\in H^{N-1}$.
\begin{enumerate}
\item[\textup{(i)}] The translation $T_{(t,\zeta)}$ preserves $\HN$ and $\partial\HN$; indeed
$\Rea T_{(t,\zeta),1}(w)-\abs{T_{(t,\zeta)}'(w)}^2=\Rea w_1-\abs{w'}^2$ for all $w$.
\item[\textup{(ii)}] We have $T_{(t,\zeta)}\circ T_{(s,\eta)}=T_{(t,\zeta)\cdot(s,\eta)}$ with the
multiplication~\eqref{eq:class-heisenberg-mult}.
\item[\textup{(iii)}] The map $T_{(t,\zeta)}$ is a biholomorphism of $\HN$ fixing $\infty$, with inverse
$T_{(-t,-\zeta)}$.
\item[\textup{(iv)}] The translations act simply transitively on $\partial\HN \setminus\{\infty\}$: for
every $p=(p_1,p')\in\partial\HN \setminus\{\infty\}$ the unique $(t,\zeta)\in H^{N-1}$ with
$T_{(t,\zeta)}(\bzero)=p$ is $(t,\zeta)=(\Ima p_1,\,p')$.
\item[\textup{(v)}] The automorphisms of $\HN$ which fix $\infty$ are the maps $T_{(x,\gamma)}D_\mu R_U$ with
$(x,\gamma)\in H^{N-1}$, $\mu>0$ and $U$ a unitary map of $\mathbb C^{N-1}$, and each of them is of this form
in exactly one way.
\end{enumerate}
\end{lemma}

\begin{proof}
(i) Expanding,
$\Rea\bigl(w_1+it+2\langle w',\zeta\rangle+\abs\zeta^2\bigr)-\abs{w'+\zeta}^2
=\Rea w_1+2\Rea\langle w',\zeta\rangle+\abs\zeta^2-\abs{w'}^2-2\Rea\langle w',\zeta\rangle-\abs\zeta^2$,
which is $\Rea w_1-\abs{w'}^2$.

(ii) Substituting, the first coordinate of $T_{(t,\zeta)}T_{(s,\eta)}(w)$ is
$w_1+i(t+s)+2\langle w',\zeta+\eta\rangle+\abs\eta^2+\abs\zeta^2+2\langle\eta,\zeta\rangle$ and the second
is $w'+\zeta+\eta$; since
$\abs\eta^2+\abs\zeta^2+2\langle\eta,\zeta\rangle=\abs{\zeta+\eta}^2+2i\,\Ima\langle\eta,\zeta\rangle$, this is
$T_{(t+s+2\Ima\langle\eta,\zeta\rangle,\ \zeta+\eta)}$, as \eqref{eq:class-heisenberg-mult} requires.

(iii) By (ii), $T_{(t,\zeta)}T_{(-t,-\zeta)}=T_{(0,\bzero)}=\mathrm{id}$, so
$T_{(t,\zeta)}$ is a polynomial automorphism of $\mathbb C^N$ with polynomial inverse; it extends to a
homeomorphism of the one-point compactification fixing $\infty$, and it maps $\HN$ onto $\HN$ by
(i).

(iv) We have $T_{(t,\zeta)}(\bzero)=(it+\abs\zeta^2,\zeta)$, and $p\in\partial\HN \setminus\{\infty\}$
means $\Rea p_1=\abs{p'}^2$; so $T_{(t,\zeta)}(\bzero)=p$ holds exactly when $\zeta=p'$ and
$t=\Ima p_1$.

(v) Each map $T_{(x,\gamma)}D_\mu R_U$ is an automorphism of $\HN$ which fixes $\infty$, by
(iii) and Lemma~\ref{lem:class-dilation-rotation}\,(i). Conversely, let $\psi$ be an automorphism
of $\HN$ fixing $\infty$, and put $w:=\psi(1,\bzero)\in\HN$, $\mu:=\Rea w_1-\abs{w'}^2>0$ and
$(x,\gamma):=(\Ima w_1,w')$. Then $T_{(x,\gamma)}D_\mu(1,\bzero)=(\mu+\abs\gamma^2+ix,\gamma)=w$, so
$D_\mu^{-1}T_{(x,\gamma)}^{-1}\psi$ is an automorphism of $\HN$ which fixes $\infty$ and $(1,\bzero)$, and by
\eqref{eq:class-stabilizer} its conjugate $\Cay^{-1}D_\mu^{-1}T_{(x,\gamma)}^{-1}\psi\,\Cay$ is an automorphism of
$\BN$ which fixes $\eone$ and $\bzero$. An automorphism of $\BN$ fixing $\bzero$ is a unitary map
(Cartan's theorem, \cite[2.1.3 and~2.2.5]{Rudin1980}); this one fixes $\eone$, so it is
$(z_1,z')\mapsto(z_1,Uz')$ with $U$ unitary, and its Cayley conjugate is $R_U$ by
\eqref{eq:class-cayley}. Hence $\psi=T_{(x,\gamma)}D_\mu R_U$. For uniqueness,
$T_{(x,\gamma)}D_\mu R_U(1,\bzero)=(\mu+\abs\gamma^2+ix,\gamma)$ determines $(x,\gamma,\mu)$, and then
$R_U=D_\mu^{-1}T_{(x,\gamma)}^{-1}\psi$ determines $U$.
\end{proof}

By Lemma~\ref{lem:class-heisenberg}\,(ii) and the group law~\eqref{eq:class-heisenberg-mult}, the
$n$-th iterate of a translation
is $T_{(t,\zeta)}^{[n]}=T_{(nt,n\zeta)}$ for every $n\in\mathbb Z$, that is,
\begin{equation}\label{eq:class-heisenberg-iterate}
T_{(t,\zeta)}^{[n]}(w_1,w')=\bigl(w_1+int+2n\langle w',\zeta\rangle+n^2\abs\zeta^2,\ w'+n\zeta\bigr).
\end{equation}

The rotations and the dilations act on the translations by conjugation. Substituting in
\eqref{eq:class-heisenberg-translation}, for $(s,\xi)\in H^{N-1}$, $\mu>0$ and $W$ unitary,
\begin{equation}\label{eq:class-conj-rot-dil}
R_WT_{(s,\xi)}R_W^{-1}=T_{(s,W\xi)},\qquad D_\mu T_{(s,\xi)}D_\mu^{-1}=T_{(\mu s,\sqrt\mu\,\xi)},
\end{equation}
because $\langle W^{-1}w',\xi\rangle=\langle w',W\xi\rangle$ and $\abs{W\xi}=\abs\xi$; so the translations form a
normal subgroup of the stabilizer of $\infty$. A translation $T_{(0,\eta)}$, $\eta\in\mathbb C^{N-1}$,
conjugates $T_{(s,\xi)}R_W$ to another map of this form:
\begin{equation}\label{eq:class-conj-translation}
\begin{gathered}
T_{(0,\eta)}\,T_{(s,\xi)}R_W\,T_{(0,\eta)}^{-1}=T_{(\tau,\ \xi+(I-W)\eta)}\,R_W,\\
\tau:=s+2\Ima \langle\xi,\eta\rangle-2\Ima \langle W\eta,\eta\rangle-2\Ima \langle W\eta,\xi\rangle .
\end{gathered}
\end{equation}
Indeed, by \eqref{eq:class-conj-rot-dil} and Lemma~\ref{lem:class-heisenberg}\,(iii) the
left side is $T_{(0,\eta)}T_{(s,\xi)}T_{(0,-W\eta)}R_W$, and by (ii) of that lemma the product of the
three translations is $T_{(0,\eta)\cdot(s,\xi)\cdot(0,-W\eta)}$, where
$(0,\eta)\cdot(s,\xi)\cdot(0,-W\eta)=(\tau,\ \xi+(I-W)\eta)$ by the group law~\eqref{eq:class-heisenberg-mult}.
Finally, if $W\xi=\xi$, then
$T_{(s,\xi)}$ and $R_W$ commute by \eqref{eq:class-conj-rot-dil}, and by \eqref{eq:class-heisenberg-iterate}
\begin{equation}\label{eq:class-screw-power}
\bigl(T_{(s,\xi)}R_W\bigr)^{[n]}=T_{(ns,n\xi)}R_{W^{n}}\qquad(n\in\mathbb Z).
\end{equation}

By Lemma~\ref{lem:class-heisenberg}\,(i) and
Lemma~\ref{lem:class-dilation-rotation}\,(ii),(iii), the translations and the rotations preserve the
height and $D_\mu$ multiplies it by $\mu$. So, for $\psi=T_{(x,\gamma)}D_\mu R_U$ and every $w\in\mathbb C^N$,
\begin{equation}\label{eq:class-height}
\Rea\psi_1(w)-\abs{\psi'(w)}^2=\mu\,\bigl(\Rea w_1-\abs{w'}^2\bigr),
\end{equation}
and $\psi$ maps each set $\{\Rea w_1-\abs{w'}^2=c\}$, $c>0$, onto itself if $\mu=1$ and onto another one if
$\mu\neq1$.

\subsubsection{The normal form}\label{sec:class-normal-form}

Let $\varphi$ be a non-elliptic automorphism of $\BN$ with Denjoy--Wolff point $\eone$. Then $\Cay\varphi\Cay^{-1}$
fixes $\infty$, so by Lemma~\ref{lem:class-heisenberg}\,(v) it is a translation composed with a
dilation and a rotation, $T_{(t,\zeta)}D_\alpha R_U$, in exactly one way.

\begin{definition}\label{def:class-normal-form}
A non-elliptic automorphism $\varphi$ of $\BN$ is \emph{in normal form} if its Denjoy--Wolff point is $\eone$ and
the three factors of
\[
\Cay\circ\varphi\circ\Cay^{-1}=T_{(t,\zeta)}\,D_\alpha\,R_U
\]
commute with one another. Then $(t,\zeta)$ is its \emph{translation part}, $\alpha$ its \emph{dilation parameter} and
$U$ its \emph{rotation}. A \emph{normal form} of a non-elliptic automorphism $\varphi$ is an automorphism in normal form
which is conjugate to $\varphi$ in $\Aut(\BN)$.
\end{definition}

Since the three factors commute, the iterates of an automorphism in normal form are computed factor by factor: if
$\varphi$ is in normal form, then for every $n\in\mathbb Z$
\begin{equation}\label{eq:class-nf-iterates}
\begin{aligned}
\Cay\circ\varphi^{[n]}\circ\Cay^{-1}&=T_{(nt,n\zeta)}\,D_{\alpha^n}R_{U^n},\\
\Cay\bigl(\varphi^{[n]}(\bzero)\bigr)&=\bigl(\alpha^n+int+n^2\abs\zeta^2,\ n\zeta\bigr).
\end{aligned}
\end{equation}
The first identity holds by \eqref{eq:class-heisenberg-iterate}. The second follows from it: the rotation
$R_{U^n}$ fixes the point $(1,\bzero)=\Cay(\bzero)$, the dilation $D_{\alpha^n}$ maps it to $(\alpha^n,\bzero)$, and
\eqref{eq:class-heisenberg-translation} gives the value of $T_{(nt,n\zeta)}$ at that point. This
is why the normal form is used: the orbit of the origin is explicit, and Lemmas~\ref{lem:class-hyperbolic-orbit}
and~\ref{lem:class-parabolic-orbit} read off from \eqref{eq:class-nf-iterates} the rates at which it approaches the fixed points.

The next theorem says that every non-elliptic automorphism has a normal form, and that a normal form has one of two
shapes, according as the automorphism is hyperbolic or parabolic. Its proof uses the classification theorems of the
next two sections, Theorems~\ref{thm:class-hyperbolic} and~\ref{thm:class-parabolic}, whose proofs do not
use it.

\begin{theorem}\label{thm:class-normal-form}
Every non-elliptic automorphism $\varphi$ of $\BN$ has a normal form. If $\varphi_0$ is a normal form of $\varphi$, with
translation part $(t,\zeta)$, dilation parameter $\alpha$ and rotation $U$, then exactly one of the following holds.
\begin{enumerate}[label=\textup{(\alph*)},leftmargin=2.4em]
\item The automorphism $\varphi$ is hyperbolic, $\alpha>1$ and $(t,\zeta)=(0,\bzero)$, so that
\[
\Cay\circ\varphi_0\circ\Cay^{-1}=D_\alpha R_U ,
\]
and the repelling fixed point of $\varphi_0$ is $-\eone$.
\item The automorphism $\varphi$ is parabolic, $\alpha=1$, $U\zeta=\zeta$ and $(t,\zeta)\neq(0,\bzero)$, so that
\[
\Cay\circ\varphi_0\circ\Cay^{-1}=T_{(t,\zeta)}R_U .
\]
\end{enumerate}
\end{theorem}

\begin{proof}
By \eqref{eq:class-conj-rot-dil}, $R_U$ commutes with $T_{(t,\zeta)}$ if and only if $U\zeta=\zeta$, and $D_\alpha$
commutes with $T_{(t,\zeta)}$ if and only if $\alpha=1$ or $(t,\zeta)=(0,\bzero)$, because
$T_{(s,\xi)}(\bzero)=(is+\abs\xi^2,\xi)$ determines $(s,\xi)$. If $\alpha=1$ and $(t,\zeta)=(0,\bzero)$, then
$\Cay\varphi_0\Cay^{-1}=R_U$ fixes $(1,\bzero)=\Cay(\bzero)$, which is excluded because $\varphi_0$ is not elliptic. If
$(t,\zeta)=(0,\bzero)$ and $\alpha\neq1$, then $\Cay(\varphi_0^{[n]}(\bzero))=(\alpha^n,\bzero)$ by
\eqref{eq:class-nf-iterates}, which tends to $\infty=\Cay(\eone)$ only if $\alpha>1$. So $\varphi_0$ has the shape of
(a) or that of (b). In the first case $\varphi_0$ is hyperbolic, with repelling fixed point $-\eone$, by
the converse in Theorem~\ref{thm:class-hyperbolic}, and in the second it is parabolic, by the converse in
Theorem~\ref{thm:class-parabolic}. An automorphism which conjugates $\varphi$ to $\varphi_0$ is a homeomorphism of
$\overline{\BN}$ and carries the fixed points of $\varphi$ to those of $\varphi_0$, so $\varphi$ is hyperbolic or parabolic
according as $\varphi_0$ is. This proves that (a) or (b) holds, and by
definition only one of them can.

It remains to find a normal form. By Lemma~\ref{lem:class-wlog-e1}, $\varphi$ is conjugate to an automorphism $\varphi_1$ with
Denjoy--Wolff point $\eone$ and, if $\varphi$ is hyperbolic, repelling fixed point $-\eone$. If $\varphi$ is hyperbolic,
then $\Cay\varphi_1\Cay^{-1}=D_\alpha R_U$ by Theorem~\ref{thm:class-hyperbolic}, so $\varphi_1$ is in normal form. If
$\varphi$ is parabolic, Theorem~\ref{thm:class-parabolic}\,(b) conjugates $\varphi_1$ to an automorphism in
normal form.
\end{proof}

\subsection{Hyperbolic automorphisms}\label{sec:class-hyperbolic}

A hyperbolic automorphism has an attracting and a repelling fixed point on the sphere, as in the disk. When
these are $\eone$ and $-\eone$, the automorphism is determined by a pair
$(\alpha,U)$: a dilation parameter $\alpha>1$, as in the disk, and a rotation $U$ of
the transverse variables. Up to conjugacy this is the normal form of Bayart and Charpentier
\cite[Proposition~2.3]{BayartCharpentier2013} for an automorphism, in our coordinates
(Section~\ref{sec:class-stabilizer}); they bring the unitary factor to diagonal form as well.

The next theorem says a little more than the conjugacy statement: a hyperbolic automorphism is in normal form as soon
as its Denjoy--Wolff point is $\eone$ and its repelling fixed point is $-\eone$, and the pair $(\alpha,U)$ is then
unique. Its proof determines the automorphisms which fix $\pm\eone$, by the decomposition of
Lemma~\ref{lem:class-heisenberg}\,(v).

\begin{theorem}[Bayart and Charpentier {\cite[Proposition~2.3]{BayartCharpentier2013}}]\label{thm:class-hyperbolic}
Let $\varphi$ be a hyperbolic automorphism of $\BN$ with Denjoy--Wolff point $\eone$ and repelling fixed
point $-\eone$. There is a unique pair $(\alpha,U)$, with $\alpha>1$ and $U$ a unitary map of
$\mathbb C^{N-1}$, such that
\begin{equation}\label{eq:class-hyperbolic-conj}
\Cay\circ\varphi\circ\Cay^{-1}=D_\alpha\circ R_U=R_U\circ D_\alpha .
\end{equation}
Conversely, for every $\alpha>1$ and every unitary $U$, the automorphism $\Cay^{-1}D_\alpha R_U\,\Cay$ is
hyperbolic, with Denjoy--Wolff point $\eone$ and repelling fixed point $-\eone$. Two such automorphisms,
with pairs $(\alpha,U)$ and $(\alpha',U')$, are conjugate in $\Aut(\BN)$ if and only if $\alpha'=\alpha$ and
$U'=WUW^{*}$ for some unitary $W$; in particular the dilation parameter $\alpha$ is a conjugacy
invariant.
\end{theorem}

\begin{proof}
Put $\psi:=\Cay\varphi\Cay^{-1}$. Since $\varphi$ fixes $\pm\eone$, $\psi$ fixes $\infty=\Cay(\eone)$ and
$\bzero=\Cay(-\eone)$. An automorphism of $\HN$ which fixes $\infty$ and $\bzero$ is a map $D_\alpha R_U$:
by Lemma~\ref{lem:class-heisenberg}\,(v) it is $T_{(x,\gamma)}D_\alpha R_U$, and since $D_\alpha R_U$
fixes $\bzero$ (Lemma~\ref{lem:class-dilation-rotation}\,(ii),(iii)), so does $T_{(x,\gamma)}$, which
forces $(x,\gamma)=(0,\bzero)$ by Lemma~\ref{lem:class-heisenberg}\,(iv). So $\psi=D_\alpha R_U$ for a
unique pair $(\alpha,U)$ with $\alpha>0$ and $U$ unitary, and the factors commute by
Lemma~\ref{lem:class-dilation-rotation}\,(i).
So $\varphi$ is in normal form, with translation part $(0,\bzero)$, and $\Cay(\varphi^{[n]}(\bzero))=(\alpha^n,\bzero)$ by
\eqref{eq:class-nf-iterates}, i.e.\ $\varphi^{[n]}(\bzero)=\bigl(\tfrac{\alpha^n-1}{\alpha^n+1},\bzero \bigr)$, which converges to $\eone$
if and only if $\alpha>1$ (it is constant if $\alpha=1$ and tends to $-\eone$ if $\alpha<1$); as
the iterates converge to the Denjoy--Wolff point $\eone$ (Lemma~\ref{lem:class-dw}), $\alpha>1$.

Conversely, for $\alpha>1$ and $U$ unitary, the map $D_\alpha R_U$ fixes $\infty$, and a
finite fixed point satisfies $\alpha w_1=w_1$ and $\sqrt\alpha\,Uw'=w'$, forcing $w=\bzero$ because
$\sqrt\alpha\,U$ has no eigenvalue $1$; so $\Cay^{-1}D_\alpha R_U\,\Cay$ fixes exactly $\pm\eone$ on $\overline{\BN}$,
with $\eone$ attracting by the computation just made: a hyperbolic automorphism in the stated
normalization.

For the last statement, let $\varphi$ and $\varphi'$ be two such automorphisms, with pairs $(\alpha,U)$ and
$(\alpha',U')$, and let $\sigma\varphi\sigma^{-1}=\varphi'$ with $\sigma\in\Aut(\BN)$. Then $\sigma$ carries the
Denjoy--Wolff point of $\varphi$ to that of $\varphi'$ and the repelling fixed point to the repelling fixed
point, so $\sigma$ fixes $\pm\eone$, and $\Cay\sigma\Cay^{-1}=D_\mu R_W$ for some $\mu>0$ and some unitary $W$, as
for $\psi$. Since
\[
(D_\mu R_W)(D_\alpha R_U)(D_\mu R_W)^{-1}=D_\alpha R_{WUW^{*}},
\]
the uniqueness of the pair gives $\alpha'=\alpha$ and $U'=WUW^{*}$. Conversely, if $\alpha'=\alpha$ and
$U'=WUW^{*}$, the same identity with $\mu=1$ shows that $\Cay^{-1}R_W\Cay$ conjugates $\varphi$ to $\varphi'$.
\end{proof}

The iterates of this normal form are computed in the proof of \cite[Theorem~2.5]{BayartCharpentier2013}; we
record the orbit of the origin.

\begin{lemma}\label{lem:class-hyperbolic-orbit}
Let $\varphi$ be a hyperbolic automorphism of $\BN$ with Denjoy--Wolff point $\eone$ and repelling fixed
point $-\eone$, and let $(\alpha,U)$ be its pair in Theorem~\ref{thm:class-hyperbolic}. For every
$n\in\mathbb Z$,
\begin{equation}\label{eq:class-hyperbolic-orbit}
\Cay\bigl(\varphi^{[n]}(\bzero)\bigr)=(\alpha^n,\bzero),\qquad
\varphi^{[n]}(\bzero)=\Bigl(\frac{\alpha^n-1}{\alpha^n+1},\ \bzero \Bigr),
\end{equation}
so the orbit of the origin lies on the axis $\{z'=\bzero \}$ and does not depend on $U$.
Consequently
\begin{equation}\label{eq:class-hyperbolic-rates}
\begin{aligned}
1-\lvert\varphi^{[n]}(\bzero)\rvert^2&=\frac{4\alpha^n}{(\alpha^n+1)^2}\le4\alpha^{-\abs n},\\
1-\langle\varphi^{[n]}(\bzero),\eone \rangle&=\frac{2}{\alpha^n+1}\le2\alpha^{-n},\\
1+\langle\varphi^{[n]}(\bzero),\eone \rangle&=\frac{2\alpha^n}{\alpha^n+1}\le2\alpha^{n},
\end{aligned}
\end{equation}
and the last two numbers are the distances from $\varphi^{[n]}(\bzero)$ to $\eone$ and to $-\eone$: forwards
the orbit runs to $\eone$ and backwards to $-\eone$, at the same geometric rate.
\end{lemma}

\begin{proof}
By Theorem~\ref{thm:class-hyperbolic}, $\varphi$ is in normal form with translation part $(0,\bzero)$, so
$\Cay(\varphi^{[n]}(\bzero))=(\alpha^n,\bzero)$ by \eqref{eq:class-nf-iterates}. Substituting into
$\Cay^{-1}$~\eqref{eq:class-cayley} gives the second form in~\eqref{eq:class-hyperbolic-orbit}. The Cayley
identity~\eqref{eq:class-cayley-id-2} with height $\alpha^n$ and denominator
$(\alpha^n+1)^2$ gives the first line. The first coordinate of the orbit is $(\alpha^n-1)/(\alpha^n+1)$, which gives the other two lines; since the
orbit lies on the axis and this coordinate lies in $(-1,1)$, they are its distances to $\eone$ and to $-\eone$.
The three bounds use
$\alpha>1$: $(\alpha^n+1)^2\ge\max(1,\alpha^{n})^2$ gives
$4\alpha^n/(\alpha^n+1)^2\le4\min(\alpha^n,\alpha^{-n})=4\alpha^{-\abs n}$, and $\alpha^n+1\ge\alpha^n$,
$\alpha^n+1\ge1$ give the other two.
\end{proof}

\subsection{Parabolic automorphisms}\label{sec:class-parabolic}

\subsubsection{Reduction to the normal form}

In the study of composition operators the normal form of a parabolic automorphism is due to Bayart
\cite[Section~2.3]{Bayart2010ParabolicBall}, who obtains it for
the parabolic linear fractional maps of the ball and brings the unitary factor to diagonal form as well:
statement (b) of the theorem below is his normal form for an automorphism, in our coordinates
(Section~\ref{sec:class-stabilizer}). Our proof of (b), through
Lemma~\ref{lem:class-screw-reduction}, is his. One conjugates by the Heisenberg
translation which removes the part of the translation vector lying outside the eigenspace of the unitary
factor for the eigenvalue $1$. A parabolic map is defined in \cite{Bayart2010ParabolicBall} by its boundary
dilation coefficient and here by its fixed points, and statement (a) relates the two definitions.
The next lemma carries out the conjugation for every map $T_{(t_0,\zeta_0)}R_U$. It also gives the parameter
$t$ of the normal form, and the orbit of the origin when no normal form is assumed.

\begin{lemma}\label{lem:class-screw-reduction}
Let $(t_0,\zeta_0)\in H^{N-1}$, let $U$ be a unitary map of $\mathbb C^{N-1}$, let
$\psi:=T_{(t_0,\zeta_0)}R_U$, and let
$\varphi:=\Cay^{-1}\psi\,\Cay$, an automorphism of $\BN$ fixing $\eone$. Put
\[
\zeta:=P_{\ker(I-U)}\zeta_0,\quad
\eta_*:=\bigl((I-U)|_{\ker(I-U)^{\perp}}\bigr)^{-1}(\zeta_0-\zeta),\quad
t:=t_0+2\,\mathrm{Im}\langle U\eta_*,\eta_*\rangle.
\]
\begin{enumerate}[label=\textup{(\roman*)},leftmargin=2.4em]
\item We have $U\zeta=\zeta$ and
\begin{equation}\label{eq:class-screw-conj}
\psi=T_{(0,\eta_*)}\,\bigl(T_{(t,\zeta)}R_U\bigr)\,T_{(0,\eta_*)}^{-1} .
\end{equation}
Moreover $(t,\zeta)\neq(0,\bzero)$ if $\varphi$ has no fixed point in $\BN$.
\item For every $n\in\mathbb Z$,
\begin{equation}\label{eq:class-screw-orbit}
\Cay\bigl(\varphi^{[n]}(\bzero)\bigr)
=\Bigl(1+int+n^{2}\abs\zeta^{2}+2\abs{\eta_*}^{2}-2\langle U^{n}\eta_*,\eta_*\rangle,\ \
n\zeta+(I-U^{n})\eta_*\Bigr).
\end{equation}
\end{enumerate}
\end{lemma}

\begin{proof}
The map $\varphi$ is an automorphism of $\BN$ fixing $\eone$ by
Lemma~\ref{lem:class-heisenberg}\,(v) and \eqref{eq:class-stabilizer}. Since $U$ is unitary, $I-U$ is normal, so
$\operatorname{ran}(I-U)=\ker(I-U)^{\perp}$, and $I-U$ maps $\ker(I-U)^{\perp}$ bijectively onto itself; thus
$\eta_*$ is well defined, and $U\zeta=\zeta$.

(i) By \eqref{eq:class-conj-translation} at $\eta=\eta_*$, the right side of \eqref{eq:class-screw-conj}
is $T_{(\tau,\ \zeta+(I-U)\eta_*)}R_U$ with
$\tau=t+2\Ima \langle\zeta,\eta_*\rangle-2\Ima \langle U\eta_*,\eta_*\rangle-2\Ima \langle U\eta_*,\zeta\rangle$, and
$\zeta+(I-U)\eta_*=\zeta+(\zeta_0-\zeta)=\zeta_0$ by the definition of $\eta_*$. Since $\zeta\in\ker(I-U)$ and
$\eta_*\in\ker(I-U)^{\perp}$, and
since $U^{*}\zeta=\zeta$, the two cross terms vanish: $\langle\zeta,\eta_*\rangle=0$ and
$\langle U\eta_*,\zeta\rangle=\langle\eta_*,U^{*}\zeta\rangle=\langle\eta_*,\zeta\rangle=0$. So
$\tau=t-2\Ima \langle U\eta_*,\eta_*\rangle=t_0$, which proves \eqref{eq:class-screw-conj}. If $(t,\zeta)=(0,\bzero)$, then by
\eqref{eq:class-screw-conj} $\psi$ is conjugate in $\Aut(\HN)$ to $R_U$, which fixes the point $(1,\bzero)$ of
$\HN$, so $\varphi$ has a fixed point in $\BN$.

(ii) By (i) and \eqref{eq:class-screw-power},
$\psi^{[n]}=T_{(0,\eta_*)}\,T_{(nt,n\zeta)}R_{U^{n}}\,T_{(0,\eta_*)}^{-1}$. Applying this map to $(1,\bzero)$,
and using $\langle U^{n}\eta_*,\zeta\rangle=0$ at each step, gives \eqref{eq:class-screw-orbit}.
\end{proof}

The classification follows from this lemma and from the decomposition of
Lemma~\ref{lem:class-heisenberg}\,(v).

\begin{theorem}[Bayart {\cite[Section~2.3]{Bayart2010ParabolicBall}}]\label{thm:class-parabolic}
Let $\varphi$ be a parabolic automorphism of $\BN$ with Denjoy--Wolff point $\eone$, and
set $\psi:=\Cay\circ\varphi\circ\Cay^{-1}$.
\begin{enumerate}[label=\textup{(\alph*)}]
\item There are a unique $(t_0,\zeta_0)\in H^{N-1}$ and a unique unitary map $U$ of $\mathbb C^{N-1}$ with
\begin{equation}\label{eq:class-parabolic-conj}
\psi=T_{(t_0,\zeta_0)}\circ R_U .
\end{equation}
\item There exist an automorphism $\sigma$ of $\BN$ fixing $\eone$ and $(t,\zeta)\in H^{N-1}$ such that
$\varphi_0:=\sigma\circ\varphi\circ\sigma^{-1}$ is in normal form \textup(Definition~\ref{def:class-normal-form}\textup),
\begin{equation}\label{eq:class-parabolic-normal-form}
\Cay\circ\varphi_0\circ\Cay^{-1}=T_{(t,\zeta)}\circ R_U=R_U\circ T_{(t,\zeta)},\qquad U\zeta=\zeta,\quad
(t,\zeta)\neq(0,\bzero),
\end{equation}
with the unitary $U$ of \textup{(a)}.
\end{enumerate}
Conversely, for every $(t,\zeta)\in H^{N-1}$ and every unitary $U$ with $U\zeta=\zeta$ and $(t,\zeta)\neq(0,\bzero)$,
the automorphism $\Cay^{-1}T_{(t,\zeta)}R_U\,\Cay$ is parabolic, with Denjoy--Wolff point $\eone$.
\end{theorem}

\begin{proof}
(a) Since $\varphi$ fixes only $\eone$ on $\overline{\BN}$, $\psi$ is an automorphism of
$\HN$ whose only fixed point on $\overline{\HN}\cup\{\infty\}$ is $\infty$; by
Lemma~\ref{lem:class-heisenberg}\,(v) it is $T_{(t_0,\zeta_0)}D_\alpha R_U$ for a unique
$(t_0,\zeta_0,\alpha,U)$. Suppose $\alpha\neq1$. By \eqref{eq:class-heisenberg-translation}, $\psi$ is an
affine map of $\mathbb C^N$ whose linear part
$w\mapsto\bigl(\alpha w_1+2\sqrt\alpha\,\langle Uw',\zeta_0\rangle,\ \sqrt\alpha\,Uw'\bigr)$ is block
triangular with diagonal blocks $\alpha$ and $\sqrt\alpha\,U$; neither has the eigenvalue $1$
(the eigenvalues of $\sqrt\alpha\,U$ have modulus $\sqrt\alpha\neq1$), so $\psi$ has a
fixed point $w_*\in\mathbb C^N$. By \eqref{eq:class-height}, $\psi$ multiplies the height by $\alpha\neq1$, so
the height of $w_*$ is $0$. Thus $w_*\in\partial\HN$ is a fixed point of $\psi$ other than $\infty$, which
contradicts the hypothesis that $\varphi$ is parabolic (this is the dichotomy of the boundary dilation
coefficient in \cite[Section~2.2]{Bayart2010ParabolicBall}). So $\alpha=1$, which proves (a).

(b) By (a), Lemma~\ref{lem:class-screw-reduction} applies to $\psi=T_{(t_0,\zeta_0)}R_U$;
let $\zeta$, $\eta_*$ and $t$ be as there. By (i) of that lemma, $U\zeta=\zeta$,
$(t,\zeta)\neq(0,\bzero)$ because $\varphi$ has no fixed point in $\BN$, and
$\psi=T_{(0,\eta_*)}\,(T_{(t,\zeta)}R_U)\,T_{(0,\eta_*)}^{-1}$; and $T_{(t,\zeta)}$ and $R_U$ commute by
\eqref{eq:class-conj-rot-dil}. Thus (b) holds with $\sigma:=\Cay^{-1}T_{(0,\eta_*)}^{-1}\Cay$, which is
an automorphism of $\BN$ fixing $\eone$ by Lemma~\ref{lem:class-heisenberg}\,(iii) and
\eqref{eq:class-stabilizer}.

For the converse, $T_{(t,\zeta)}R_U$ with
$U\zeta=\zeta$, $(t,\zeta)\neq(0,\bzero)$ fixes $\infty$ and has no finite fixed point: for
$\zeta\neq\bzero$ the transverse equation $(I-U)w'=\zeta$ is insoluble (its right side is a nonzero
vector of $\ker(I-U)$, and the range of $I-U$ is $\ker(I-U)^{\perp}$), while for $\zeta=\bzero$, $t\neq0$ the first
coordinate is never fixed. By \eqref{eq:class-stabilizer}, $\Cay^{-1}T_{(t,\zeta)}R_U\,\Cay$ is then an
automorphism of $\BN$ whose only fixed point in $\overline{\BN}$ is $\eone$: it is parabolic, and $\eone$ is
its Denjoy--Wolff point.
\end{proof}

\subsubsection{Vertical and Heisenberg type}

\begin{definition}\label{def:class-types}
A parabolic automorphism $\varphi$ is of \emph{vertical type} if the translation part $(t,\zeta)$ of a normal form
of $\varphi$ (Theorem~\ref{thm:class-normal-form}) has
$\zeta=\bzero$, and of \emph{Heisenberg type} if $\zeta\neq\bzero$. We call
$\varphi$ \emph{pure} if the rotation of a normal form of $\varphi$ is trivial ($U=I$), and a \emph{screw}
automorphism otherwise.
\end{definition}

In the vertical type, $t\neq0$, since $(t,\zeta)\neq(0,\bzero)$ in a normal form. A parabolic automorphism
has many normal forms. Any two of them are conjugate by an automorphism which fixes $\eone$, since a conjugation
between them carries the Denjoy--Wolff point of one to that of the other. The type is the same for all the normal
forms, and this is due to Bayart. The conjugation by a suitable rotation $R_W$ brings the rotation of a normal form
to the diagonal form which the unitary factor has in his, and it changes the translation part $(t,\zeta)$ to
$(t,W\zeta)$, by \eqref{eq:class-conj-rot-dil}. The type is then one of the three components of his signature of a
parabolic linear fractional map, the other two being constant on automorphisms, and he shows that the signature is
the same for all normal forms by comparing the growth of the orbits
\cite[Definition~2.3 and Corollary~3.5]{Bayart2010ParabolicBall}.

Whether a parabolic automorphism is pure does not depend on the normal form either. Let two normal forms be
conjugate by the automorphism $\sigma$, which fixes $\eone$, and write $\Cay\sigma\Cay^{-1}=T_{(x,\gamma)}D_\mu R_W$
(Lemma~\ref{lem:class-heisenberg}\,(v)). By \eqref{eq:class-conj-rot-dil} and
Lemma~\ref{lem:class-dilation-rotation}\,(i), this map conjugates $T_{(t,\zeta)}R_U$ to a translation
composed with $R_{WUW^{*}}$. So the rotation of the second normal form is
$WUW^{*}$, which is the identity if and only if $U$ is.

The vertical type can be described without coordinates. An automorphism of vertical type in normal form maps the
axis $\{w'=\bzero \}$ of $\HN$, the image under $\Cay$ of the disk $\BN \cap\mathbb C\eone$, onto itself, and it
acts on it as $w_1\mapsto w_1+it$, a parabolic automorphism of a half-plane; the orbit of the origin lies on the axis,
and the construction of Section~\ref{sec:fuV-chapter} takes place on it. An automorphism of Heisenberg type in
normal form maps the set of the points of $\HN$ with $w'=c$ onto the set of those with $w'=Uc+\zeta$, and the
equation $Uc+\zeta=c$ has no solution $c$, because $\zeta\neq\bzero$ lies in $\ker(I-U)$ and $I-U$ maps
$\mathbb C^{N-1}$ onto $\ker(I-U)^{\perp}$; the transverse coordinate of the $n$-th point of the orbit of the origin is $n\zeta$. The
nonempty intersections of $\BN$ with complex affine lines are called slices in
\cite[Section~2]{BracciContrerasDiazMadrigal2007}. The slices whose closure contains $\eone$ are the sets which
$\Cay$ maps onto the sets $\{w'=c\}$, a slice which a parabolic automorphism maps onto itself contains the fixed
point in its closure \cite[Proposition~2.3]{BracciContrerasDiazMadrigal2007}, and an automorphism of $\BN$ carries
slices to slices. So a parabolic automorphism is of vertical type if and only if it maps some slice onto itself,
since this property passes to a normal form and back. For the linear fractional maps of the ball the invariant
slices are described in \cite[Proposition~4.4]{BracciContrerasDiazMadrigal2007}.

For $N=1$ there are no transverse variables, so every parabolic automorphism of the disk is of vertical
type and pure: the Heisenberg type and the screw automorphisms exist only for $N\ge2$.

The words come from complex hyperbolic geometry, where the maps $T_{(t,\bzero)}$ are the vertical translations of
the Heisenberg group and a parabolic isometry which is not conjugate to a Heisenberg translation is called
screw-parabolic \cite[Section~2.1 and Theorem~2.2]{PaupertWill2017}. The translation part of a normal form is not
determined by the automorphism. By \eqref{eq:class-conj-rot-dil} and
Lemma~\ref{lem:class-dilation-rotation}\,(i), the conjugation by $D_\mu R_W$ carries
$T_{(t,\zeta)}R_U$, where $U\zeta=\zeta$, to $T_{(\mu t,\sqrt\mu\,W\zeta)}R_{WUW^{*}}$; and by
\eqref{eq:class-conj-translation}, the conjugation by a translation $T_{(0,\gamma)}$ with $U\gamma=\gamma$ carries it
to $T_{(t+4\Ima\langle\zeta,\gamma\rangle,\,\zeta)}R_U$. Both are again of the form
\eqref{eq:class-parabolic-normal-form}. So in the Heisenberg type the number $t$ can be given any real value, by the
choice $\gamma=ir\zeta$ with $r\in\R $.

\subsubsection{The orbit of the origin}\label{sec:class-parabolic-orbit}

Let $\varphi$ be a parabolic automorphism with Denjoy--Wolff point $\eone$. The approach of the orbit
$\varphi^{[n]}(\bzero)$, $n\in\mathbb Z$, to $\eone$ is measured by
$\lvert\eone-\varphi^{[n]}(\bzero)\rvert^2$ and $1-\lvert\varphi^{[n]}(\bzero)\rvert^2$, and by the same two
quantities for its first coordinate $\langle\varphi^{[n]}(\bzero),\eone \rangle$ in the disk. By the next
lemma these four quantities are equal in pairs. The iterates of
a normal form are computed in the proof of \cite[Theorem~3.4]{Bayart2010ParabolicBall}, where their growth of
order $n^2$ in the Heisenberg type is used.

\begin{lemma}\label{lem:class-parabolic-orbit}
Let $\varphi$ be a parabolic automorphism with Denjoy--Wolff point $\eone$. For every $n\in\mathbb Z$,
\begin{equation}\label{eq:class-two-identities}
\begin{aligned}
1-\lvert\varphi^{[n]}(\bzero)\rvert^2&=\lvert1-\langle\varphi^{[n]}(\bzero),\eone \rangle\rvert^2,\\
\lvert\eone-\varphi^{[n]}(\bzero)\rvert^2&=1-\lvert\langle\varphi^{[n]}(\bzero),\eone \rangle\rvert^2 .
\end{aligned}
\end{equation}
\begin{enumerate}[label=\textup{(\alph*)},leftmargin=2.4em]
\item If $\varphi$ is in the normal form of Theorem~\ref{thm:class-parabolic}\,\textup{(b)}, with
translation part $(t,\zeta)$, then for every $n\in\mathbb Z$
\begin{equation}\label{eq:class-parabolic-orbit}
\Cay\bigl(\varphi^{[n]}(\bzero)\bigr)=\bigl(1+int+n^2\abs\zeta^2,\ n\zeta\bigr),
\end{equation}
and
\begin{align}
1-\langle\varphi^{[n]}(\bzero),\eone \rangle&=\frac{2}{2+int+n^2\abs\zeta^2},\label{eq:class-axial}\\
1-\lvert\langle\varphi^{[n]}(\bzero),\eone \rangle\rvert^2&=\frac{4+4n^2\abs\zeta^2}{(2+n^2\abs\zeta^2)^2+n^2t^2}.\label{eq:class-tangential}
\end{align}
In particular $\lvert1-\langle\varphi^{[n]}(\bzero),\eone \rangle\rvert\le2/(2+n^2\abs\zeta^2)$.
\item Whether or not $\varphi$ is in normal form, there is $C\ge1$, depending only on $\varphi$, such that for
every $n\in\mathbb Z$
\[
\frac{1}{C\,(1+n^{2})}\le1-\lvert\langle\varphi^{[n]}(\bzero),\eone \rangle\rvert^2\le\frac{C}{1+n^{2}},
\]
and
\begin{align*}
\frac{1}{C\,(1+n^{2})}&\le\lvert1-\langle\varphi^{[n]}(\bzero),\eone \rangle\rvert\le\frac{C}{1+n^{2}}
&&\text{if $\varphi$ is of Heisenberg type,}\\
\frac{1}{C\,(1+\abs n)}&\le\lvert1-\langle\varphi^{[n]}(\bzero),\eone \rangle\rvert\le\frac{C}{1+\abs n}
&&\text{if $\varphi$ is of vertical type.}
\end{align*}
\end{enumerate}
\end{lemma}

\begin{proof}
Let $w\in\HN$ have height $\Rea w_1-\abs{w'}^2=1$, and put $z:=\Cay^{-1}(w)$. By
\eqref{eq:class-cayley}, \eqref{eq:class-cayley-id-1} and \eqref{eq:class-cayley-id-2},
\begin{equation}\label{eq:class-height-one}
1-z_1=\frac{2}{w_1+1},\qquad
1-\abs z^2=\frac{4}{\abs{w_1+1}^2}=\abs{1-z_1}^2,\qquad
\abs{z'}^2=\frac{4\abs{w'}^2}{\abs{w_1+1}^2},
\end{equation}
so that $\abs{\eone-z}^2=\abs{1-z_1}^2+\abs z^2-\abs{z_1}^2=1-\abs{z_1}^2$, and
$1-\abs{z_1}^2=\abs{1-z_1}^2+\abs{z'}^2=(4+4\abs{w'}^2)/\abs{w_1+1}^2$. By
Theorem~\ref{thm:class-parabolic}\,(a), $\Cay\varphi\Cay^{-1}$ is a Heisenberg translation
composed with a rotation. It preserves the height (\eqref{eq:class-height} with $\mu=1$), which
is $1$ at $(1,\bzero)=\Cay(\bzero)$, so these
formulas hold at $w=\Cay(\varphi^{[n]}(\bzero))$ for every $n\in\mathbb Z$. This proves
\eqref{eq:class-two-identities}.

(a) By \eqref{eq:class-nf-iterates} with dilation parameter $\alpha=1$,
$\Cay(\varphi^{[n]}(\bzero))=(1+int+n^2\abs\zeta^2,\,n\zeta)$. Here
$w_1+1=2+int+n^2\abs\zeta^2$ and $w'=n\zeta$, so \eqref{eq:class-height-one} gives \eqref{eq:class-axial} and
\eqref{eq:class-tangential}; the last bound holds because
$\abs{w_1+1}\ge\Rea(w_1+1)=2+n^2\abs\zeta^2$.

(b) By Theorem~\ref{thm:class-parabolic}\,(a),
$\Cay\varphi\Cay^{-1}=T_{(t_0,\zeta_0)}R_U$. Let $t$, $\zeta$ and $\eta_*$ be as in
Lemma~\ref{lem:class-screw-reduction}, and put $d_n:=2+int+n^2\abs\zeta^2$. By (i) of that lemma, $T_{(t,\zeta)}R_U$ is a normal form of $\varphi$,
so $\varphi$ is of Heisenberg type if $\zeta\neq\bzero$, and of vertical type, with $t\neq0$, if
$\zeta=\bzero$. By (ii) of that lemma, the
point $w:=\Cay(\varphi^{[n]}(\bzero))$ has $w_1+1=d_n+\kappa_n$, where $\kappa_n:=2\abs{\eta_*}^2-2\langle U^n\eta_*,\eta_*\rangle$,
and $w'=n\zeta+(I-U^n)\eta_*$. Here $\abs{\kappa_n}\le4\abs{\eta_*}^2$, and $\abs{d_n}$ and $\abs{w_1+1}$ are
at least their real parts, which are at least $2$, so $\abs{w_1+1}$ lies between $\abs{d_n}/(1+2\abs{\eta_*}^2)$
and $(1+2\abs{\eta_*}^2)\abs{d_n}$. The two summands of $w'$ are orthogonal, so $\abs{w'}^2$ lies between
$n^2\abs\zeta^2$ and $n^2\abs\zeta^2+4\abs{\eta_*}^2$. By \eqref{eq:class-height-one}, there is therefore a
constant $C_1\ge1$, which depends only on $\eta_*$, such that $\lvert1-\langle\varphi^{[n]}(\bzero),\eone \rangle\rvert$ lies between
$1/(C_1\abs{d_n})$ and $C_1/\abs{d_n}$, and $1-\lvert\langle\varphi^{[n]}(\bzero),\eone \rangle\rvert^2$ between
$(1+n^2\abs\zeta^2)/(C_1\abs{d_n}^2)$ and $C_1(1+n^2\abs\zeta^2)/\abs{d_n}^2$. Finally
$2+n^2\abs\zeta^2\le\abs{d_n}\le2+\abs n\abs t+n^2\abs\zeta^2$, and $\abs{d_n}=(4+n^2t^2)^{1/2}$ when
$\zeta=\bzero$. So $\abs{d_n}$ is comparable to $1+n^2$ if $\zeta\neq\bzero$ and to $1+\abs n$ if
$\zeta=\bzero$, and $(1+n^2\abs\zeta^2)/\abs{d_n}^2$ is comparable to $1/(1+n^2)$ in both cases, with
constants which depend only on $t$ and $\zeta$.
\end{proof}

In the Heisenberg type the transverse coordinate $n\zeta$ of the orbit in $\HN$ grows linearly, and the
orbit stays on the set where the height is $1$, so its first coordinate grows like $n^2$.

\standalonebib

\section{Universality and mixing}\label{sec:mix-chapter}

This section proves the parts of Theorem~\ref{thm:main} which need no construction: the
equivalence of (i), (ii) and (iii), and statement (a).
Its first subsection also contains the Schwarz--Pick estimate which
Sections~\ref{sec:fuH-chapter} and~\ref{sec:fuV-chapter} use repeatedly.

\subsection{Mixing}\label{sec:mix-mixing}

The space $\B$ is compact, metrizable and perfect; in particular it is a
Polish space, that is, a separable and completely metrizable one. Under pointwise
multiplication it is a topological monoid whose identity is the constant $\one$
(Proposition~\ref{prop:ic-polish}). For $\varphi\in\Aut(\BN)$ the composition
operator $C_\varphi$ is a continuous endomorphism of this monoid:
$C_\varphi(fg)=C_\varphi f\cdot C_\varphi g$ and $C_\varphi\one=\one$.

The following criterion is due to Chan and to Moothathu. Its first assertion is the case of a
sequence of iterates of one map in \cite[Theorem~3.1]{Chan2}, which Chan proved for a sequence
of continuous homomorphisms of a separable complete metrizable topological semigroup with an
identity element. Its second assertion is \cite[Lemma~3]{Moothathu}, which Moothathu proved for
a Hausdorff topological semigroup with an identity element.

\begin{proposition}[Chan {\cite[Theorem~3.1]{Chan2}} and Moothathu {\cite[Lemma~3]{Moothathu}}]\label{prop:mix-univ-crit}
Let $X$ be a perfect Polish topological monoid with identity $e$, and let
$T\colon X\to X$ be a continuous monoid endomorphism. Suppose there exist dense
sets $X_0,Y_0\subseteq X$, an increasing sequence $(n_k)_k$ of positive integers,
and maps $S_{n_k}\colon Y_0\to X$ such that
\begin{enumerate}[label=\upshape(\roman*)]
  \item $T^{n_k}x\to e$ for every $x\in X_0$;
  \item $S_{n_k}y\to e$ for every $y\in Y_0$;
  \item $T^{n_k}S_{n_k}y\to y$ for every $y\in Y_0$.
\end{enumerate}
Then $T$ is universal; indeed its universal elements form a dense $G_\delta$ subset of $X$. If
$(n_k)_k$ may be taken to be the full sequence $(n)_n$, then $T$ is topologically mixing.
\end{proposition}

This is the multiplicative form of the Hypercyclicity Criterion \cite[Chapter~3]{GEP2011}, with
the identity $e$ in place of the vector $0$ and the product of the monoid in place of the
sum. When $T$ is invertible one may take $S_{n_k}=T^{-n_k}$; condition (iii) is then
trivial, and only (i) and (ii) have to be verified. We shall verify them at
one point of $\BN$. The passage from one point to compact sets is the following Schwarz--Pick
estimate, which is used throughout the paper.

\begin{lemma}\label{lem:mix-schwarz-pick}
For every $u\in\B(\BN)$ and $z\in\BN$,
\[
\abs{1-u(z)}\ \le\ \frac{1+\abs z}{1-\abs z}\,\abs{1-u(0)} .
\]
\end{lemma}
\begin{proof}
Both sides are computed on the slice $\zeta\mapsto u(\zeta z/\abs z)$, so we may take $N=1$,
$z=\zeta\in\D$; this case is \cite[Lemma~4]{BGM2008}, and we give their
argument. A constant $u$ is trivial, so assume
$\abs{u(0)}<1$; by the Schwarz--Pick lemma,
$u(\zeta)-u(0)=\zeta\,v(\zeta)\bigl(1-\overline{u(0)}\,u(\zeta)\bigr)$ for some $v\in\B(\D)$, and
$\abs{1-\overline{u(0)}\,u(\zeta)}\le\abs{1-u(\zeta)}+\abs{u(\zeta)}\abs{1-\overline{u(0)}}
\le\abs{1-u(\zeta)}+\abs{1-u(0)}$, so
$\abs{1-u(\zeta)}\le\abs{u(\zeta)-u(0)}+\abs{1-u(0)}
\le\abs\zeta\bigl(\abs{1-u(\zeta)}+\abs{1-u(0)}\bigr)+\abs{1-u(0)}$; rearranging gives the bound at
$\abs\zeta=\abs z$.
\end{proof}

The estimate also holds with the two points exchanged. For $z\in\BN$ let $\sigma_z$ be the
involution in $\Aut(\BN)$ which exchanges $\bzero$ and $z$
(Section~\ref{sec:class-fixed-points}). For $u\in\B(\BN)$, the lemma applied to
$u\circ\sigma_z$ at the point $z$ gives
\begin{equation}\label{eq:mix-basepoint}
\abs{1-u(\bzero)}\ \le\ \frac{1+\abs z}{1-\abs z}\,\abs{1-u(z)}\qquad(u\in\B(\BN),\ z\in\BN).
\end{equation}

The following consequence is due to Gauthier and Xiao; see also \cite[Fact~2.2]{BGGM2009} and
\cite[Lemma~3]{ChanWalmsley}.

\begin{corollary}[Gauthier and Xiao {\cite[Lemma~1]{GX2005}}]\label{cor:mix-one-point}
Let $z_0\in\BN$ and let $(u_n)_{n\ge1}$ be a sequence in $\B(\BN)$. If $u_n(z_0)\to1$, then
$u_n\to\one$ locally uniformly on $\BN$.
\end{corollary}

\begin{proof}
Let $K\subseteq\BN$ be compact. The set
$\sigma_{z_0}(K)$ is compact, so it lies in $\{\abs z\le r\}$ for some $r<1$, and
Lemma~\ref{lem:mix-schwarz-pick}, applied to $u_n\circ\sigma_{z_0}\in\B$, gives
\[
\norm{1-u_n}_K=\norm{1-u_n\circ\sigma_{z_0}}_{\sigma_{z_0}(K)}
\le\frac{1+r}{1-r}\,\abs{1-u_n(z_0)}\longrightarrow0 .
\]
\end{proof}

We now apply the criterion, taking for both dense sets the peak functions of
Section~\ref{sec:ic-chapter}. Besides their density, what we use of them is their continuity
on $\overline\BN$, where they take the value $1$ at $\pm\eone$: the orbit of the origin may
approach a fixed point of $\varphi$ tangentially to the sphere, as it does when $\varphi$ is
parabolic (Lemma~\ref{lem:class-parabolic-orbit}), so that a radial limit equal to $1$
at that point would not be enough.

\begin{theorem}\label{thm:mix-mixing}
Let $\varphi$ be a non-elliptic automorphism of $\BN$. Then $C_\varphi$ is
topologically mixing on $\B(\BN)$. Its universal functions which are inner form a dense
$G_\delta$ subset of $\B(\BN)$, and so do those which are Blaschke products when $N=1$.
\end{theorem}

\begin{proof}
Topological mixing is preserved by the conjugacy of Lemma~\ref{lem:ic-comp-homeo}, so by
Lemma~\ref{lem:class-wlog-e1} we may assume, for the first assertion, that the Denjoy--Wolff point of
$\varphi$ is $\eone$, and that its repelling fixed point is $-\eone$ if $\varphi$ is hyperbolic. We
apply Proposition~\ref{prop:mix-univ-crit} with $T=C_\varphi$, with the full sequence of positive
integers, with $S_n:=T^{-n}=C_{\varphi^{-1}}^{\,n}$, and with $X_0=Y_0$ the set of the peak
functions $g_{P,c}$ of Corollary~\ref{cor:ic-peak-rates}, where $P$ and $c$ are as in
Definition~\ref{def:ic-peak}. This set is
dense in $\B$ by Theorem~\ref{thm:ic-peak-density}. Condition (iii) holds because
$T^nS_n$ is the identity. Let $g=g_{P,c}$. By Corollary~\ref{cor:ic-peak-rates}, $g$ is
continuous on $\overline\BN$ and $g(\pm\eone)=1$. By Lemma~\ref{lem:class-dw},
$\varphi^{[n]}(\bzero)\to\eone$, and $\varphi^{[-n]}(\bzero)=(\varphi^{-1})^{[n]}(\bzero)$ converges to the
Denjoy--Wolff point of $\varphi^{-1}$, which is a fixed point of $\varphi$, so $\eone$ or $-\eone$. Hence
\[
(T^ng)(\bzero)=g\bigl(\varphi^{[n]}(\bzero)\bigr)\to1
\qquad\text{and}\qquad
(S_ng)(\bzero)=g\bigl(\varphi^{[-n]}(\bzero)\bigr)\to1 ,
\]
and Corollary~\ref{cor:mix-one-point} gives $T^ng\to\one$ and $S_ng\to\one$ locally uniformly. These are
conditions (i) and (ii), so $C_\varphi$ is topologically mixing.

Since $C_\varphi$ is topologically transitive, its universal functions form a dense $G_\delta$
subset of $\B$, by Birkhoff's transitivity theorem \cite[Theorem~1.16]{GEP2011}. So do the inner
functions (Theorem~\ref{thm:ic-inner-residual}) and, when $N=1$, the Blaschke
products (Theorem~\ref{thm:ic-chalmoukis}). In the compact metrizable
space $\B$ the intersection of two dense $G_\delta$ subsets is a dense $G_\delta$ subset.
\end{proof}

\subsection{Universality forces a non-elliptic automorphism}\label{sec:mix-converse}

Theorem~\ref{thm:mix-mixing} shows that the composition operator of every non-elliptic automorphism
of the ball is topologically mixing, hence universal. In this section we prove the converse,
which in one variable is due to Bayart, Gorkin, Grivaux and Mortini \cite[Corollary~4.1]{BGGM2009}.
Their proof approximates the identity function of $\D$ by functions $v\circ\varphi$ with
$v\in\B(\D)$, and it concludes with the case of equality in the Schwarz--Pick lemma. On the ball
we first move $\varphi(\bzero)$ to the origin by an automorphism, and we approximate the linear
functionals $z\mapsto\langle z,\xi\rangle$ in place of the identity function.

In this section $\varphi$ is a holomorphic self-map of $\BN$, not
necessarily an automorphism. The composition operator $C_\varphi$ is still a continuous
self-map of $\B$, because $\norm{f\circ\varphi-g\circ\varphi}_K=\norm{f-g}_{\varphi(K)}$ for
$f,g\in\B$ and every compact set $K\subseteq\BN$, and $\varphi(K)$ is compact.

\begin{theorem}\label{thm:mix-univ-iff-nonelliptic}
Let $\varphi\colon\BN\to\BN$ be holomorphic. Then $C_\varphi$ is universal on $\B(\BN)$ if and
only if $\varphi$ is a hyperbolic or a parabolic automorphism of $\BN$.
\end{theorem}

The proof of the necessity rests on the Schwarz lemma on the ball, which we recall first, and on
two lemmas.

For a holomorphic map $F\colon\BN\to\C^M$ and $z\in\BN$ we write $dF_z\colon\C^N\to\C^M$ for its
complex Jacobian at $z$; when $M=1$ it is the complex differential of the function $F$. For a
holomorphic function $u$ on $\BN$ and a holomorphic map $\psi\colon\BN\to\BN$ the chain rule
reads $d(u\circ\psi)_z=du_{\psi(z)}\circ d\psi_z$. We use the Schwarz lemma on the ball in the
following form, in which $\mathbb B_1=\D$; part (i) is \cite[8.1.2]{Rudin1980}, stated
there for balanced regions, and part (ii) is \cite[8.1.3]{Rudin1980}.

\begin{lemma}\label{lem:mix-ball-schwarz}
Let $M\ge1$ and let $F\colon\BN\to\mathbb B_M$ be holomorphic.
\begin{enumerate}[label=\upshape(\roman*)]
  \item For every $\xi\in\C^N$, $\abs{dF_{\bzero}\,\xi}\le\abs\xi$. If moreover $F(\bzero)=\bzero$,
  then $\abs{F(z)}\le\abs z$ for every $z\in\BN$.
  \item If $dF_{\bzero}$ is an isometry of $\C^N$ into $\C^M$, then $F(z)=dF_{\bzero}\,z$ for every
  $z\in\BN$.
\end{enumerate}
\end{lemma}

\begin{lemma}\label{lem:mix-compositions-dense}
Let $\varphi\colon\BN\to\BN$ be holomorphic. If $C_\varphi$ is universal, then the
set $\{v\circ\varphi:\ v\in\B(\BN)\}$ is dense in $\B(\BN)$.
\end{lemma}

\begin{proof}
Let $f$ be a universal function of $C_\varphi$. For $n\ge1$ we have
$f\circ\varphi^{[n]}=(f\circ\varphi^{[n-1]})\circ\varphi$ with $f\circ\varphi^{[n-1]}\in\B$, so
the set $\{f\circ\varphi^{[n]}:\ n\ge1\}$ is contained in $\{v\circ\varphi:\ v\in\B\}$. It
contains the orbit of $f$, with the possible exception of the point $f$, and it is therefore
dense, because $\B$ is perfect (Proposition~\ref{prop:ic-polish}).
\end{proof}

In one variable, if $\psi$ fixes the origin and the functions $u\circ\psi$ approximate the
identity function, then $\abs{\psi'(0)}=1$, and $\psi$ is a rotation. On the ball a differential
of norm one at the origin does not make $\psi$ linear when $N\ge2$ \cite[8.1.5]{Rudin1980}, while
an isometric differential does, by Lemma~\ref{lem:mix-ball-schwarz}(ii). The next lemma
shows that the differential is an isometry.

\begin{lemma}\label{lem:mix-unitary-derivative}
Let $\psi\colon\BN\to\BN$ be holomorphic with $\psi(\bzero)=\bzero$. If the set
$\{u\circ\psi:\ u\in\B(\BN)\}$ is dense in $\B(\BN)$, then $d\psi_{\bzero}$ is unitary.
\end{lemma}

\begin{proof}
Fix $\xi\in\C^N$ with $\abs\xi=1$. The function $z\mapsto\langle z,\xi\rangle$ belongs to
$\B$, by the Cauchy--Schwarz inequality, so there are $u_n\in\B$ such that the functions
$u_n\circ\psi$ converge to it locally uniformly on $\BN$. Locally uniform convergence of
holomorphic functions implies that of their first derivatives, and the differential of
$z\mapsto\langle z,\xi\rangle$ at the origin takes the value $\abs\xi^{2}=1$ at $\xi$, so by
the chain rule
\begin{equation}\label{eq:mix-key-limit}
d(u_n)_{\bzero}\bigl(d\psi_{\bzero}\,\xi\bigr)=d(u_n\circ\psi)_{\bzero}(\xi)
\longrightarrow1 .
\end{equation}
For $0<r<1$ the function $ru_n$ maps $\BN$ into $\D$, so Lemma~\ref{lem:mix-ball-schwarz}(i)
with $M=1$ gives
$r\,\abs{d(u_n)_{\bzero}(d\psi_{\bzero}\,\xi)}\le\abs{d\psi_{\bzero}\,\xi}$. Letting $r\to1$
and then $n\to\infty$, we get $\abs{d\psi_{\bzero}\,\xi}\ge1$ from
\eqref{eq:mix-key-limit}. Lemma~\ref{lem:mix-ball-schwarz}(i) with $M=N$, applied to
$\psi$, gives $\abs{d\psi_{\bzero}\,\xi}\le1$. Hence $\abs{d\psi_{\bzero}\,\xi}=\abs\xi$ for every
$\xi\in\C^N$, and a linear map of $\C^N$ which preserves the Euclidean norm is unitary.
\end{proof}

\begin{proof}[Proof of Theorem~\ref{thm:mix-univ-iff-nonelliptic}]
The sufficiency is Theorem~\ref{thm:mix-mixing}. For the necessity, let $f$ be a universal function
of $C_\varphi$.

The map $\varphi$ has no fixed point in $\BN$. Indeed, if $\varphi(a)=a$ with $a\in\BN$, then
$(f\circ\varphi^{[n]})(a)=f(a)$ for every $n\ge0$, so the orbit of $f$ lies in the set
$\{u\in\B:\ u(a)=f(a)\}$. This set is closed, and it is not all of $\B$, since it contains at
most one constant function; so the orbit of $f$ is not dense.

We show next that $\varphi$ is an automorphism. Let $\sigma$ be the involution
$\sigma_{\varphi(\bzero)}$ in $\Aut(\BN)$, which exchanges $\bzero$ and $\varphi(\bzero)$
(Section~\ref{sec:class-fixed-points}), and put $\psi:=\sigma\circ\varphi$, so that
$\psi(\bzero)=\bzero$.
The map $v\mapsto v\circ\sigma$ is a bijection of $\B$ onto itself, and
$v\circ\varphi=(v\circ\sigma)\circ\psi$ because $\sigma\circ\sigma$ is the identity. Hence
\[
\{u\circ\psi:\ u\in\B\}=\{v\circ\varphi:\ v\in\B\},
\]
and this set is dense in $\B$ by Lemma~\ref{lem:mix-compositions-dense}. By
Lemma~\ref{lem:mix-unitary-derivative} the differential $d\psi_{\bzero}$ is unitary, so
$\psi=d\psi_{\bzero}$ by Lemma~\ref{lem:mix-ball-schwarz}(ii), and $\psi$ is unitary. Thus
$\varphi=\sigma\circ\psi$ is an automorphism of $\BN$.

An automorphism of $\BN$ without fixed points in $\BN$ is parabolic or hyperbolic, by
Lemma~\ref{lem:class-dw}.
\end{proof}

\standalonebib

\section[The frequent universality criterion]{The frequent universality criterion, and the
hyperbolic and Heisenberg-type automorphisms}
\label{sec:fuH-chapter}

This section proves the implications from (i) to (iv) and to (v) in
Theorem~\ref{thm:main}, with statement (b), for the hyperbolic automorphisms and for the
parabolic automorphisms of Heisenberg type. Its tool is the frequent universality criterion,
which carries the Frequent Hypercyclicity Criterion of Bayart and Grivaux and of Bonilla and
Grosse-Erdmann over to commutative monoids such as $\B$. Section~\ref{sec:fuV-chapter} uses the
general results of Sections~\ref{sec:fuH-criterion}, \ref{sec:fuH-products}
and~\ref{sec:fuH-chaos} again.

\subsection{Frequent universality and Baire category}\label{sec:fuH-engine}
Frequent universality was defined in Section~\ref{sec:intro}. We write it with the following
notation, which serves for sequences of maps as well.

\begin{definition}\label{def:fuH-fu}
Let $X$ and $Y$ be sets, and let $T_n\colon X\to Y$ ($n\ge0$) be maps, for instance the
iterates $T_n=T^n$ of a map $T\colon X\to X$. For $f\in X$ and $V\subseteq Y$ the \emph{visit set} of
$f$ in $V$ is $N(f,V):=\{n\in\N_0:T_n(f)\in V\}$.
\end{definition}

So an element $f$ is frequently universal for a continuous map $T$ of a topological space $X$
exactly when, for the iterates of $T$, the visit set $N(f,U)$ has positive lower density for every
nonempty open set $U\subseteq X$.

For our operators $C_\varphi$ a frequently universal function cannot be obtained from the Baire
category theorem, because the frequently universal functions form a set
of first category. For a continuous linear operator on an $F$-space this is a theorem of Moothathu
\cite{Moothathu2013}, obtained independently, for operators on Banach spaces, by Bayart and Ruzsa
\cite{BayartRuzsa2015} and by Grivaux and Matheron \cite{GrivauxMatheron2014}. It is not a property of continuous
maps in general, since every point of the circle is frequently universal for an irrational rotation
\cite[Remark~4.11]{GrivauxMatheron2014}. The proofs of Moothathu \cite[Theorem~1]{Moothathu2013} and of Grivaux
and Matheron \cite[Proposition~4.9]{GrivauxMatheron2014}, however, use the linear structure only through
multiplication by a nonzero scalar, which is a homeomorphism of the space commuting with the operator. Moothathu
takes an open set whose images under the scalars $2^k$, $k\ge0$, are pairwise disjoint; Grivaux and Matheron take
a scalar of modulus less than $1$, which maps a ball, and a shell around it, into the ball. We first give
the argument of Grivaux and Matheron for a continuous map $T$ of a Polish space, with the scalar replaced by a
continuous map $h$ with dense range which commutes with $T$; in the terminology of
\cite[Definition~1.5]{GEP2011}, $T$ is quasiconjugate to itself by means of $h$. On $\B$ the part of the scalars
is then played by the automorphisms of the disk $\D$, acting on the values of a function.

\begin{proposition}\label{prop:fuH-commuting}
Let $X$ be a perfect Polish space, and let $T\colon X\to X$ be a continuous map which has a
universal element. Let $h\colon X\to X$ be a continuous map with dense range such that $hT=Th$, and let
$U\subseteq X$ be an open set with $h(U)\subseteq U$. Then there is a residual set of $x\in X$ for which the set
of $n\ge0$ with
$T^nx\in h^{-1}(U)\setminus U$ has lower density zero. In particular, if $h^{-1}(U)$ is not contained in the
closure of $U$, then the frequently universal elements of $T$ form a set of first category in $X$.
\end{proposition}

\begin{proof}
Let $c$ be the supremum of $\updens\bigl(N(v,U)\bigr)$ over the universal elements $v$ of $T$. We
show first that the universal elements $x$ with $\updens\bigl(N(x,U)\bigr)=c$ form a residual set
$G$. Let $v$ be universal, put $a:=\updens\bigl(N(v,U)\bigr)$, and for integers $M,q\ge1$ let
\[
W_{M,q}:=\bigcup_{n\ge M}\Bigl\{x\in X:\ \#\bigl(N(x,U)\cap[0,n)\bigr)>\bigl(a-\tfrac1q\bigr)n\Bigr\}.
\]
Each set in the union is open, because $U$ is open and the iterates of $T$ are continuous. For every $k\ge0$ and
$n\ge1$,
\[
\#\bigl(N(T^kv,U)\cap[0,n)\bigr)\ \ge\ \#\bigl(N(v,U)\cap[0,n+k)\bigr)-k ,
\]
and the right-hand side exceeds $(a-\frac1q)n$ for infinitely many $n$, so $T^kv\in W_{M,q}$. The orbit of $v$ is
dense; hence $W_{M,q}$ is a dense open set, and every $x$ in the intersection of the sets $W_{M,q}$ satisfies
$\updens\bigl(N(x,U)\bigr)\ge a$. We apply this to a sequence of universal elements $v$ along
which $\updens\bigl(N(v,U)\bigr)$ tends to $c$. The universal elements of $T$ form a dense
$G_\delta$ by Birkhoff's transitivity theorem \cite[Theorem~1.16]{GEP2011}, so the Baire category theorem gives a
residual set $G$ of universal elements $x$ with $\updens\bigl(N(x,U)\bigr)\ge c$, and the
reverse inequality is the definition of $c$.

Let $x\in G$. Since $T^nh=hT^n$, the orbit of $h(x)$ is the image under $h$ of the orbit of $x$. This image is
dense in $h(X)$, because $h$ is continuous, and $h(X)$ is dense in $X$; so $h(x)$ is universal. Moreover,
$N(h(x),U)=N(x,h^{-1}(U))$. This set is the disjoint union of $N(x,U)$ and
$N(x,h^{-1}(U)\setminus U)$, because $U\subseteq h^{-1}(U)$. The upper density of a disjoint union is at least the
upper density of one of the two sets plus the lower density of the other, so
\begin{align*}
c\ \ge\ \updens\bigl(N(h(x),U)\bigr)
&\ge\ \updens\bigl(N(x,U)\bigr)+\lowdens\bigl(N(x,h^{-1}(U)\setminus U)\bigr)\\
&=\ c+\lowdens\bigl(N(x,h^{-1}(U)\setminus U)\bigr),
\end{align*}
and hence the lower density is zero. Furthermore, if $h^{-1}(U)$ is not contained in the closure
$\overline U$ of $U$, then $h^{-1}(U)\setminus\overline U$ is a nonempty open set which no element of $G$ visits
on a set of times of positive lower density, so no element of $G$ is frequently universal.
\end{proof}

The theorem of Moothathu is the case in which $h$ is multiplication by a scalar. Let $T$ be a continuous
linear operator with a dense orbit on an $F$-space $X\ne\{0\}$, so that $X$ is a perfect Polish space. Let
$x_0\in X$ be nonzero, and let $U$ be a balanced open neighborhood of $0$ whose closure does not contain $x_0$.
Since $\lambda x_0\to0$ as $\lambda\to0$, there is a scalar $\lambda$ with $0<\abs\lambda<1$ and
$\lambda x_0\in U$. The map $h(x):=\lambda x$ is a homeomorphism of $X$ which commutes with $T$. It maps $U$ into
$U$, because $U$ is balanced, and $x_0$ belongs to $h^{-1}(U)$ but not to the closure of $U$. By
Proposition~\ref{prop:fuH-commuting}, the frequently hypercyclic vectors of $T$ form a set of first category in
$X$.

For a composition operator on $\B$ we take $h(f)=F\circ f$, where $F$ is an automorphism of $\D$ which fixes the two
points $\pm1$; such a map commutes with every composition operator.

\begin{proposition}\label{prop:fuH-meagre}
Let $\varphi$ be a non-elliptic automorphism of $\BN$. Then the frequently universal elements of
$C_\varphi$ form a set of first category in $\B(\BN)$.
\end{proposition}

\begin{proof}
The space $\B$ is a perfect Polish space (Proposition~\ref{prop:ic-polish}), and
$C_\varphi$ has a universal element by Theorem~\ref{thm:mix-mixing}. Fix $\eps\in(0,1)$, choose $r\in(0,1)$ so close
to $1$ that $\rho:=(1+r)/(1-r)>6/\eps^2$, and let $F(\zeta):=(\zeta+r)/(1+r\zeta)$. This is an automorphism of
$\D$ and a homeomorphism of $\overline\D$, and
\[
1+F(\zeta)=\frac{(1+r)(1+\zeta)}{1+r\zeta},\qquad 1-F(\zeta)=\frac{(1-r)(1-\zeta)}{1+r\zeta}
\qquad(\zeta\in\overline\D).
\]
A function in $\B$ either maps $\BN$ into $\D$ or is a constant of modulus $1$, so $h(f):=F\circ f$ belongs to
$\B$ for every $f\in\B$. The map $h$ is continuous, because $F$ is uniformly continuous on $\overline\D$, and
$f\mapsto F^{-1}\circ f$ is its inverse; hence $h$ is a homeomorphism of $\B$. It commutes with $C_\varphi$, since
$(F\circ f)\circ\varphi=F\circ(f\circ\varphi)$. Let
\[
U:=\Bigl\{f\in\B:\ \abs{1+f(\bzero)}>\frac3\eps\,\abs{1-f(\bzero)}\Bigr\},
\]
an open set, since the evaluation at the origin is continuous on $\B$. By the two identities for $F$, a function
$f\in\B$ lies in $h^{-1}(U)$ if and only if $\rho\abs{1+f(\bzero)}>\frac3\eps\abs{1-f(\bzero)}$. As
$\rho>1$, this gives $h(U)\subseteq U$. It also shows that $h^{-1}(U)\setminus U$ contains the open set
\[
V:=\bigl\{f\in\B:\ \abs{f(\bzero)}<1-\eps\bigr\}:
\]
if $\abs\zeta<1-\eps$, then $\eps<\abs{1\pm\zeta}<2$, so that $\abs{1+\zeta}<2<\frac3\eps\abs{1-\zeta}$ and
$\rho\abs{1+\zeta}>\rho\eps>\frac6\eps>\frac3\eps\abs{1-\zeta}$.
The set $V$ is nonempty, since it contains the constant $0$, and it does not meet $U$. So
$h^{-1}(U)$ is not contained in the closure of $U$, and Proposition~\ref{prop:fuH-commuting}
applies.
\end{proof}

The first assertion of Proposition~\ref{prop:fuH-commuting} gives more. Since
$(C_\varphi^{\,n}f)(\bzero)=f(\varphi^{[n]}(\bzero))$, it provides for every $\eps\in(0,1)$ a
residual set of $f\in\B$ for which the times $n$ with
$\abs{f(\varphi^{[n]}(\bzero))}<1-\eps$ form a set of lower density zero; taking $\eps=1/q$,
$q\ge2$, and intersecting, we obtain a residual set of $f\in\B$ for which
$\abs{f(\varphi^{[n]}(\bzero))}\to1$ along a set of times of upper density one. These
functions are the counterpart on $\B$ of the vectors with distributionally unbounded orbits,
from which Bayart and Ruzsa obtain the first-category theorem on Banach spaces
\cite[Proposition~14 and Corollary~19]{BayartRuzsa2015}.

\subsection{The frequent universality criterion}
\label{sec:fuH-criterion}
We therefore turn to the construction of frequently universal functions. The proof of the Frequent
Hypercyclicity Criterion \cite[Theorem~9.9]{GEP2011} has two steps which do not use the linear
structure, and we record them first. One is the choice of the sets of times.

\begin{lemma}[{\cite[Lemma~9.5]{GEP2011}}]\label{lem:fuH-density}
For every sequence $(N_l)_{l\ge1}$ of positive integers there are pairwise
disjoint sets $J_1,J_2,\dots\subseteq\N$, each of positive lower density, with
$\min J_l\ge N_l$ and
\begin{equation}\label{eq:fuH-spacing}
\abs{n-m}\ \ge\ N_l+N_k\qquad\text{whenever }n\in J_l,\ m\in J_k,\ n\ne m .
\end{equation}
\end{lemma}

In the notation of \cite[Lemma~9.5]{GEP2011} these are the sets $J_l=A(l,N_l)$. Within one
set the times are thus at least $2N_l$ apart, and the times of two different sets at least
$N_l+N_k$.

The other is the last step of the proof, which reduces frequent universality to an
approximation along the sets $J_l$ \cite{BG2006,BoGE2007}. Its proof uses one property of the
sets of positive lower density, that a set which contains one of them is one of them, so we
state it for any family of sets with this property. These are the Furstenberg families of
\cite[Definition~2]{BoGE2018}, and an element $f$ as in the conclusion of the lemma is called
$\calA$-universal there \cite[Definition~3]{BoGE2018}.

\begin{lemma}\label{lem:fuH-engine}
Let $X$ be a set, let $(Y,d)$ be a perfect metric space, and let $T_m:X\to Y$
\textup($m\ge0$\textup) be arbitrary maps. Let $\calA$ be a family of subsets of $\N_0$ that
is \emph{upward closed}: $A\in\calA$ and $A\subseteq B\subseteq\N_0$ imply $B\in\calA$. Let
$(y_l)_{l\ge1}$ be a dense sequence in $Y$, and let $J_1,J_2,\dots\in\calA$. If $f\in X$
satisfies
\begin{equation}\label{eq:fuH-engine-hyp}
\sup_{m\in J_k}\,d\bigl(T_m f,\,y_k\bigr)\ \xrightarrow[\ k\to\infty\ ]{}\ 0 ,
\end{equation}
then for every nonempty open $U\subseteq Y$ the visit set $N(f,U)$ belongs to $\calA$. In
particular, if every $J_l$ has positive lower density, then so has $N(f,U)$ for every
nonempty open $U\subseteq Y$.
\end{lemma}

\begin{proof}
Fix a nonempty open $U$, a point $w\in U$, and $\delta>0$ with
$\{y:d(y,w)<\delta\}\subseteq U$. By \eqref{eq:fuH-engine-hyp} there is $k_0$ such that
$d(T_mf,y_k)<\delta/2$ for every $k\ge k_0$ and every $m\in J_k$. Since $Y$ is perfect, the
ball $V:=\{y:d(y,w)<\delta/2\}$ is infinite, so $V\setminus\{y_1,\dots,y_{k_0-1}\}$ is a
nonempty open set. It contains $y_k$ for some $k$, since the sequence is dense, and then
$k\ge k_0$. For every $m\in J_k$,
\[
d\bigl(T_mf,\,w\bigr)\ \le\ d\bigl(T_mf,\,y_k\bigr)+d(y_k,w)\ <\ \delta ,
\]
so $T_mf\in U$. Thus $J_k\subseteq N(f,U)$, and $N(f,U)\in\calA$ because $J_k\in\calA$ and
$\calA$ is upward closed. The last assertion is the case of the sets of positive lower
density, which form an upward closed family, because $\lowdens(A)\le\lowdens(B)$ whenever
$A\subseteq B$.
\end{proof}

The hypothesis that $Y$ is perfect cannot be dropped: on the discrete space $Y=\{a,b\}$, with
$T_m=\id$ for every $m$, $y_1=b$ and $y_l=a$ for $l\ge2$, the element $f=a$ satisfies
\eqref{eq:fuH-engine-hyp}, and its orbit never meets the open set $\{b\}$.

The frequently universal element will be an infinite product, and the proof of the criterion
regroups its factors: what has to be small there is a product over a set of indices which is
not a tail of the product as written. We therefore use a form of convergence which does not
depend on which factors are collected, or in what order.

For the rest of this section $X$ is a commutative monoid with identity $e$, carrying a complete
metric $d$ that is \emph{sub-invariant}:
\[
d(ab,ac)\le d(b,c)\qquad(a,b,c\in X).
\]
Then $d(ab,a'b')\le d(ab,a'b)+d(a'b,a'b')\le d(a,a')+d(b,b')$, so the multiplication of $X$ is
continuous. Products over finite index sets are written $\fwd_{i}a_i$ and, by commutativity,
do not depend on the order of their factors. The example to keep in mind, and the only one
used below, is $X=\B$ under pointwise multiplication with the metric $d$ of
\eqref{eq:ic-metric} (Proposition~\ref{prop:ic-polish}).

\begin{lemma}\label{lem:fuH-telescope}
The metric $d$ has the following two properties.
\begin{enumerate}[label=\textup{(\alph*)},leftmargin=2.8em]
\item For any $a_1,\dots,a_k\in X$,
$\ d\bigl(\fwd_{i=1}^{k}a_i,\,e\bigr)\le\sum_{i=1}^{k}d(a_i,e)$.
\item If $(a_i)_{i\ge1}$ is a sequence in $X$ with $\sum_{i\ge1}d(a_i,e)<\infty$, then the
partial products $\fwd_{i=1}^{k}a_i$ converge, and their limit $\fwd_{i}a_i$ satisfies
\[
d\Bigl(\fwd_{i}a_i,\,e\Bigr)\ \le\ \sum_{i\ge1}d(a_i,e) .
\]
\end{enumerate}
\end{lemma}

\begin{proof}
(a) Induct on $k$. With $P:=\fwd_{i=1}^{k-1}a_i$, sub-invariance gives
\[
d(Pa_k,P)=d(Pa_k,Pe)\le d(a_k,e),\qquad\text{so}\qquad
d\Bigl(\fwd_{i\le k}a_i,\,e\Bigr)\le d(P,e)+d(a_k,e).
\]

(b) With $Q_k:=\fwd_{i\le k}a_i$ and $k<l$, sub-invariance and (a)
give
\[
d(Q_l,Q_k)=d\Bigl(Q_k\fwd_{k<i\le l}a_i,\ Q_k e\Bigr)
\le d\Bigl(\fwd_{k<i\le l}a_i,\,e\Bigr)\le\sum_{k<i\le l}d(a_i,e)\ \longrightarrow\ 0 ,
\]
so $(Q_k)$ is Cauchy and converges; the displayed bound follows from (a) and the
continuity of $d(\,\cdot\,,e)$.
\end{proof}

\begin{definition}\label{def:fuH-unconditional}
A product $\fwd_{n\ge1}a_n$ in $X$ \emph{converges unconditionally} if for every
$\eps>0$ there is $M\in\N$ with
\[
d\Bigl(\fwd_{n\in F}a_n,\ e\Bigr)<\eps\qquad\text{for every finite }F\subseteq\N\cap[M,\infty).
\]
\end{definition}

\begin{lemma}\label{lem:fuH-subproduct}
Let $\fwd_{n\ge1}a_n$ converge unconditionally in $X$, and let $\Lambda\subseteq\N$. Then the
product $\fwd_{n\in\Lambda}a_n$ converges, and
\[
d\Bigl(\fwd_{n\in\Lambda}a_n,\ e\Bigr)\ \le\ \sup_{F}\,d\Bigl(\fwd_{n\in F}a_n,\ e\Bigr),
\]
the supremum over the finite sets $F\subseteq\Lambda$.
\end{lemma}

\begin{proof}
Order $\Lambda=\{n_1<n_2<\cdots\}$ and put $P_q:=\fwd_{j\le q}a_{n_j}$. For $q'>q$,
commutativity gives $P_{q'}=P_q\,G$ with $G:=\fwd_{q<j\le q'}a_{n_j}$, a finite product
over indices in $\{n_{q+1},\dots,n_{q'}\}$. Given $\eps>0$, let $M$ be as in
Definition~\ref{def:fuH-unconditional}, and choose $q$ past which $n_j\ge M$; then that index
set lies in $[M,\infty)$, so $d(G,e)<\eps$, and sub-invariance gives
$d(P_{q'},P_q)=d(P_qG,P_qe)\le d(G,e)<\eps$. Hence $(P_q)$ is Cauchy and converges. Each $P_q$
is a product over a finite subset of $\Lambda$, so its distance to $e$ is at most the
supremum; since $d(\,\cdot\,,e)$ is continuous, so is that of the limit.
\end{proof}

In particular the partial products of an unconditionally convergent product converge, and
$\fwd_{n\ge1}a_n$ denotes their limit.

Let $T$ map a set $X$ into itself. A \emph{backward orbit} of $y\in X$ is a sequence
$(u_n)_{n\ge0}$ in $X$ with $u_0=y$ and $Tu_{n+1}=u_n$ for every $n\ge0$. If $Y_0\subseteq X$ and
$S_n\colon Y_0\to X$ ($n\ge0$) are maps such that $(S_ny)_{n\ge0}$ is a backward
orbit of $y$ for every $y\in Y_0$, then, by induction on $m$,
\begin{equation}\label{eq:fuH-cancel}
T^{m}S_{n}y=
\begin{cases}
T^{m-n}y, & 0\le n\le m,\\[2pt]
S_{n-m}y, & n\ge m,
\end{cases}
\qquad(y\in Y_0).
\end{equation}

In its usual form \cite[Theorem~9.9]{GEP2011}, the Frequent Hypercyclicity Criterion asks of a
linear operator $T$ for a dense set $Y_0$ and a map $S$ of $Y_0$ into itself with $TSy=y$ such
that the series $\sum_nT^ny$ and $\sum_nS^ny$ converge unconditionally for every $y\in Y_0$; its
proof takes the series $\sum_l\sum_{n\in J_l}S^ny_l$ as the frequently hypercyclic vector, and of
$S$ it uses only that $(S^ny)_{n\ge0}$ is a backward orbit of $y$ \cite[Remark~9.10]{GEP2011}.
That proof is written with the metric $\norm{x-y}$ of an $F$-norm, and it uses the translation
invariance of this metric only through bounds $\norm{(x+u)-x}\le\norm{u}$, which sub-invariance
provides in $X$ as $d(xu,x)\le d(u,e)$; so it carries over, with products in the place of sums,
and for a continuous linear operator on a separable $F$-space $X\ne\{0\}$, with $S_n:=S^n$, the
following theorem contains \cite[Theorem~9.9]{GEP2011}. No metric on $\B$ is invariant under
multiplication, since the constant function $0$ absorbs every function.

\begin{theorem}[The frequent universality criterion]\label{thm:fuH-criterion}
Let $X$ be a commutative monoid with identity $e$ whose sub-invariant metric $d$ is complete,
and suppose that the metric space $X$ is perfect. Let $T:X\to X$ be a continuous monoid
endomorphism, let $Y_0\subseteq X$, and let $S_n:Y_0\to X$ \textup($n\ge0$\textup) be maps such that
$(S_ny)_{n\ge0}$ is a backward orbit of $y$ for every $y\in Y_0$. Suppose that for every $y\in Y_0$
\begin{enumerate}[label=\textup{(\roman*)},leftmargin=2.8em]
\item $\fwd_{n\ge1}T^{n}y$ converges unconditionally, and
\item $\fwd_{n\ge1}S_{n}y$ converges unconditionally.
\end{enumerate}
Then for every sequence $(y_l)_{l\ge1}$ in $Y_0$ which is dense in $X$ there is a
nondecreasing sequence $(N_l)_{l\ge1}$ of positive integers with the following property. If
$J_1,J_2,\dots\subseteq\N$ are pairwise disjoint sets of positive lower density with
$\min J_l\ge N_l$ and the spacing \eqref{eq:fuH-spacing}, then the product
\begin{equation}\label{eq:fuH-witness}
f\;=\;\fwd_{l\ge1}\ \fwd_{n\in J_l}S_{n}y_l,
\end{equation}
taken in increasing order of $l$ and, within each $l$, of $n$, converges in $X$, and $f$ is
frequently universal for $T$.
\end{theorem}

\begin{proof}
By (i), (ii) and
Definition~\ref{def:fuH-unconditional} choose integers $N_1\le N_2\le\cdots$ so that for
every $l\ge1$, every $j\in\{1,\dots,l\}$ and every finite $F\subseteq[N_l,\infty)$,
\begin{equation}\label{eq:fuH-thresholds}
d\Bigl(\fwd_{n\in F}T^{n}y_j,\,e\Bigr)<\tfrac{1}{l\,2^{l}}
\qquad\text{and}\qquad
d\Bigl(\fwd_{n\in F}S_{n}y_j,\,e\Bigr)<\tfrac{1}{l\,2^{l}} :
\end{equation}
for fixed $l$ the definition, with $\eps=1/(l2^{l})$, gives an integer for each of the $2l$
products $\fwd_nT^ny_j$ and $\fwd_nS_ny_j$, $j\le l$, and we take $N_l$ to be the largest of
them, enlarged if necessary to keep $(N_l)$ nondecreasing. The
factor $1/l$ allows for the number of such products, about $2l$, which are multiplied
together below. Now let $(J_l)$ be a family of sets as in the statement.

We show that the product \eqref{eq:fuH-witness} converges. Fix $l$. Since
$J_l\subseteq[N_l,\infty)$, the second bound of \eqref{eq:fuH-thresholds}, with $j=l$, holds
for every finite $F\subseteq J_l$; so hypothesis (ii) and
Lemma~\ref{lem:fuH-subproduct} give convergence of the $l$-th row
$P_l:=\fwd_{n\in J_l}S_{n}y_l$ with $d(P_l,e)\le1/(l2^{l})\le2^{-l}$. As $\sum_ld(P_l,e)<\infty$,
Lemma~\ref{lem:fuH-telescope}\,(b) gives convergence of $\fwd_lP_l$, so
$f\in X$ is well defined.

Next we show that
\begin{equation}\label{eq:fuH-visitbound}
\sup_{m\in J_k}\,d\bigl(T^{m}f,\;y_k\bigr)\;\le\;\frac{4}{2^{k}}\qquad(k\ge1).
\end{equation}
Fix $k\ge1$ and $m\in J_k$. Applying the
continuous endomorphism $T^{m}$ to \eqref{eq:fuH-witness} and using continuity of
multiplication,
\[
T^{m}f=\fwd_{l\ge1}\ \fwd_{n\in J_l}T^{m}S_{n}y_l,
\]
each factor being given by \eqref{eq:fuH-cancel}. The sets $J_l$ are disjoint and
$m\in J_k$, so the index $n=m$ occurs in exactly one row, namely the $k$-th, where the
factor is $y_k$. We split each row at the index $m$:
\[
A_l:=\fwd_{n\in J_l,\,n<m}T^{m-n}y_l,\qquad
A_l':=\fwd_{n\in J_l,\,n>m}S_{n-m}y_l,
\]
so that row $l\ne k$ contributes $A_lA_l'$ and row $k$ contributes $A_k\,y_k\,A_k'$.

Consider $A_l$. For $n\in J_l$ with $n<m$ the difference $n':=m-n\ge1$ satisfies
$n'\ge N_l+N_k\ge N_{\max(l,k)}$ when $l\ne k$, by the spacing \eqref{eq:fuH-spacing}, and
$n'\ge2N_k\ge N_k$ when $l=k$, by the spacing within a single set. So
$F_l:=\{m-n:n\in J_l,\ n<m\}$ is contained in $[N_{\max(l,k)},\infty)$ and, the order of
the factors being immaterial, $A_l=\fwd_{n'\in F_l}T^{n'}y_l$. The first bound of
\eqref{eq:fuH-thresholds} (with $j=l$, at level $k$ if $l\le k$ and at level $l$ if
$l>k$) gives
\begin{equation}\label{eq:fuH-AB}
d(A_l,e)\le
\begin{cases}\dfrac1{k\,2^{k}}, & l\le k,\\[6pt]\dfrac1{l\,2^{l}}, & l>k.\end{cases}
\end{equation}
Symmetrically, for $n\in J_l$ with $n>m$ the difference $n':=n-m$ satisfies the same
bounds, so $A_l'=\fwd_{n'\in G_l}S_{n'}y_l$ with $G_l\subseteq[N_{\max(l,k)},\infty)$.
Here $G_l$ is infinite, so $A_l'$ exists only as a limit of finite sub-products;
hypothesis (ii), Lemma~\ref{lem:fuH-subproduct} and the second bound of
\eqref{eq:fuH-thresholds} give both its convergence and the bound \eqref{eq:fuH-AB} for
$d(A_l',e)$.

Only finitely many of the pairwise disjoint sets $J_l$ meet $[1,m)$, so $A_l=e$ for all but
finitely many $l$, and the factors with $n<m$ form a finite product $A:=\fwd_{l\ge1}A_l$. By
Lemma~\ref{lem:fuH-telescope}\,(a) and \eqref{eq:fuH-AB},
\[
d(A,e)\ \le\ \sum_{l\le k}\frac1{k\,2^{k}}+\sum_{l>k}\frac1{l\,2^{l}}
\ \le\ \frac1{2^{k}}+\frac1{2^{k}}\ =\ \frac2{2^{k}} ,
\]
using $\sum_{l>k}1/(l2^{l})\le\sum_{l>k}2^{-l}=2^{-k}$. The same bound holds for
$\sum_{l\ge1}d(A_l',e)$, by \eqref{eq:fuH-AB}, so Lemma~\ref{lem:fuH-telescope}\,(b)
gives convergence of the product $A':=\fwd_{l\ge1}A_l'$ of the factors with $n>m$, with
$d(A',e)\le2/2^{k}$. If $M\ge k$ and $A_l=e$ for every $l>M$, then by commutativity the product
of the first $M$ rows of $T^{m}f$ is $y_k\,A\fwd_{l\le M}A_l'$, and letting $M\to\infty$,
by continuity of multiplication,
\begin{equation}\label{eq:fuH-sandwich}
T^{m}f\ =\ y_k\,A\,A' .
\end{equation}
Sub-invariance and Lemma~\ref{lem:fuH-telescope}\,(a) give
\[
d\bigl(T^{m}f,\,y_k\bigr)\ =\ d\bigl(y_k\,AA',\;y_k\,e\bigr)\ \le\ d(AA',e)
\ \le\ d(A,e)+d(A',e)\ \le\ \frac{4}{2^{k}} ,
\]
which is \eqref{eq:fuH-visitbound}.

Finally, by \eqref{eq:fuH-visitbound}, $\sup_{m\in J_k}d(T^{m}f,y_k)\to0$ as $k\to\infty$,
which is hypothesis \eqref{eq:fuH-engine-hyp} of Lemma~\ref{lem:fuH-engine} for the dense
sequence $(y_l)$, the sets $J_l$ and the maps $T_m:=T^{m}$. As $X$ is perfect and the sets
$J_l$ have positive lower density, that lemma shows that $f$ is frequently universal
for $T$.
\end{proof}

\subsection{Unconditional convergence in \texorpdfstring{$\B$}{B}}\label{sec:fuH-products}
We now take $X=\B$, with the metric $d$ of \eqref{eq:ic-metric}. The radii $\tfrac{k}{k+1}$
of the sets $K_k$ in \eqref{eq:ic-metric} give the constant $\tfrac{1+r}{1-r}=2k+1$ in the
Schwarz--Pick estimate on $K_k$. Since $\sum_{k\ge1}2^{-k}(2k+1)=5$,
Lemma~\ref{lem:mix-schwarz-pick} gives
\begin{equation}\label{eq:fuH-five}
d(u,\one)\ \le\ 5\,\bigl\lvert1-u(\bzero)\bigr\rvert\qquad(u\in\B).
\end{equation}
So a function in $\B$ is close to $\one$ as soon as its value at the origin is close to $1$,
and the unconditional convergence of a product in $\B$ is decided at the origin as well.

\begin{proposition}\label{prop:fuH-absolute-test}
Let $(v_k)_{k\ge1}$ be a sequence in $\B(\BN)$. Then $\fwd_{k\ge1}v_k$ converges
unconditionally if and only if
\[
\sum_{k\ge1}\bigl\lvert 1-v_k(\bzero)\bigr\rvert\ <\ \infty .
\]
When this holds and no $v_k$ vanishes identically, the limit $\fwd_{k\ge1}v_k$ is not
identically zero.
\end{proposition}

\begin{proof}
Write $p_k:=v_k(\bzero)$.

\emph{Sufficiency.} By \eqref{eq:fuH-five}, $d(v_k,\one)\le5\abs{1-p_k}$. Thus
$\sum_kd(v_k,\one)<\infty$. Given $\eps>0$ pick $M$ with $\sum_{k\ge M}d(v_k,\one)<\eps$;
for every finite $F\subseteq[M,\infty)$, Lemma~\ref{lem:fuH-telescope}\,(a) gives
$d\bigl(\fwd_{k\in F}v_k,\one\bigr)\le\sum_{k\in F}d(v_k,\one)<\eps$.

\emph{Necessity.} Since $\bzero\in K_1$, the first term of the sum \eqref{eq:ic-metric} gives
\[
\min\bigl(1,\abs{u(\bzero)-w(\bzero)}\bigr)\le2\,d(u,w)\qquad(u,w\in\B).
\]
Fix
$\eta\in(0,\tfrac14)$ and let $M$ be as in
Definition~\ref{def:fuH-unconditional} for $\eps:=\eta/2$. Evaluation at $\bzero$ is
multiplicative, so $\prod_{k\in F}p_k$ is the value at $\bzero$ of $\fwd_{k\in F}v_k$, and
therefore
\begin{equation}\label{eq:fuH-blocktest}
\Bigl\lvert\prod_{k\in F}p_k-1\Bigr\rvert\ <\ \eta
\qquad\text{for every finite }F\subseteq[M,\infty).
\end{equation}

The case $F=\{k\}$ gives $\abs{p_k-1}<\eta$ for $k\ge M$, so the principal logarithm
$\Log p_k$ is defined. If $\abs{w-1}<\eta$, then
$\abs{\Log w}\le\abs{w-1}/(1-\abs{w-1})<\tfrac43\eta<\tfrac13$. We claim that
\[
\sum_{k\in F}\Log p_k\ =\ \Log\prod_{k\in F}p_k
\qquad\text{for every finite }F\subseteq[M,\infty).
\]
This holds when $F$ is empty. If it holds for $F'$, and $F=F'\cup\{j\}$ with $j\notin F'$,
then $s:=\sum_{k\in F}\Log p_k$ is the sum of two numbers of modulus less than $\tfrac13$, by
\eqref{eq:fuH-blocktest} for $F'$ and for $\{j\}$. So $\abs{\Ima s}<\pi$, and since
$e^{s}=\prod_{k\in F}p_k$, the number $s$ is the principal logarithm of this product. By
\eqref{eq:fuH-blocktest} once more,
\[
\Bigl\lvert\sum_{k\in F}\Log p_k\Bigr\rvert\ <\ \tfrac43\eta
\qquad\text{for every finite }F\subseteq[M,\infty).
\]
Let $n\ge M$. Since $\Rea\Log p_k=\log\abs{p_k}\le0$ for every $k\ge M$, the set
$F=\{M,\dots,n\}$ gives $\sum_{k=M}^{n}\abs{\Rea\Log p_k}<\tfrac43\eta$. The set of the
$k\in\{M,\dots,n\}$ with $\Ima\Log p_k>0$, and then the set of those with $\Ima\Log p_k<0$, give
$\sum_{k=M}^{n}\abs{\Ima\Log p_k}<\tfrac83\eta$. Finally
$\abs{1-p_k}=\bigl\lvert1-e^{\Log p_k}\bigr\rvert\le\abs{\Log p_k}$, because $\Rea\Log p_k\le0$.
Hence $\sum_{k\ge M}\abs{1-p_k}\le4\eta$, and the series converges.

For the last assertion let the series converge and let no $v_k$ vanish identically. Then
$p_k\to1$, so the set $Z$ of the indices $k$ with $p_k=0$ is finite, and
$u_0:=\fwd_{k\in Z}v_k$ is not identically zero, the holomorphic functions on $\BN$ having no
zero divisors. The product $u_1:=\fwd_{k\notin Z}v_k$ converges, by
Lemma~\ref{lem:fuH-subproduct}, and its value at $\bzero$ is the product of the numbers
$p_k$, $k\notin Z$. These are nonzero and $\sum_{k\notin Z}\abs{1-p_k}<\infty$, so
$u_1(\bzero)\ne0$ \cite[Theorem~15.4]{RudinRCA}. Once $n$ exceeds
every element of $Z$, the $n$-th partial product of $\fwd_{k\ge1}v_k$ is $u_0$ times a partial
product of $u_1$, so the limit is $u_0u_1$, which is not identically zero.
\end{proof}

Our next result gathers more facts about the convergence of products in $\B$.
Proposition~\ref{prop:fuH-absolute-test} characterizes unconditional convergence, which the
frequent universality criterion requires, by one condition on the numbers $v_k(\bzero)$. We
split this condition into a condition on their moduli and a condition on their arguments, and
we characterize two weaker kinds of convergence as well: convergence up to unimodular
constants, and convergence in the order in which the product is written. Part of this is well
known: a product of functions in $\B$ which converges at one point to a nonzero value
converges uniformly on compact sets, by Corollary~\ref{cor:mix-one-point} applied to the tails of the
product (see also \cite[Lemmas~4.1 and~4.2]{CGJ1992}). We have not found the
three statements, with their converses, in the literature. Arguments are taken in
$(-\pi,\pi]$.

\begin{proposition}\label{prop:fuH-modarg}
Let $(v_k)_{k\ge1}$ be a sequence in $\B(\BN)$ with no $v_k$ identically zero.
\begin{enumerate}[label=\textup{(\alph*)},leftmargin=2.8em]
\item The partial products $\fwd_{k\le n}v_k$ do not tend to $0$ in $\B(\BN)$ if and only if
\begin{equation}\label{eq:fuH-moduli}
\sum_{k\ge1}\bigl(1-\abs{v_k(\bzero)}\bigr)\ <\ \infty .
\end{equation}
In that case, for all unimodular constants $c_k$ such that $c_kv_k(\bzero)\ge0$ for every
$k$, the product
\begin{equation}\label{eq:fuH-rotation}
\fwd_{k\ge1}c_kv_k
\end{equation}
converges unconditionally, and its limit is not identically zero. Conversely, if the product
\eqref{eq:fuH-rotation} converges unconditionally for some unimodular constants $c_k$, then
\eqref{eq:fuH-moduli} holds.
\item The partial products $\fwd_{k\le n}v_k$ converge in $\B(\BN)$ to a limit which is not
identically zero if and only if \eqref{eq:fuH-moduli} holds and the series of the arguments of
the nonzero numbers $v_k(\bzero)$ converges.
\item The product $\fwd_{k\ge1}v_k$ converges unconditionally if and only if
\eqref{eq:fuH-moduli} holds and the series of the arguments of the nonzero numbers $v_k(\bzero)$
converges absolutely.
\end{enumerate}
\end{proposition}

\begin{proof}
Write $p_k:=v_k(\bzero)$, $P_n:=\fwd_{k\le n}v_k$ and $Z:=\{k:\ p_k=0\}$.

(a) Suppose first that $\sum_k(1-\abs{p_k})<\infty$, and let $c_k$ be
unimodular constants with $c_kp_k\ge0$, so that $c_kp_k=\abs{p_k}$ for every $k$. The functions $c_kv_k$ lie in $\B$, none of
them vanishes identically, and $\abs{1-c_kp_k}=1-\abs{p_k}$ for every $k$; so
Proposition~\ref{prop:fuH-absolute-test} applies to them: the product $\fwd_{k\ge1}c_kv_k$
converges unconditionally, and its limit $F$ is not identically zero. With
$\theta_n:=\prod_{k\le n}\overline{c_k}$ we have $P_n=\theta_n\fwd_{k\le n}c_kv_k$.
Hence $\overline{\theta_n}P_n\to F$, and as $\abs{\theta_n}=1$ the products $P_n$ do not tend
to $0$.

Conversely, suppose that $(P_n)$ does not tend to $0$. The space $\B$ is compact, so a
subsequence of $(P_n)$ converges to a function $F$ which is not identically zero; fix
$z\in\BN$ with $F(z)\ne0$. The numbers $\abs{P_n(z)}$ decrease, because $\abs{v_k}\le1$, so
$\prod_k\abs{v_k(z)}=\abs{F(z)}>0$, and therefore
$\sum_k\bigl(1-\abs{v_k(z)}\bigr)<\infty$ \cite[Theorem~15.5]{RudinRCA}. For each $k$ let
$\lambda_k\in\T$ be such that $\lambda_kv_k(z)=\abs{v_k(z)}$. By \eqref{eq:mix-basepoint} for
$u=\lambda_kv_k$,
\[
1-\abs{p_k}\ \le\ \bigl\lvert1-\lambda_kp_k\bigr\rvert
\ \le\ \frac{1+\abs z}{1-\abs z}\Bigl(1-\abs{v_k(z)}\Bigr) ,
\]
and summing over $k$ gives $\sum_k\bigl(1-\abs{p_k}\bigr)<\infty$. Finally, if the product
$\fwd_{k\ge1}c_kv_k$ converges unconditionally for some unimodular constants $c_k$, then
$\sum_k\abs{1-c_kp_k}<\infty$ by Proposition~\ref{prop:fuH-absolute-test}, and
$1-\abs{p_k}\le\abs{1-c_kp_k}$ for every $k$.

(b) Let $c_k:=e^{-i\arg p_k}$ for $k\notin Z$ and $c_k:=1$ for $k\in Z$,
so that $c_kp_k\ge0$ for every $k$, and let
$\theta_n:=\prod_{k\le n}\overline{c_k}=\exp\bigl(i\sum_{k\le n,\,k\notin Z}\arg p_k\bigr)$, as
in the proof of (a). If both series converge, then $\theta_n$ converges to some
$\theta\in\T$, and by (a) the products $P_n=\theta_n\cdot\overline{\theta_n}P_n$
converge to $\theta F$, where $F$ is the limit of $\overline{\theta_n}P_n$; this function is
not identically zero. Conversely, let $P_n$ converge to a limit which is
not identically zero. Then (a) applies. With $F$ as before and $z$ a point at which
$F(z)\ne0$, the numbers $P_n(z)$ and $\overline{\theta_n}P_n(z)$ both converge, the second to
$F(z)\ne0$, so $\theta_n$ converges. Now $\theta_n$ is a partial product of the numbers
$e^{i\arg p_k}$, $k\notin Z$, whose principal logarithms are $i\arg p_k$, and a product of nonzero
numbers converges to a nonzero limit exactly when the series of their principal logarithms
converges \cite[Chapter~5, Theorem~5]{Ahlfors}. So the series $\sum_{k\notin Z}\arg p_k$
converges.

(c) By Proposition~\ref{prop:fuH-absolute-test} the product converges
unconditionally if and only if $\sum_k\abs{1-p_k}<\infty$. For a complex number $p\ne0$ with
$\abs p\le1$,
\[
1-\abs p\ \le\ \abs{1-p}\ \le\ \bigl(1-\abs p\bigr)+\abs p\,\bigl\lvert1-e^{i\arg p}\bigr\rvert
\ \le\ \bigl(1-\abs p\bigr)+\abs{\arg p} ,
\]
and $\abs{\arg p}\le\tfrac\pi2\abs{1-p}$ when $\abs{1-p}<1$, because the disk
$\{\abs{1-p}\le r\}$ lies in the sector $\{\abs{\arg p}\le\arcsin r\}$ and
$\arcsin r\le\tfrac\pi2r$ for $0\le r\le1$. If $\sum_k\abs{1-p_k}<\infty$, then
$\abs{1-p_k}<1$ for all but finitely many $k$, and the first of the displayed inequalities
and the bound for the argument give \eqref{eq:fuH-moduli} and
$\sum_{k\notin Z}\abs{\arg p_k}<\infty$. If these two series converge, then $Z$ is finite, each of
its elements contributing $1$ to \eqref{eq:fuH-moduli}, and the other displayed inequalities give
$\sum_{k\notin Z}\abs{1-p_k}<\infty$.
\end{proof}

For the composition operator of an automorphism the hypotheses of the frequent universality
criterion are therefore a condition on the orbit of the origin.

\begin{proposition}\label{prop:fuH-composition}
Let $N\ge1$, let $\varphi$ be an automorphism of $\BN$, and let $Y_0\subseteq\B(\BN)$. Every
$g\in\B(\BN)$ has exactly one backward orbit under $C_\varphi$, the sequence
$(g\circ\varphi^{[-n]})_{n\ge0}$, and $X=\B(\BN)$, $T=C_\varphi$, $Y_0$ and the maps
$S_ng:=g\circ\varphi^{[-n]}$ satisfy the hypotheses of the frequent universality criterion
\textup(Theorem~\ref{thm:fuH-criterion}\textup) if and only if
\begin{equation}\label{eq:fuH-count}
\sum_{k\in\Z}\bigl\lvert1-g\bigl(\varphi^{[k]}(\bzero)\bigr)\bigr\rvert\ <\ \infty
\qquad\text{for every }g\in Y_0 .
\end{equation}
If \eqref{eq:fuH-count} holds and $Y_0$ is dense in $\B(\BN)$, then $C_\varphi$ has a
frequently universal function: one which is inner if $Y_0$ consists of inner functions, and
one which is a Blaschke product if $N=1$ and $Y_0$ consists of Blaschke products.
\end{proposition}

\begin{proof}
Let $X:=\B(\BN)$ with the metric $d$ of \eqref{eq:ic-metric}, and $T:=C_\varphi$. By
Proposition~\ref{prop:ic-polish}, $X$ is a commutative monoid with identity $\one$, it is
perfect, and $d$ is complete and sub-invariant. By Lemma~\ref{lem:ic-comp-homeo}, $T$ is a
continuous monoid endomorphism of $X$ and a bijection with inverse $C_{\varphi^{-1}}$. So
$(g\circ\varphi^{[-n]})_{n\ge0}$ is a backward orbit of $g$, and the only one: a backward orbit
$(u_n)$ of $g$ has $u_{n+1}=C_{\varphi^{-1}}u_n$ for every $n$. For $g\in Y_0$ and $k\ge0$ we
have $(T^{k}g)(\bzero)=g\bigl(\varphi^{[k]}(\bzero)\bigr)$ and
$(S_{k}g)(\bzero)=g\bigl(\varphi^{[-k]}(\bzero)\bigr)$. By
Proposition~\ref{prop:fuH-absolute-test}, hypothesis (i) of the theorem therefore
holds for $g$ if and only if the terms $k\ge0$ of the series \eqref{eq:fuH-count} have a
finite sum, and hypothesis (ii) if and only if the terms $k\le0$ do. This is the
equivalence.

Suppose now that \eqref{eq:fuH-count} holds and that $Y_0$ is dense in $X$. Let
$(g_l)_{l\ge1}$ be a sequence in $Y_0$ which is dense in $X$, let $(N_l)$ be a sequence which
the theorem gives for it, and let $J_l\subseteq\N$ be pairwise disjoint sets of positive lower
density with $\min J_l\ge N_l$ and the spacing \eqref{eq:fuH-spacing}; they exist by
Lemma~\ref{lem:fuH-density}. By the theorem the product
\[
f\ =\ \fwd_{l\ge1}\ \fwd_{n\in J_l}\ g_l\circ\varphi^{[-n]}
\]
converges in $X$, and $f$ is frequently universal for $C_\varphi$.

Suppose finally that $Y_0$ consists of inner functions. By
Lemma~\ref{lem:ic-inner-closure}\,(i) the factors of $f$ are inner. Being universal, $f$
is not identically zero; so each of its rows, and then $f$ itself, is a convergent product of
inner functions, and is inner by Lemma~\ref{lem:ic-inner-closure}\,(ii). If $N=1$ and
$Y_0$ consists of Blaschke products, then $f$ is a Blaschke product, by the same lemma.
\end{proof}

\subsection{The hyperbolic and Heisenberg-type automorphisms}\label{sec:fuH-hyp-heis}
We now verify the condition \eqref{eq:fuH-count} for the hyperbolic automorphisms of $\BN$,
$N\ge1$, and for the parabolic automorphisms of the ball of Heisenberg type. In both cases
we may take the automorphism in a normal form
(Theorem~\ref{thm:class-normal-form}), because the existence of a frequently
universal function which is inner, or a Blaschke product, is not affected by a conjugation
(Lemma~\ref{lem:ic-comp-homeo}\,(ii)).

\subsubsection{Hyperbolic automorphisms}\label{sec:fuH-hyp}
On the disk the set $Y_0$ consists of finite Blaschke products. On the ball it is the class
$X_0(z_2)$ of Corollary~\ref{cor:ic-class-X0}, that is, the class for $G_0=z_2$. The corollary
estimates the members of this class only on the set $\calZ=\{z\in\BN:\ z_2=0\}$, and nothing
more is needed, because $\calZ$ contains the axis $\{z'=\bzero\}$, on which the orbit of the
origin lies.

\begin{theorem}\label{thm:fuH-hyp}
Let $N\ge1$ and let $\varphi$ be a hyperbolic automorphism of $\BN$. Then $C_\varphi$ has a
frequently universal function which is inner, and one which is a Blaschke product when $N=1$.
\end{theorem}

\begin{proof}
Let $\varphi$ be in the normal form of Theorem~\ref{thm:class-normal-form}\,(a),
with dilation parameter $\alpha>1$, so that its Denjoy--Wolff point is $\eone$ and its
repelling fixed point is $-\eone$. By Lemma~\ref{lem:class-hyperbolic-orbit} the orbit of the origin
lies on the axis and the first coordinates of its points are real, so that, by the first line
of \eqref{eq:class-hyperbolic-rates},
\begin{equation}\label{eq:fuH-hyp-orbit}
\bigl\lvert1-\langle\varphi^{[k]}(\bzero),\eone\rangle^{2}\bigr\rvert\ =\
1-\bigl\lvert\varphi^{[k]}(\bzero)\bigr\rvert^{2}\ \le\ 4\alpha^{-\abs k}\qquad(k\in\Z).
\end{equation}

When $N=1$, let $Y_0$ be the set of the finite Blaschke products $B$ with $B(1)=B(-1)=1$. It is
dense in $\B(\D)$ \cite[Lemma~5]{BGM2008}; see also \cite[Lemma~7]{ChanWalmsley}. Let $B\in Y_0$. A
finite Blaschke product is holomorphic on a neighborhood of $\overline\D$, and $1-B$ vanishes at the
points $\pm1$, which are simple zeros of $1-z^{2}$. So $(1-B)/(1-z^{2})$ is holomorphic on a
neighborhood of $\overline\D$, and therefore bounded on $\overline\D$. When $N\ge2$, let
$Y_0:=X_0(z_2)$. By clause (a) of Corollary~\ref{cor:ic-class-X0} it is a set of
inner functions which is dense in $\B$, and by clause (b) every $I\in Y_0$ satisfies
$\abs{1-I(z)}\le C_I\,\lvert1-z_1^{2}\rvert$ for $z\in\calZ$.
In every dimension, then, $Y_0$ is a set of inner functions which is dense in $\B$, and
for every $I\in Y_0$ there is a constant $C_I$ with $\abs{1-I(z)}\le C_I\,\lvert1-z_1^{2}\rvert$
at every point $z$ of the axis. Hence, by \eqref{eq:fuH-hyp-orbit},
\[
\sum_{k\in\Z}\bigl\lvert1-I\bigl(\varphi^{[k]}(\bzero)\bigr)\bigr\rvert
\ \le\ 4C_I\sum_{k\in\Z}\alpha^{-\abs k}
\ =\ \frac{4C_I(\alpha+1)}{\alpha-1}\ <\ \infty .
\]
Thus $Y_0$ satisfies \eqref{eq:fuH-count}, and Proposition~\ref{prop:fuH-composition} gives a
frequently universal inner function for $C_\varphi$, which is a Blaschke product when $N=1$, since
$Y_0$ then consists of Blaschke products.
\end{proof}

\subsubsection{Parabolic automorphisms of Heisenberg type}\label{sec:fuH-heis}
For a parabolic automorphism of Heisenberg type two things change: along the orbit of the
origin the quantity $\lvert1-z_1^{2}\rvert$ decays like $k^{-2}$ instead of geometrically
(Lemmas~\ref{lem:class-hyperbolic-orbit} and~\ref{lem:class-parabolic-orbit}), and the orbit
leaves the axis. It was the axis that placed the hyperbolic orbit inside the set
$\calZ$ on which the members of the class are estimated, so a substitute for the function
$z_2$ is needed: a function $G_0$ which vanishes on the orbit. Let $\varphi$ be in the normal
form of Theorem~\ref{thm:class-normal-form}\,(b), with translation part
$(t,\zeta)$, where $\zeta\ne\bzero$ because $\varphi$ is of Heisenberg type. By
\eqref{eq:class-nf-iterates} with $\alpha=1$, the $k$-th point of the orbit of the origin is
$(1+ikt+k^{2}\abs\zeta^{2},\,k\zeta)$ in Siegel coordinates. At this point
$\langle w',\zeta\rangle/\abs\zeta^{2}=k$ and $w_1=1+ikt+k^{2}\abs\zeta^{2}$, so the orbit lies
in the zero set of the function $w_1-1-it\lambda-\abs\zeta^{2}\lambda^{2}$, where
$\lambda:=\langle w',\zeta\rangle/\abs\zeta^{2}$. As a function of $z$ it is rational, with denominator $(1-z_1)^{2}$, and multiplied by
$(1-z_1)^{2}$ it becomes the quadratic polynomial
\begin{equation}\label{eq:fuH-heis-Q}
Q_\varphi(z)\ :=\ 2z_1(1-z_1)-\frac{it}{\abs\zeta^{2}}\,\langle z',\zeta\rangle\,(1-z_1)
-\frac{\langle z',\zeta\rangle^{2}}{\abs\zeta^{2}} ,
\end{equation}
a function of the ball algebra, which we take for $G_0$. Indeed, in the Siegel coordinates
$w_1=\frac{1+z_1}{1-z_1}$, $w'=\frac{z'}{1-z_1}$ of \eqref{eq:class-cayley} we have
$w_1-1=\frac{2z_1}{1-z_1}$, and therefore
\begin{equation}\label{eq:fuH-heis-zero}
Q_\varphi(z)=(1-z_1)^{2}\,\bigl(w_1-1-it\lambda-\abs\zeta^{2}\lambda^{2}\bigr),
\qquad\lambda:=\frac{\langle w',\zeta\rangle}{\abs\zeta^{2}} .
\end{equation}

\begin{theorem}\label{thm:fuH-heis}
Let $N\ge2$ and let $\varphi$ be a parabolic automorphism of $\BN$ of Heisenberg type. Then
$C_\varphi$ has a frequently universal function which is inner.
\end{theorem}

\begin{proof}
Let $\varphi$ be in the normal form above, with translation part $(t,\zeta)$.

The polynomial $Q_\varphi$ is not identically zero, since $Q_\varphi(-\eone)=-4$. At the
$k$-th point of the orbit of the origin we have $\lambda=k$, so the second factor of
\eqref{eq:fuH-heis-zero} vanishes, and $Q_\varphi(\varphi^{[k]}(\bzero))=0$. So
Corollary~\ref{cor:ic-class-X0} applies with
$G_0=Q_\varphi$, and its set $\calZ$ contains the orbit. By clause (a) of the corollary,
$X_0(Q_\varphi)$ is a set of inner functions which is dense in $\B$, and by clause (b) every
$I\in X_0(Q_\varphi)$ satisfies $\abs{1-I(z)}\le C_I\,\lvert1-z_1^{2}\rvert$ at every point $z$
of the orbit, with the constant $C_I$ of that clause. By
Lemma~\ref{lem:class-parabolic-orbit}\,(a),
$\bigl\lvert1-\langle\varphi^{[k]}(\bzero),\eone\rangle\bigr\rvert\le2/(2+k^{2}\abs\zeta^{2})$, and
$\bigl\lvert1+\langle\varphi^{[k]}(\bzero),\eone\rangle\bigr\rvert\le2$, so
\begin{equation}\label{eq:fuH-heis-count}
\bigl\lvert1-I\bigl(\varphi^{[k]}(\bzero)\bigr)\bigr\rvert\ \le\
C_I\,\bigl\lvert1-\langle\varphi^{[k]}(\bzero),\eone\rangle^{2}\bigr\rvert\ \le\
\frac{4C_I}{\abs\zeta^{2}}\,\frac{1}{k^{2}}\qquad(k\ne0).
\end{equation}
The term $k=0$ of the series \eqref{eq:fuH-count} is at most $2$, and
$\sum_{k\ne0}k^{-2}=\pi^{2}/3$, so the series converges. Thus $X_0(Q_\varphi)$ is a set
of inner functions which is dense in $\B$ and satisfies \eqref{eq:fuH-count}, and
Proposition~\ref{prop:fuH-composition} gives the theorem.
\end{proof}

\subsection{Periodic points and chaos}\label{sec:fuH-chaos}
A linear operator which satisfies the Frequent Hypercyclicity Criterion is chaotic \cite{BoGE2007}
and topologically mixing \cite[Proposition~9.11]{GEP2011}. The mixing follows from Kitai's
criterion, and the vectors $\sum_{j\ge1}S^{jp}y+y+\sum_{j\ge1}T^{jp}y$, where $y$ belongs to the
dense set of the criterion and $p\ge1$, form a dense set of periodic points: such a vector is
fixed by $T^{p}$, and it tends to $y$ as $p\to\infty$. In a monoid the same proof applies, with
products in place of sums and Proposition~\ref{prop:mix-univ-crit} in place of Kitai's criterion.
We first show that the product so obtained is fixed by $T^{p}$ and tends to $y$ as
$p\to\infty$, with any backward orbit $(u_n)_{n\ge0}$ of $y$ which tends to $e$ in place of
$(S^ny)_{n\ge0}$. We do this for the product of the pairs $u_n\cdot T^{n}y$, assuming that it
converges unconditionally but not that the product of the elements $u_n$ or that of the
elements $T^{n}y$ converges, because in Section~\ref{sec:fuV-chapter} only the product of the pairs
converges.

In this section, as in Section~\ref{sec:fuH-criterion}, $X$ is a commutative monoid with
identity $e$ and a complete sub-invariant metric $d$, and $T\colon X\to X$ is a continuous
monoid endomorphism.

\begin{lemma}\label{lem:fuH-periodic}
Let $y\in X$, let $(u_n)_{n\ge0}$ be a backward orbit of $y$ with $u_n\to e$ as $n\to\infty$,
and suppose that the product $\fwd_{n\ge1}\bigl(u_n\cdot T^{n}y\bigr)$ converges
unconditionally. Then for every integer $p\ge1$ the element
\begin{equation}\label{eq:fuH-periodic}
y^{(p)}\ :=\ y\cdot\fwd_{j\ge1}\bigl(u_{jp}\cdot T^{jp}y\bigr)
\end{equation}
is defined and satisfies $T^{p}y^{(p)}=y^{(p)}$, and $y^{(p)}\to y$ as $p\to\infty$.
\end{lemma}

\begin{proof}
Let $p\ge1$. By Lemma~\ref{lem:fuH-subproduct}, applied to the set of the positive multiples of
$p$, the products $Q_q:=y\cdot\fwd_{j=1}^{q}\bigl(u_{jp}\cdot T^{jp}y\bigr)$ converge to an
element $y^{(p)}$ as $q\to\infty$. Since $Tu_{n+1}=u_n$ for every $n$, we have $T^{p}u_{jp}=u_{(j-1)p}$ for every
$j\ge1$, and $T^{p}$ is an endomorphism, so
\[
T^{p}Q_q\ =\ T^{p}y\cdot\fwd_{j=1}^{q}\bigl(u_{(j-1)p}\cdot T^{(j+1)p}y\bigr) .
\]
The factors of this product are the elements $u_{ip}$ with $0\le i\le q-1$ and the elements
$T^{ip}y$ with $1\le i\le q+1$. Since $u_0=y$, those of $Q_{q+1}$ are the elements $u_{ip}$
with $0\le i\le q+1$ and the same elements $T^{ip}y$. Hence
$Q_{q+1}=T^{p}Q_q\cdot u_{qp}\cdot u_{(q+1)p}$, and the sub-invariance of $d$ and
Lemma~\ref{lem:fuH-telescope}\,(a) give
\[
d\bigl(Q_{q+1},\,T^{p}Q_q\bigr)\ \le\ d\bigl(u_{qp},e\bigr)+d\bigl(u_{(q+1)p},e\bigr)
\ \longrightarrow\ 0\qquad(q\to\infty).
\]
Since $T^{p}$ is continuous, $T^{p}Q_q\to T^{p}y^{(p)}$, while $Q_{q+1}\to y^{(p)}$. Therefore
$T^{p}y^{(p)}=y^{(p)}$.

Let $\eps>0$, and let $M$ be as in Definition~\ref{def:fuH-unconditional} for the product
$\fwd_{n\ge1}(u_n\cdot T^{n}y)$. If $p\ge M$, every finite set of positive multiples of $p$ lies
in $[M,\infty)$, so Lemma~\ref{lem:fuH-subproduct} and the sub-invariance of $d$ give
\[
d\bigl(y^{(p)},y\bigr)\ \le\ d\Bigl(\fwd_{j\ge1}\bigl(u_{jp}\cdot T^{jp}y\bigr),\ e\Bigr)\ \le\ \eps .
\]
Thus $y^{(p)}\to y$ as $p\to\infty$.
\end{proof}

We can now state the analogue of \cite[Proposition~9.11]{GEP2011}.

\begin{proposition}\label{prop:fuH-chaos}
Suppose that $X$, $T$, $Y_0$ and the maps $S_n$ satisfy the hypotheses of the frequent universality
criterion \textup(Theorem~\ref{thm:fuH-criterion}\textup), that $X$ is separable, and that $Y_0$
is dense in $X$. Then $T$ is topologically mixing and chaotic. For
every $y\in Y_0$ and every integer $p\ge1$ the element $y^{(p)}$ of \eqref{eq:fuH-periodic}, for
the backward orbit $(S_ny)_{n\ge0}$ of $y$, is defined and fixed by $T^{p}$, and $y^{(p)}\to y$
as $p\to\infty$; in particular the periodic points of $T$ are dense in $X$.
\end{proposition}

\begin{proof}
Let $y\in Y_0$. By hypotheses (i) and (ii) of the criterion the products
$\fwd_{n\ge1}T^{n}y$ and $\fwd_{n\ge1}S_{n}y$ converge unconditionally. The condition of
Definition~\ref{def:fuH-unconditional}, for the sets $F=\{n\}$, gives $T^{n}y\to e$ and
$S_{n}y\to e$, and $T^{n}S_{n}y=y$ by \eqref{eq:fuH-cancel}. The space $X$ is complete,
separable and perfect, hence a perfect Polish space, and its multiplication is continuous. So
Proposition~\ref{prop:mix-univ-crit} applies, with both dense sets equal to $Y_0$, with the full
sequence of positive integers and with the maps $S_n$, and $T$ is topologically mixing.

For every finite set $F\subseteq\N$, commutativity and
Lemma~\ref{lem:fuH-telescope}\,(a) give
\[
d\Bigl(\fwd_{n\in F}\bigl(S_ny\cdot T^{n}y\bigr),\ e\Bigr)\ \le\
d\Bigl(\fwd_{n\in F}S_ny,\ e\Bigr)+d\Bigl(\fwd_{n\in F}T^{n}y,\ e\Bigr),
\]
so the product $\fwd_{n\ge1}(S_ny\cdot T^{n}y)$ converges unconditionally. By
Lemma~\ref{lem:fuH-periodic}, applied to the backward orbit $(S_ny)_{n\ge0}$ of $y$, the element
$y^{(p)}$ is defined and fixed by $T^{p}$ for every $p\ge1$, and $y^{(p)}\to y$ as $p\to\infty$.
So the periodic points of $T$ are dense, because $Y_0$ is. Since $T$ is also topologically
transitive, it is chaotic.
\end{proof}

For the composition operators of this section the mixing is already known
(Theorem~\ref{thm:mix-mixing}); what the proposition adds is the density of the
periodic points. In the proofs of Theorems~\ref{thm:fuH-hyp} and~\ref{thm:fuH-heis} we found,
for an automorphism $\varphi$ in normal form, a set $Y_0$ of inner functions which is dense in $\B$ and
satisfies \eqref{eq:fuH-count}. By Proposition~\ref{prop:fuH-composition}, the separable space
$\B$, the map $C_\varphi$, the set $Y_0$ and the maps $S_ng=g\circ\varphi^{[-n]}$ then satisfy the
hypotheses of Proposition~\ref{prop:fuH-chaos}, and a conjugation does not affect its conclusions
(Lemma~\ref{lem:ic-comp-homeo}\,(ii)). This gives the following.

\begin{corollary}\label{cor:fuH-devaney}
Let $N\ge1$ and let $\varphi$ be a hyperbolic automorphism of $\BN$, or a parabolic
automorphism of $\BN$ of Heisenberg type. Then $C_\varphi$ is chaotic.
\end{corollary}

Each periodic point $I^{(p)}$ of Proposition~\ref{prop:fuH-chaos}, with $I\in Y_0$, is a
convergent product of inner functions, of finite Blaschke products when $N=1$, and it is not
identically zero, by \eqref{eq:fuH-count} and the last assertion of
Proposition~\ref{prop:fuH-absolute-test}. So the
periodic points of $C_\varphi$ which are inner functions are dense in $\B$, and when $N=1$ so
are those which are Blaschke products (Lemma~\ref{lem:ic-inner-closure}).

\standalonebib

\section[The parabolic automorphisms of vertical type]{The parabolic automorphisms of vertical
type, and frequent universality up to unimodular constants}
\label{sec:fuV-chapter}

It remains to prove the implications from (i) to (iv) and to (v) in
Theorem~\ref{thm:main}, with statement (b), for the parabolic automorphisms of vertical
type, among them every parabolic automorphism of the disk. For these automorphisms the frequent
universality criterion of Section~\ref{sec:fuH-chapter} cannot be applied to $C_\varphi$; this is
proved in Section~\ref{sec:fuV-nogo}. For a dense set of inner functions the infinite products of
that section still converge once their factors are multiplied by unimodular constants, and the
orbit of such a product approximates these functions, at the chosen times, only up to unimodular
constants. Section~\ref{sec:fuV-criterion} shows that this is enough for frequent universality,
and Section~\ref{sec:fuV-chaos} that the periodic points of $C_\varphi$ are dense.

\subsection{The normal form and the orbit of the origin}\label{sec:fuV-setting}

By Theorem~\ref{thm:class-normal-form} and Lemma~\ref{lem:ic-comp-homeo} we may work with a
normal form, as in Section~\ref{sec:fuH-chapter}. Recall that $\Cay$ is the Cayley transform
\eqref{eq:class-cayley}, a biholomorphism of $\BN$ onto the Siegel half-space $\HN$ carrying
$\bzero$ to $(1,\bzero)$ and the Denjoy--Wolff point $\eone$ to infinity; for $N=1$ it is
$\Cay(z)=\frac{1+z}{1-z}$, mapping $\D$ onto the right half-plane $\Hpl$ and $0$ to $1$.

In the normal form of Theorem~\ref{thm:class-normal-form}\,(b), a parabolic automorphism of vertical
type (Definition~\ref{def:class-types}; for $N=1$ every parabolic automorphism of $\D$ is of this
type) is the Cayley conjugate of $(w_1,w')\mapsto(w_1+it,\,Uw')$, for a real $t\ne0$ and a
unitary $U$; for $N=1$ there is no
transverse variable, and it is the Cayley conjugate of the translation $w\mapsto w+it$ of $\Hpl$.

Throughout Section~\ref{sec:fuV-chapter}, unless otherwise stated, $\varphi$ denotes this automorphism, of $\D$ or of $\BN$, with parameter $t\ne0$ and
$k$-th iterate $\varphi^{[k]}$ for $k\in \Z$; we can treat both cases simultaneously because the orbit of the
origin is the same. By
Lemma~\ref{lem:class-parabolic-orbit}\,(a) with translation part $(t,\bzero)$, the orbit lies on the axis, and
for every $k$
(with no second coordinate when $N=1$, where $\langle z,\eone\rangle=z$)
\begin{equation}\label{eq:fuV-orbit}
\Cay\bigl(\varphi^{[k]}(\bzero)\bigr)=(1+ikt,\bzero),\qquad
\langle\varphi^{[k]}(\bzero),\eone\rangle\ =\ \frac{ikt}{2+ikt},
\end{equation}
\begin{equation}\label{eq:fuV-rates}
1-\langle\varphi^{[k]}(\bzero),\eone\rangle=\frac{2}{2+ikt},
\qquad
1-\bigl\lvert\langle\varphi^{[k]}(\bzero),\eone\rangle\bigr\rvert^{2}\ =\ \frac{4}{4+k^{2}t^{2}} .
\end{equation}
So the distance from the first coordinate of the orbit to $1$ is $2(4+k^2t^2)^{-1/2}$, of order
$\abs k^{-1}$, while its distance to the unit circle is of order $k^{-2}$, and both are even in $k$.

As in Section~\ref{sec:fuH-chapter}, the frequently universal function is built from a family
$Y_0$ of inner functions, dense in $\B$, whose members we call the \emph{targets}. In the disk, $Y_0$ is
the set of the finite Blaschke products $B$ with $B(1)=1$; the value at the point $1$ is used
only for the periodic points of Section~\ref{sec:fuV-chaos}. This set is dense in $\B(\D)$
\cite[Lemma~2.3]{BGGM2009} (see also \cite[Lemma~5]{BGM2008} and
\cite[Lemma~7]{ChanWalmsley}).
In the ball $\BN$, $N\ge2$, let $Y_0$ be the class $X_0(z_2)$ of
Corollary~\ref{cor:ic-class-X0}, a family of inner
functions which is dense in $\B$ by clause (a) of that corollary. Here $G_0=z_2$, so the set $\calZ$ of the
corollary is $\{z\in\BN:\ z_2=0\}$; it contains the axis, on which the orbit
\eqref{eq:fuV-orbit} lies, and clauses (b) and (c) of the corollary
therefore describe every $I\in Y_0$ at the points of the orbit.

\subsection{Failure of the frequent universality criterion}\label{sec:fuV-nogo}
We show that for every $g\in\B$ other than $\one$ the products of the functions
$g\circ\varphi^{[k]}$, $0\le k\le n$, converge in $\B$, as $n\to\infty$, exactly when
$\sum_{k\ge0}\bigl(1-\lvert g(\varphi^{[k]}(\bzero))\rvert\bigr)=\infty$, and then they tend to
$0$; the same holds for the functions $g\circ\varphi^{[-k]}$. In
particular the terms $k\ge0$ of the series
$\sum_{k\in\Z}\lvert1-g(\varphi^{[k]}(\bzero))\rvert$ of \eqref{eq:fuH-count} have an infinite
sum, and so do the terms $k\le0$. In the coordinate $w$ of
the half-plane $\Hpl$ the automorphism $\varphi$ acts on the axis as the translation
$w\mapsto w+it$; so
this is a statement about the bounded holomorphic functions on a half-plane. Its proof uses the
theorem of Lindel\"of \cite[8.4.1]{Rudin1980}: if a bounded holomorphic function on $\D$
has the limit $L$ along a curve in $\D$ which ends at a point $\zeta$ of the unit circle, then it
has the nontangential limit $L$ at $\zeta$, and in particular the radial limit $L$.

\begin{proposition}\label{prop:fuV-nogo}
Let $t$ be a nonzero real number and let $u$ be a holomorphic function on $\Hpl$ with
$\abs u\le1$. If the products
\[
\prod_{k=0}^{n}u(w+ikt)\qquad(w\in\Hpl)
\]
converge locally uniformly on $\Hpl$, as $n\to\infty$, to a function which is not identically
zero, then $u$ is the constant $1$.
\end{proposition}

\begin{proof}
Let $P_n(w):=\prod_{k=0}^{n}u(w+ikt)$, and let $P$ be the limit of the functions $P_n$, a
holomorphic function on $\Hpl$ of modulus at most $1$. The function
$w\mapsto\overline{u(\overline w)}$ is holomorphic on $\Hpl$, of modulus at most $1$, and the
products formed with it and with $-t$ are the functions $w\mapsto\overline{P_n(\overline w)}$,
which converge locally uniformly to $w\mapsto\overline{P(\overline w)}$. Replacing $u$ by this
function and $t$ by $-t$ if necessary, we may assume that $t>0$.

For $n\ge1$ and $m\ge0$ we have $P_{n+m}(w)=P_{n-1}(w)\,P_m(w+int)$, and letting $m\to\infty$
gives
\[
P(w)\ =\ P_{n-1}(w)\,P(w+int)\qquad(w\in\Hpl,\ n\ge1).
\]
Fix a point $w_0\in\Hpl$ with $P(w_0)\ne0$. Since $P_{n-1}(w_0)\to P(w_0)$, the numbers
$P(w_0+int)$ tend to $1$ as $n\to\infty$. The functions $\zeta\mapsto P(\Cay(\zeta)+int)$ belong
to $\B(\D)$, and their values at the point $\Cay^{-1}(w_0)$ tend to $1$, so by
Corollary~\ref{cor:mix-one-point} they tend to $\one$ locally uniformly on $\D$. Hence
$P(w+int)$ tends to $1$ as $n\to\infty$, uniformly for $w$ in a compact
subset of $\Hpl$. For the segment $\{1+ir:\ 0\le r\le t\}$ this says that $P(1+is)\to1$ as
$s\to+\infty$. The curve $s\mapsto\Cay^{-1}(1+is)$, $s\ge0$, lies in $\D$ and ends at the point
$1$, so by the theorem of Lindel\"of the function $P\circ\Cay$ has the radial limit $1$ at the
point $1$; that is, $P(x)\to1$ as $x\to+\infty$ through real values.

On the other hand, at the points of the real axis the factors of $P$ together lose a definite
amount of modulus. Let $w\in\Hpl$, put $z:=\Cay^{-1}(w)=\frac{w-1}{w+1}$, and let $\lambda\in\T$
be such that $\lambda u(w)=\abs{u(w)}$. By \eqref{eq:mix-basepoint}, applied in $\D$ to the function
$\lambda\,(u\circ\Cay)$ and the point $z$,
\[
1-\abs{u(1)}\ \le\ \abs{1-\lambda u(1)}\ \le\ \frac{1+\abs z}{1-\abs z}\,\bigl(1-\abs{u(w)}\bigr),
\]
and $\frac{1-\abs z}{1+\abs z}\ge\frac14\bigl(1-\abs z^{2}\bigr)=\Rea w/\abs{w+1}^{2}$.
For $x>0$ and $k\ge0$ the point $w=x+ikt$ gives
\[
1-\abs{u(x+ikt)}\ \ge\ \bigl(1-\abs{u(1)}\bigr)\,\frac{x}{(x+1)^{2}+k^{2}t^{2}} ,
\]
and the last fraction decreases in $k$, so its sum over $k\ge0$ is at least its integral over
$[0,\infty)$. Since $r\le e^{-(1-r)}$ for $0\le r\le1$, we obtain, for every $x>0$,
\begin{align*}
\abs{P(x)}\ =\ \lim_{n\to\infty}\,\prod_{k=0}^{n}\abs{u(x+ikt)}
&\ \le\ \exp\Bigl(-\bigl(1-\abs{u(1)}\bigr)\int_0^\infty\frac{x\,ds}{(x+1)^{2}+s^{2}t^{2}}\Bigr)\\
&\ =\ \exp\Bigl(-\frac{\pi}{2t}\cdot\frac{x}{x+1}\,\bigl(1-\abs{u(1)}\bigr)\Bigr).
\end{align*}
As $x\to+\infty$ the left-hand side tends to $1$, so $\abs{u(1)}=1$. By the maximum principle $u$
is a constant $c$ of modulus $1$. Then $P_n$ is the constant $c^{\,n+1}$; these numbers converge
and have modulus $1$, so their quotients $c^{\,n+2}/c^{\,n+1}=c$ tend to $1$. So $u$ is the
constant $1$.
\end{proof}

For the parabolic automorphisms of vertical type the proposition gives the following, in which
arguments are taken in $(-\pi,\pi]$.

\begin{corollary}\label{cor:fuV-nogo}
Let $N\ge1$, let $\varphi$ be a parabolic automorphism of $\BN$ of vertical type, and let
$g\in\B(\BN)$ be other than the constant $\one$.
\begin{enumerate}[label=\textup{(\alph*)},leftmargin=2.8em]
\item The products $\fwd_{0\le k\le n}g\circ\varphi^{[k]}$ converge in $\B(\BN)$, as
$n\to\infty$, if and only if
$\sum_{k\ge0}\bigl(1-\lvert g(\varphi^{[k]}(\bzero))\rvert\bigr)=\infty$, and then their limit
is $0$.
\item If $\sum_{k\ge0}\bigl(1-\lvert g(\varphi^{[k]}(\bzero))\rvert\bigr)<\infty$, then the series
of the arguments of the nonzero numbers $g(\varphi^{[k]}(\bzero))$, $k\ge0$, diverges.
\item The series $\sum_{k\ge0}\bigl\lvert1-g\bigl(\varphi^{[k]}(\bzero)\bigr)\bigr\rvert$ diverges.
\end{enumerate}
Statements \textup{(a)}--\textup{(c)} hold also with $\varphi^{[-k]}$ in the place of
$\varphi^{[k]}$. In particular no dense subset of $\B(\BN)$ satisfies the condition
\eqref{eq:fuH-count} of Proposition~\ref{prop:fuH-composition}.
\end{corollary}

\begin{proof}
By Theorem~\ref{thm:class-normal-form}\,(b) and Definition~\ref{def:class-types} there is
$\sigma\in\Aut(\BN)$ with $\varphi=\sigma\circ\varphi_0\circ\sigma^{-1}$ for an automorphism
$\varphi_0$ in the normal form of Section~\ref{sec:fuV-setting}, with parameter $t$ and unitary $U$.
The inverse $\varphi_0^{-1}$ is in the normal form with parameter $-t$ and unitary $U^{-1}$, so
$\varphi^{-1}=\sigma\circ\varphi_0^{-1}\circ\sigma^{-1}$ is a parabolic automorphism of vertical
type too. As $(\varphi^{-1})^{[k]}=\varphi^{[-k]}$, it suffices to prove (a)--(c)
for $\varphi^{[k]}$. Write $Q_n:=\fwd_{0\le k\le n}g\circ\varphi^{[k]}$.

(a) Suppose that the products $Q_n$ converge in $\B$ to a function $Q$ which
is not identically zero. Since
$g\circ\varphi^{[k]}\circ\sigma=(g\circ\sigma)\circ\varphi_0^{[k]}$, the functions
$Q_n\circ\sigma$ are the products formed with the function $g\circ\sigma$ and the automorphism
$\varphi_0$, and they converge in $\B$ to $Q\circ\sigma$
(Lemma~\ref{lem:ic-comp-homeo}\,(i)), which is not identically zero; moreover
$g\circ\sigma\ne\one$. So we may assume that $\varphi$ is in the normal form of
Section~\ref{sec:fuV-setting}. As in the proof of the proposition,
$Q_{n+m}=Q_{n-1}\cdot\bigl(Q_m\circ\varphi^{[n]}\bigr)$ for $n\ge1$ and $m\ge0$, hence
$Q=Q_{n-1}\cdot\bigl(Q\circ\varphi^{[n]}\bigr)$, and at a point $z_0$ with $Q(z_0)\ne0$ the
values of the functions $Q\circ\varphi^{[n]}$ tend to $1$; so $Q\circ\varphi^{[n]}\to\one$ in
$\B$, by Corollary~\ref{cor:mix-one-point}. Let $u(w):=g\bigl(\Cay^{-1}(w,\bzero)\bigr)$
(for $N=1$, $u:=g\circ\Cay^{-1}$), a holomorphic function on $\Hpl$ with
$\abs u\le1$. In the coordinates of the Siegel half-space $\varphi$ maps the point $(w,\bzero)$
to $(w+it,\bzero)$, so that $g\bigl(\varphi^{[k]}(\Cay^{-1}(w,\bzero))\bigr)=u(w+ikt)$, and the
products $\prod_{k=0}^{n}u(w+ikt)=Q_n\bigl(\Cay^{-1}(w,\bzero)\bigr)$ converge locally uniformly
on $\Hpl$ to $P(w):=Q\bigl(\Cay^{-1}(w,\bzero)\bigr)$. This function is not identically zero,
because $P(w+int)=(Q\circ\varphi^{[n]})\bigl(\Cay^{-1}(w,\bzero)\bigr)$ tends to $1$ as
$n\to\infty$. So Proposition~\ref{prop:fuV-nogo} gives $u=1$. In particular
$g(\bzero)=u(1)=1$, so $g=\one$ by Lemma~\ref{lem:mix-schwarz-pick}, a contradiction. Hence the
products $Q_n$ have no limit in $\B$ other than $0$. If $g$ vanishes identically, so does every
$Q_n$, and the series in (a) diverges. Otherwise no $g\circ\varphi^{[k]}$ vanishes
identically, and by Proposition~\ref{prop:fuH-modarg}\,(a) the products $Q_n$ tend to
$0$ if and only if the series in (a) diverges. This proves (a).

(b) This is (a) expressed through the values at the origin. Put $p_k:=g(\varphi^{[k]}(\bzero))$, the value of
$g\circ\varphi^{[k]}$ at the origin. By the end of the proof of (a), statement
(a) holds if and only if the products $Q_n$ have no limit in $\B$ other than $0$. If the
products $Q_n$ converge in $\B$ to a function which is
not identically zero, then none of the functions $g\circ\varphi^{[k]}$ vanishes identically, and
by Proposition~\ref{prop:fuH-modarg}\,(b) the series $\sum_{k\ge0}(1-\abs{p_k})$
converges and so does the series of the arguments of the nonzero numbers $p_k$. Conversely, if
these two series converge, then $\abs{p_k}\to1$, so $g$ is not identically zero, and neither is
any of the functions $g\circ\varphi^{[k]}$; by the same proposition the products $Q_n$ converge
in $\B$ to a function which is not identically zero. So (a) and (b) are
equivalent, and (b) holds.

(c) This follows from (b). If $\sum_{k\ge0}\abs{1-p_k}<\infty$, then $p_k\to1$, so no
$g\circ\varphi^{[k]}$ vanishes identically, and the product of the functions
$g\circ\varphi^{[k]}$, $k\ge0$, converges unconditionally
(Proposition~\ref{prop:fuH-absolute-test}); by
Proposition~\ref{prop:fuH-modarg}\,(c) the series $\sum_{k\ge0}(1-\abs{p_k})$ converges
and the series of the arguments of the nonzero numbers $p_k$ converges absolutely, contrary to
(b). This proves (c). The last sentence of the corollary follows from
(c): a set which satisfies
\eqref{eq:fuH-count} is contained in $\{\one\}$, which is not dense in $\B(\BN)$.
\end{proof}

By Propositions~\ref{prop:fuH-composition} and~\ref{prop:fuH-absolute-test}, the corollary says
that for every $g\in\B$ other than $\one$ neither of the products $\fwd_{n\ge1}C_\varphi^{\,n}g$
and $\fwd_{n\ge1}g\circ\varphi^{[-n]}$ of hypotheses (i) and (ii) of the
frequent universality criterion (Theorem~\ref{thm:fuH-criterion}) converges
unconditionally; so the criterion cannot be applied to $C_\varphi$ on $\B$, whatever targets are
chosen.

For the automorphisms of Section~\ref{sec:fuH-chapter} the series of \eqref{eq:fuH-count} converges
for a dense family of targets. Neither the distance of the orbit to the fixed point nor the
manner of its approach separates the parabolic automorphisms of Sections~\ref{sec:fuH-chapter} and~\ref{sec:fuV-chapter}: for every
parabolic automorphism with Denjoy--Wolff point $\eone$ the points $z$ of the orbit of the
origin satisfy $1-\abs z^{2}=\lvert1-\langle z,\eone\rangle\rvert^{2}\le\abs{\eone-z}^{2}$, so
that the orbit approaches $\eone$ tangentially, and the distance of its $k$-th point to $\eone$
is of the order of $1/\abs k$ (Lemma~\ref{lem:class-parabolic-orbit}). What
differs is the direction of the approach. In the normal form with translation part $(t,\zeta)$, an
orbit of vertical type stays on the axis, a disk through $\eone$, while one of Heisenberg type
approaches $\eone$ along the direction of $\zeta$, which is orthogonal to $\eone$
(by \eqref{eq:class-parabolic-orbit} and \eqref{eq:class-cayley}); accordingly
$\bigl\lvert1-\langle\varphi^{[k]}(\bzero),\eone\rangle\bigr\rvert$ is of the order of
$1/\abs k$ for the vertical type and of the order of $k^{-2}$ for the Heisenberg type
(Lemma~\ref{lem:class-parabolic-orbit}\,(b)).

Bayart, Grivaux and Mortini \cite[Section~3]{BGM2008}, who observed the two rates of
\eqref{eq:fuV-rates} for the parabolic automorphisms of the disk, relate them to the
tangential approach of the orbit to the fixed point and use them to construct a single Blaschke product which is
universal for the parabolic automorphisms conjugate to the translations $w\mapsto w+it$,
$t>0$, of $\Hpl$. In their construction the function approximates its targets, at the
chosen times, only up to unimodular constants, and for universality this is harmless: a
subsequence of the constants converges, and a unimodular multiple of a universal function is
universal \cite[proof of Corollary~11]{BGM2008}. For frequent universality no subsequence may
be discarded. The constants are harmless nevertheless. For linear operators the corresponding
facts are known. Le\'on-Saavedra and M\"uller proved that, for a hypercyclic operator $T$ and a
number $\lambda$ of modulus $1$, the operator $\lambda T$ has the same hypercyclic vectors as $T$
\cite{LeonMuller2004}. Bayart and Matheron proved that the frequently hypercyclic vectors of $T$
and of $\lambda T$ coincide as well \cite[Theorem~6.28]{BayartMatheron2009}, and Shkarin proved
the same for the vectors whose orbit visits every nonempty open set along a set of times of
positive upper density \cite[Proposition~3.6]{Shkarin2009}. The next section gives the argument
of Bayart and Matheron for a continuous map which commutes with the action of a compact group,
with the existence of a universal element as a hypothesis in the place of linearity. We apply it
to $C_\varphi$, which commutes with the multiplication by the unimodular constants, and to the
product \eqref{eq:fuH-witness} of the functions $I_l\circ\varphi^{[-n]}$, each multiplied by a
unimodular constant. The orbit of this product approximates the functions $I_l$ up to unimodular
constants which depend on the time and need not be the powers of one number; so it is the
argument, and not the statement about $\lambda T$, which we use.

\subsection{Frequent universality up to unimodular constants}\label{sec:fuV-criterion}
We first show that, for a continuous map with a compact group of symmetries, the visits of an
orbit to an arbitrary open set are controlled by its visits to an open set which is invariant
under the group. For the lower density, the next lemma goes back to
\cite[Lemma~6.29]{BayartMatheron2009}.

\begin{lemma}\label{lem:fuV-shifts}
Let $A,B\subseteq\N_0$, and let $i_1,\dots,i_M\ge0$ be integers, where $M\ge1$. Suppose that for
every $n\in A$ there is $j\in\{1,\dots,M\}$ with $n+i_j\in B$. Then
\[
\lowdens(B)\ \ge\ \tfrac1M\,\lowdens(A)\qquad\text{and}\qquad\updens(B)\ \ge\ \tfrac1M\,\updens(A).
\]
\end{lemma}

\begin{proof}
Let $i$ be the largest of the integers $i_j$, and for every $a\in A$ choose an index $j(a)$ with
$a+i_{j(a)}\in B$. For $n\ge1$ the map $a\mapsto a+i_{j(a)}$ sends $A\cap[0,n)$ into
$B\cap[0,n+i)$, and an integer $b$ is the image of at most $M$ elements, each of them one of
$b-i_1,\dots,b-i_M$. Hence
\[
\frac{\#\bigl(B\cap[0,n+i)\bigr)}{n+i}\ \ge\ \frac{n}{n+i}\cdot\frac1M\cdot
\frac{\#\bigl(A\cap[0,n)\bigr)}{n}\qquad(n\ge1),
\]
and $n/(n+i)\to1$ as $n\to\infty$. Taking lower limits, and then upper limits, gives the two
inequalities.
\end{proof}

In the following proposition $N(x,U)$ is the visit set of Definition~\ref{def:fuH-fu}, and the
proof follows that of \cite[Theorem~6.28]{BayartMatheron2009}.

\begin{proposition}\label{prop:fuV-symmetry}
Let $X$ be a topological space and let $T\colon X\to X$ be a continuous map which has a universal
element. Let $G$ be a compact topological group which acts continuously on $X$, the action being
written $(g,x)\mapsto gx$, and suppose that $T(gx)=g\,T(x)$ for all $g\in G$ and $x\in X$. Then
for every nonempty open set $U\subseteq X$ there are a nonempty open set $W\subseteq X$ with
$gW=W$ for every $g\in G$ and integers $i_1,\dots,i_M\ge0$ such that, for every $x\in X$ and
every $n\in N(x,W)$, one of the integers $n+i_1,\dots,n+i_M$ belongs to $N(x,U)$. Consequently
\[
\begin{gathered}
\lowdens\bigl(N(x,U)\bigr)\ \ge\ \tfrac1M\,\lowdens\bigl(N(x,W)\bigr),\\
\updens\bigl(N(x,U)\bigr)\ \ge\ \tfrac1M\,\updens\bigl(N(x,W)\bigr)
\end{gathered}
\]
for every $x\in X$. In particular, if $N(x,W)$ has positive lower density for every nonempty open
set $W\subseteq X$ with $gW=W$ for every $g\in G$, then $x$ is frequently universal for $T$.
\end{proposition}

\begin{proof}
Let $x_0$ be a universal element of $T$, and let $U\subseteq X$ be nonempty and open. For
$g\in G$ the map $x\mapsto gx$ is a homeomorphism of $X$, with inverse $x\mapsto g^{-1}x$, so
$g^{-1}U$ is a nonempty open set, and the orbit of $x_0$ meets it: there is an integer $i(g)\ge0$
with $g\,T^{i(g)}x_0\in U$. The map $(h,y)\mapsto h\,T^{i(g)}y$ from $G\times X$ to $X$ is
continuous, and it maps $(g,x_0)$ into $U$. So there are an open set $A_g\subseteq G$ which
contains $g$ and an open set $V_g\subseteq X$ which contains $x_0$ such that
\begin{equation}\label{eq:fuV-symmetry-box}
h\,T^{i(g)}y\in U\qquad\text{for all }h\in A_g\text{ and }y\in V_g .
\end{equation}
As $G$ is compact, it is the union of finitely many of the sets $A_g$, say of
$A_{g_1},\dots,A_{g_M}$. Put $i_j:=i(g_j)$, let $V$ be the intersection of the sets
$V_{g_1},\dots,V_{g_M}$, and let $W$ be the union of the sets $gV$, $g\in G$. The set $V$ is open
and contains $x_0$, so $W$ is open and nonempty, and $gW=W$ for every $g\in G$.

Let $x\in X$ and $n\in N(x,W)$. Then $T^nx=hy$ for some $h\in G$ and $y\in V$, and $h$ belongs to
$A_{g_j}$ for some $j$. Since $T$ commutes with the action of $G$, so does $T^{i_j}$, and
\[
T^{\,n+i_j}x\ =\ T^{i_j}(hy)\ =\ h\,T^{i_j}y\ \in\ U
\]
by \eqref{eq:fuV-symmetry-box}, because $y\in V_{g_j}$. So $n+i_j\in N(x,U)$. The two
inequalities are Lemma~\ref{lem:fuV-shifts} for $A:=N(x,W)$ and $B:=N(x,U)$, and the last
assertion follows from the first of them.
\end{proof}

The hypothesis that $T$ has a universal element cannot be dropped: for the identity map of the
unit circle, on which the circle acts by multiplication, the only nonempty invariant open set is
the circle itself, and no element is universal. For a linear operator $T$ and the group $\T$,
acting by multiplication, a vector whose orbit visits every nonempty invariant open set is itself
hypercyclic, by the theorem of Le\'on-Saavedra and M\"uller \cite{LeonMuller2004}; this is why the linear theorems quoted at the end of the
preceding section need no such hypothesis. The proposition contains them: for a number $\lambda$
of modulus $1$ and a nonempty open set $W$ which is invariant under $\T$, the sets $N(x,W)$ for
$T$ and for $\lambda T$ are the same, so a frequently hypercyclic vector of $\lambda T$ is
hypercyclic for $T$ and satisfies the hypothesis of the last assertion for $T$; the second
inequality gives the same for the upper density. For $C_\varphi$ the universal element is provided by
Theorem~\ref{thm:mix-mixing}.

The next theorem asks of a set of inner functions which is dense in $\B$ only that the moduli of their
values along the orbit of the origin be summably close to $1$.

\begin{theorem}\label{thm:fuV-criterion}
Let $N\ge1$, let $\varphi$ be a non-elliptic automorphism of $\BN$, and let
$Y\subseteq\B(\BN)$ be a dense set of inner functions such that
\begin{equation}\label{eq:fuV-T}
\sum_{j\in\Z}\Bigl(1-\bigl\lvert I\bigl(\varphi^{[j]}(\bzero)\bigr)\bigr\rvert\Bigr)\ <\ \infty
\qquad\text{for every }I\in Y .
\end{equation}
Then $C_\varphi$ has a frequently universal function which is inner, and one which is a Blaschke
product if $N=1$ and $Y$ consists of Blaschke products.
\end{theorem}

\begin{proof}
Fix a sequence $(I_l)_{l\ge1}$ in $Y$ which is dense in $\B$; one exists because $Y$ is dense
and $\B$ is separable and metrizable (Proposition~\ref{prop:ic-polish}). For
$l\ge1$ and $j\in\Z$ put
\[
s_l(j)\ :=\ 1-\bigl\lvert I_l\bigl(\varphi^{[j]}(\bzero)\bigr)\bigr\rvert .
\]
By \eqref{eq:fuV-T}, $\sum_{j\in\Z}s_l(j)<\infty$. So there is a
nondecreasing sequence $(N_l)_{l\ge1}$ of positive integers such that
\begin{equation}\label{eq:fuV-floor-own}
\sum_{\lvert j\rvert\ge N_l}s_l(j)\ \le\ \frac{4^{-l}}{4}\quad(l\ge1),
\qquad
\sum_{l<k}\ \sum_{\lvert j\rvert\ge N_k}s_l(j)\ \le\ \frac{2^{-k}}{4}\quad(k\ge1) .
\end{equation}
Each of these conditions holds as soon as the integer $N_l$, respectively $N_k$, is large
enough, the series being convergent and the sum over $l<k$ finite; so the integers can be chosen
one after another. By Lemma~\ref{lem:fuH-density} there are pairwise disjoint sets
$J_1,J_2,\dots\subseteq\N$, each of positive lower density, with $\min J_l\ge N_l$ and the
spacing \eqref{eq:fuH-spacing}. Fix an enumeration of the pairs $(l,n)$ with $l\ge1$ and $n\in J_l$; every product over
these pairs is taken in this order.

We use the spacing in the following form. Let $n\in J_l$, and let $m$ be either $0$ or an
element of some $J_k$ other than $n$. Then $\lvert m-n\rvert\ge N_l$, because
$n\ge\min J_l\ge N_l$ in the first case and by \eqref{eq:fuH-spacing} in the second, and
$\lvert m-n\rvert\ge N_k$ if $m\in J_k$. Moreover, for fixed $l$ and $m$ the integers $m-n$,
$n\in J_l$, are distinct. Hence, by \eqref{eq:fuV-floor-own},
\begin{equation}\label{eq:fuV-tail-rule}
\begin{gathered}
\sum_{n\in J_l}s_l(-n)\ \le\ \frac{4^{-l}}{4}\qquad(l\ge1),\\
\sum_{(l,n)\ne(k,m)}s_l(m-n)\ \le\ \sum_{l\ge k}\frac{4^{-l}}{4}+\frac{2^{-k}}{4}
\ \le\ \frac{2^{-k}}{2}\qquad(k\ge1,\ m\in J_k) ,
\end{gathered}
\end{equation}
where the second sum is over the pairs $(l,n)$ with $l\ge1$, $n\in J_l$ and $(l,n)\ne(k,m)$; its
terms with $l\ge k$ are bounded by the tails beyond $N_l$, and those with $l<k$ by the tails
beyond $N_k$.

Let $l\ge1$ and $n\in J_l$. Since $s_l(-n)<1$, the function $I_l$ does not vanish at the point
$\varphi^{[-n]}(\bzero)$, and we let $c_{l,n}\in\T$ be the unimodular constant for which
\begin{equation}\label{eq:fuV-refconst}
c_{l,n}\;I_l\bigl(\varphi^{[-n]}(\bzero)\bigr)\ >\ 0 .
\end{equation}
Put
\begin{equation}\label{eq:fuV-witness}
f\ :=\ \fwd_{l\ge1,\ n\in J_l}f_{l,n},
\qquad
f_{l,n}\ :=\ c_{l,n}\;I_l\circ\varphi^{[-n]} .
\end{equation}
Each $f_{l,n}$ is inner (Lemma~\ref{lem:ic-inner-closure}\,(i)). The value of
$I_l\circ\varphi^{[-n]}$ at the origin has modulus $1-s_l(-n)$, and by
\eqref{eq:fuV-tail-rule} the sum of the numbers $s_l(-n)$ over all $l\ge1$ and $n\in J_l$ is at
most $\sum_l4^{-l}/4<\infty$. So the product \eqref{eq:fuV-witness}, whose factors are these
functions multiplied by the constants of \eqref{eq:fuV-refconst}, converges unconditionally in
$\B$, by Proposition~\ref{prop:fuH-modarg}\,(a).

Now fix $k\ge1$ and $m\in J_k$. By Lemma~\ref{lem:fuH-subproduct} the product of the functions
$f_{l,n}$ with $(l,n)\ne(k,m)$ converges in $\B$; let $f^{\ast}_{k,m}$ be its limit. Since the
multiplication of $\B$ is commutative and continuous, $f=f_{k,m}\cdot f^{\ast}_{k,m}$, and
$f_{k,m}\circ\varphi^{[m]}=c_{k,m}\,I_k$. Hence
\begin{equation}\label{eq:fuV-Gamma}
C_\varphi^{\,m}f\ =\ I_k\cdot\beta_{k,m},
\qquad
\beta_{k,m}\ :=\ c_{k,m}\,\bigl(f^{\ast}_{k,m}\circ\varphi^{[m]}\bigr)\ \in\ \B .
\end{equation}
Evaluation at the point $\varphi^{[m]}(\bzero)$ is continuous and multiplicative on $\B$, and the
value of $f_{l,n}$ at this point is $c_{l,n}\,I_l\bigl(\varphi^{[m-n]}(\bzero)\bigr)$, a number of
modulus $1-s_l(m-n)$. For finitely many numbers $a_i$ of modulus at most $1$ we have
$1-\abs{\prod_ia_i}\le\sum_i(1-\abs{a_i})$, and the inequality passes to the limit of the partial
products. By \eqref{eq:fuV-tail-rule},
\begin{equation}\label{eq:fuV-visit-modulus}
1-\bigl\lvert\beta_{k,m}(\bzero)\bigr\rvert
\ \le\ \sum_{(l,n)\ne(k,m)}s_l(m-n)\ \le\ \frac{2^{-k}}{2} .
\end{equation}
In particular $\beta_{k,m}(\bzero)\ne0$, and we put
$\lambda_{k,m}:=\beta_{k,m}(\bzero)/\lvert\beta_{k,m}(\bzero)\rvert$, a unimodular constant.
Nothing is known about its argument. By \eqref{eq:ic-metric}, the multiplication by a unimodular
constant is an isometry of $\B$: $d(cu,cv)=d(u,v)$ for $u,v\in\B$ and $c\in\T$. With the
sub-invariance of $d$ and \eqref{eq:fuH-five} this gives
\begin{equation}\label{eq:fuV-visitbound}
\begin{aligned}
d\bigl(C_\varphi^{\,m}f,\ \lambda_{k,m}I_k\bigr)&\ \le\ d\bigl(\beta_{k,m},\lambda_{k,m}\one\bigr)
\ =\ d\bigl(\overline{\lambda_{k,m}}\,\beta_{k,m},\one\bigr)\\
&\ \le\ 5\,\bigl(1-\lvert\beta_{k,m}(\bzero)\rvert\bigr)\ \le\ \frac52\cdot2^{-k} .
\end{aligned}
\end{equation}
So at the times of $J_k$ the orbit of $f$ approximates $I_k$ up to a unimodular constant.

Let $W\subseteq\B$ be a nonempty open set with $cW=W$ for every $c\in\T$; we show that $N(f,W)$
has positive lower density. Choose $g\in W$ and $r>0$ such that $W$ contains the ball
$\{u\in\B:\ d(u,g)<r\}$. Since $W$ is invariant and the multiplication by a unimodular constant
is an isometry, $W$ contains the ball $\{u\in\B:\ d(u,cg)<r\}$ for every $c\in\T$. The space $\B$
is perfect (Proposition~\ref{prop:ic-polish}) and the sequence $(I_k)$ is dense in
it, so, as in the proof of Lemma~\ref{lem:fuH-engine}, there are infinitely many $k$ with
$d(I_k,g)<r/2$; fix one with $\frac52\cdot2^{-k}<r/2$. For $m\in J_k$, \eqref{eq:fuV-visitbound}
gives
\[
d\bigl(C_\varphi^{\,m}f,\ \lambda_{k,m}g\bigr)\ \le\ d\bigl(C_\varphi^{\,m}f,\ \lambda_{k,m}I_k\bigr)+d(I_k,g)\ <\ r ,
\]
so $C_\varphi^{\,m}f\in W$. Thus $N(f,W)$ contains $J_k$, a set of positive lower density.

The group $\T$ is compact, and it acts on $\B$ by multiplication. The action is continuous,
because $\norm{c'u'-cu}_K\le\abs{c'-c}+\norm{u'-u}_K$ for $c,c'\in\T$, $u,u'\in\B$ and every
compact set $K\subseteq\BN$, and it commutes with $C_\varphi$. The map $C_\varphi$ is continuous
(Lemma~\ref{lem:ic-comp-homeo}\,(i)), and it has a universal element
(Theorem~\ref{thm:mix-mixing}). So
Proposition~\ref{prop:fuV-symmetry} shows that $f$ is frequently universal. Being universal, $f$ is not identically zero, and it is
a convergent product of the inner functions $f_{l,n}$; so it is inner by
Lemma~\ref{lem:ic-inner-closure}\,(ii). If $N=1$ and every member of $Y$ is a Blaschke
product, then every $f_{l,n}$ is a unimodular multiple of a Blaschke product composed with the
disk automorphism $\varphi^{[-n]}$, hence a Blaschke product, and by the last
sentence of Lemma~\ref{lem:ic-inner-closure} so is $f$.
\end{proof}

The theorem applies to every non-elliptic automorphism: for the hyperbolic automorphisms and for
the parabolic automorphisms of Heisenberg type, the sets $Y_0$ of the proofs of
Theorems~\ref{thm:fuH-hyp} and~\ref{thm:fuH-heis} satisfy \eqref{eq:fuH-count}, hence
\eqref{eq:fuV-T}, because $1-\abs u\le\abs{1-u}$ for every complex number $u$. For them the
frequent universality criterion gives more: the orbit of the function it constructs
approximates the targets at the times of the sets $J_k$ themselves, without unimodular constants; its proof needs
no universal element; and its hypotheses also give the periodic points
(Proposition~\ref{prop:fuH-chaos}). In the proof above the visits to an open set
occur at times shifted by finitely many integers, which come from a universal function, and
their lower density is bounded below by that of a set $J_k$ divided by an integer which is not
explicit.

We can now prove the main result of this section.

\begin{theorem}\label{thm:fuV-main}
Let $N\ge1$ and let $\varphi$ be a parabolic automorphism of $\BN$ of vertical type. Then
$C_\varphi$ has a frequently universal function which is inner, and one which is a
Blaschke product when $N=1$.
\end{theorem}

\begin{proof}
As in Section~\ref{sec:fuH-chapter}, we may assume that $\varphi$ is in the normal form of
Section~\ref{sec:fuV-setting}, by Theorem~\ref{thm:class-normal-form}\,(b), Definition~\ref{def:class-types} and
Lemma~\ref{lem:ic-comp-homeo}\,(ii). The
family $Y_0$ of Section~\ref{sec:fuV-setting} is a set of inner functions which is dense in $\B$, and for
$N=1$ it consists of Blaschke products. So it suffices to show that every $I\in Y_0$ satisfies
\eqref{eq:fuV-T}; Theorem~\ref{thm:fuV-criterion} then gives a frequently universal function
which is inner, and a Blaschke product when $N=1$.

When $N=1$, $I$ is a finite Blaschke product, so $I=c\,b_{a_1}\cdots b_{a_m}$, in the notation of
Section~\ref{sec:ic-space}, with $\abs c=1$ and $a_1,\dots,a_m\in\D$. For $a,z\in\D$,
\[
1-\abs{b_a(z)}^{2}\ =\ \frac{\bigl(1-\abs a^{2}\bigr)\bigl(1-\abs z^{2}\bigr)}{\abs{1-\overline az}^{2}}
\ \le\ \frac{1+\abs a}{1-\abs a}\,\bigl(1-\abs z^{2}\bigr),
\]
and $1-\abs{I(z)}\le\sum_{j=1}^{m}\bigl(1-\abs{b_{a_j}(z)}\bigr)\le\sum_{j=1}^{m}\bigl(1-\abs{b_{a_j}(z)}^{2}\bigr)$.
So $1-\abs{I(z)}\le A\,\bigl(1-\abs z^{2}\bigr)$ for every $z\in\D$, with
$A:=\sum_{j=1}^{m}\frac{1+\abs{a_j}}{1-\abs{a_j}}$. When $N\ge2$, the second bound of
\eqref{eq:ic-class-rates} gives $1-\abs{I(z)}\le C_I'\,\Rea\bigl(1-z_1^{2}\bigr)$ at the points
$z$ of the axis, which is contained in $\calZ$. By \eqref{eq:fuV-rates},
the first coordinate $z_1$ of the point $z=\varphi^{[k]}(\bzero)$ satisfies
$1-\abs{z_1}^{2}=4/(4+k^{2}t^{2})$, and by \eqref{eq:fuV-orbit} it satisfies
$1-z_1^{2}=4(1+ikt)/(2+ikt)^{2}$, so that
\[
\Rea\bigl(1-z_1^{2}\bigr)=\frac{4\,(4+3k^{2}t^{2})}{(4+k^{2}t^{2})^{2}}\ \le\ \frac{12}{4+k^{2}t^{2}} .
\]
In every dimension, then, there is a constant $A_I<\infty$ such that
\begin{equation}\label{eq:fuV-deficit}
1-\bigl\lvert I\bigl(\varphi^{[k]}(\bzero)\bigr)\bigr\rvert\ \le\
\frac{A_I}{4+k^{2}t^{2}}\qquad(k\in\Z),
\end{equation}
namely $A_I=4A$ when $N=1$ and $A_I=12\,C_I'$ when $N\ge2$, and \eqref{eq:fuV-T} follows, since $\sum_{k\in\Z}(4+k^{2}t^{2})^{-1}<\infty$.
\end{proof}

\subsection{Periodic points and chaos}\label{sec:fuV-chaos}
It remains to prove that the periodic points of $C_\varphi$ are dense. In
Section~\ref{sec:fuH-chapter} they were the products
$\fwd_{j\ge1}g\circ\varphi^{[-jp]}\cdot g\cdot\fwd_{j\ge1}g\circ\varphi^{[jp]}$, the
multiplicative form of the periodic points of Bonilla and Grosse-Erdmann \cite{BoGE2007} (see also
\cite[Proposition~9.11]{GEP2011}), in which both infinite products converge unconditionally.
For the automorphisms of this section the only periodic point of that kind is $\one$. If one of
the two products converges unconditionally, then
$\sum_{j\ge1}\lvert1-g(\varphi^{[jp]}(\bzero))\rvert<\infty$ or
$\sum_{j\ge1}\lvert1-g(\varphi^{[-jp]}(\bzero))\rvert<\infty$ by
Proposition~\ref{prop:fuH-absolute-test}, and Corollary~\ref{cor:fuV-nogo}\,(c), applied to
$\varphi^{[p]}$, which is in the normal form with parameter $pt$, gives $g=\one$.

Unless $g=\one$, even in the order written the two products converge only when they tend to
$0$: the partial products of $\fwd_{j\ge1}g\circ\varphi^{[jp]}$ are
those of $\fwd_{j\ge0}g\circ\varphi^{[jp]}$ composed with $\varphi^{[p]}$, to which
Corollary~\ref{cor:fuV-nogo}\,(a) applies, and likewise with $-p$ in the place of $p$.
For the targets $I\in Y_0$ the two products, taken together, do converge: the values of $I$ at
the points $\varphi^{[k]}(\bzero)$ and $\varphi^{[-k]}(\bzero)$ are conjugate to first order
(Lemma~\ref{lem:fuV-pairsum}), so that the product of the pairs
$\bigl(I\circ\varphi^{[-k]}\bigr)\bigl(I\circ\varphi^{[k]}\bigr)$, $k\ge1$, converges
unconditionally.

\begin{lemma}\label{lem:fuV-pairsum}
Every $I\in Y_0$ satisfies $I\bigl(\varphi^{[k]}(\bzero)\bigr)\to1$ as $\abs k\to\infty$, and
\begin{equation}\label{eq:fuV-pairsum}
\sum_{k\ge1}\Bigl\lvert1-I\bigl(\varphi^{[k]}(\bzero)\bigr)\,I\bigl(\varphi^{[-k]}(\bzero)\bigr)\Bigr\rvert
\ <\ \infty .
\end{equation}
\end{lemma}

\begin{proof}
We first show that there are constants $\widetilde C_I\ge0$ and $L_I<\infty$ such that
\begin{equation}\label{eq:fuV-expansion}
\Bigl\lvert\,1-I\bigl(\varphi^{[k]}(\bzero)\bigr)-\frac{2\widetilde C_I}{2+ikt}\,\Bigr\rvert
\ \le\ \frac{4L_I}{4+k^{2}t^{2}}
\qquad(k\in\Z).
\end{equation}
When $N=1$, $I$ is a finite Blaschke product with $I(1)=1$, so
$I=c\,b_{a_1}\cdots b_{a_m}$, in the notation of Section~\ref{sec:ic-space}, with $\abs c=1$,
$m\ge0$ and $a_1,\dots,a_m\in\D$. Since
\[
\frac{b_a'(z)}{b_a(z)}\ =\ \frac{1-\abs a^{2}}{(z-a)(1-\overline a z)}
\]
and $I(1)=1$, logarithmic differentiation gives
\[
\widetilde C_I\ :=\ I'(1)\ =\ \sum_{j=1}^{m}\frac{1-\abs{a_j}^{2}}{\abs{1-a_j}^{2}}\ \ge\ 0 .
\]
As in the proof of Theorem~\ref{thm:fuH-hyp}, $I$ is holomorphic on a neighborhood of
$\overline\D$. The function $1-I(z)-\widetilde C_I(1-z)$ vanishes to second order at $z=1$, so its
quotient by $(1-z)^{2}$ is holomorphic on a neighborhood of $\overline\D$, and is bounded on $\D$ by
a constant $L_I<\infty$. At $z=\varphi^{[k]}(\bzero)$ this is \eqref{eq:fuV-expansion}, by
\eqref{eq:fuV-rates}. When $N\ge2$, the orbit lies on the axis, which is contained in $\calZ$,
so clause (c) of
Corollary~\ref{cor:ic-class-X0} applies at its points: the bound
\eqref{eq:ic-axis} at the point $z=\varphi^{[k]}(\bzero)$ is
\eqref{eq:fuV-expansion}, by \eqref{eq:fuV-rates}, with the constant
$\widetilde C_I$ of that clause and $L_I:=C_I''$.

Now let $k\ge1$, and put $u_\pm:=I\bigl(\varphi^{[\pm k]}(\bzero)\bigr)$ and
$s:=2\widetilde C_I/(2+ikt)$. Since $\widetilde C_I$ is real, \eqref{eq:fuV-expansion} for $k$
and for $-k$ gives
\[
1-u_+=s+e_+,\quad 1-u_-=\overline s+e_-,\quad\text{with}\quad
\abs{e_\pm}\ \le\ \frac{4L_I}{4+k^{2}t^{2}}\ \le\ \frac{2L_I}{(4+k^{2}t^{2})^{1/2}} ,
\]
and $\abs s=2\widetilde C_I\,(4+k^{2}t^{2})^{-1/2}$. So
$\abs{1-u_\pm}\le2\bigl(\widetilde C_I+L_I\bigr)(4+k^{2}t^{2})^{-1/2}$, which tends to $0$ as
$k\to\infty$; this is the first assertion. Moreover $s+\overline s=8\widetilde C_I/(4+k^{2}t^{2})$,
and $1-u_+u_-=(1-u_+)+(1-u_-)-(1-u_+)(1-u_-)$, so
\[
\bigl\lvert1-u_+u_-\bigr\rvert\ \le\ \abs{s+\overline s}+\abs{e_+}+\abs{e_-}+\abs{1-u_+}\,\abs{1-u_-}
\ \le\ \frac{8\widetilde C_I+8L_I+4\bigl(\widetilde C_I+L_I\bigr)^{2}}{4+k^{2}t^{2}} ,
\]
and the sum of the right-hand sides over $k\ge1$ is finite.
\end{proof}

\begin{corollary}\label{cor:fuV-devaney}
Let $N\ge1$ and let $\varphi$ be a parabolic automorphism of $\BN$ of vertical type. Then
$C_\varphi$ is chaotic.
\end{corollary}

\begin{proof}
As in the proof of Theorem~\ref{thm:fuV-main}, we may assume that $\varphi$ is in the normal form
of Section~\ref{sec:fuV-setting}. Let $I\in Y_0$. The $k$-th factor of the product
\[
\fwd_{k\ge1}\bigl(I\circ\varphi^{[-k]}\bigr)\bigl(I\circ\varphi^{[k]}\bigr)
\]
takes the value $I\bigl(\varphi^{[-k]}(\bzero)\bigr)\,I\bigl(\varphi^{[k]}(\bzero)\bigr)$ at the
origin, so by Lemma~\ref{lem:fuV-pairsum} and Proposition~\ref{prop:fuH-absolute-test} the
product converges unconditionally in $\B$. Moreover $I\bigl(\varphi^{[-n]}(\bzero)\bigr)\to1$ as
$n\to\infty$, by Lemma~\ref{lem:fuV-pairsum}, so $I\circ\varphi^{[-n]}\to\one$ by
Corollary~\ref{cor:mix-one-point}. Lemma~\ref{lem:fuH-periodic}, applied with $X=\B$ and $T=C_\varphi$ to
$I$ and its backward orbit $(I\circ\varphi^{[-n]})_{n\ge0}$
(Proposition~\ref{prop:fuH-composition}), therefore shows that for every integer
$p\ge1$ the function
\[
I^{(p)}\ :=\ I\cdot\fwd_{j\ge1}\bigl(I\circ\varphi^{[-jp]}\bigr)\bigl(I\circ\varphi^{[jp]}\bigr)
\]
is fixed by $C_\varphi^{\,p}$, and that $I^{(p)}\to I$ as $p\to\infty$. As $Y_0$ is dense, the
periodic points of $C_\varphi$ are dense in $\B$.

Finally $C_\varphi$ is topologically mixing (Theorem~\ref{thm:mix-mixing}), hence
topologically transitive, so $C_\varphi$ is chaotic.
\end{proof}

This completes the proof of Theorem~\ref{thm:main}.

As in Section~\ref{sec:fuH-chapter}, each periodic point $I^{(p)}$ is a convergent product of inner
functions, of finite Blaschke products when $N=1$, and it is not
identically zero, by Lemma~\ref{lem:fuV-pairsum} and the last assertion of
Proposition~\ref{prop:fuH-absolute-test}. So the periodic points of $C_\varphi$ which
are inner functions are dense in $\B$, and when $N=1$ so are those which are Blaschke
products (Lemma~\ref{lem:ic-inner-closure}).

\standalonebib

\section*{Acknowledgments and the use of AI}

This project began in 2020. An early form of the frequent universality criterion
(Theorem~\ref{thm:fuH-criterion}) and its application to the hyperbolic automorphisms of the
disk date from that year, and by 2022 I had formulated as a conjecture what was missing on the
ball: a dense subset of $\B(\BN)$ whose members are Lipschitz on $\overline\BN$ and equal to $1$
at $\eone$. I asked whether such a set exists on MathOverflow in May 2023, and again on
Mathematics Stack Exchange in November 2025 \cite{WalmsleyMSE2025}. An answer posted there by
the user Ambrose Rutherford on 5 December 2025, and since deleted, constructed one, and the
peak functions of Section~\ref{sec:ic-peak} are built on its construction.

The rest of the work was done with Claude, the AI model developed by Anthropic (Opus 4.7,
Opus 4.8, and Fable 5 through 5.2), between June and December 2026. Once the peak functions
were combined with the interpolation theorem of Aleksandrov, the case of the hyperbolic
automorphisms (Theorem~\ref{thm:fuH-hyp}) followed quickly from the criterion. For the
parabolic automorphisms of vertical type I worked with Claude to repair the divergent products
with additional factors; together we found a way to choose them by a fixed-point argument, and
we spent months trying to simplify it. The proof given here
(Proposition~\ref{prop:fuV-symmetry} and Theorem~\ref{thm:fuV-criterion}) is a different one,
which makes no such repairs: Claude found it when I asked whether a lemma from another project
of ours could be of use, and it follows an argument of Bayart and Matheron
\cite[Theorem~6.28]{BayartMatheron2009} which neither of us had had in mind. Two results which
round out Theorem~\ref{thm:main} are due to Claude: the proof that the criterion fails for the
vertical type (Corollary~\ref{cor:fuV-nogo}), and the extension to the ball of the theorem of
Bayart, Gorkin, Grivaux and Mortini (Theorem~\ref{thm:mix-univ-iff-nonelliptic}).

The manuscript as a whole was developed in tandem with Claude, in repeated rounds of proposal,
checking and correction. I chose the problems, the directions and the contents of the paper.
Claude drafted initial versions of the text, and the two of us revised it over many months;
I am responsible for every line and for any errors which remain.

\bibliographystyle{plain}
\bibliography{references_part1}
\end{document}